\documentclass[12pt]{article}
\usepackage{graphicx} 

\usepackage[dvipsnames]{xcolor}

\usepackage{geometry}
\usepackage{parskip}

\usepackage[hidelinks,linktoc=all]{hyperref}

\usepackage{amsmath}
\usepackage{amssymb}
\allowdisplaybreaks 

\usepackage{tikz-cd}

\usepackage{dsfont}

\usepackage{url}

\title{On the SYZ Mirror of a Compact Calabi-Yau Threefold}
 \author{Mohamed Elmi\\
 \\
 Yau Mathematical Sciences Center\\
 Tsinghua University\\
 Beijing, China}
 \date{}

\begin{document}

\maketitle

\begin{abstract}
   We study the mirror of a generic intersection of four quadrics in $\mathbb{CP}^7$. This is a compact Calabi-Yau threefold. It can be constructed from a fibred product of elliptic surfaces $\mathcal{E}\times_{\mathbb{CP}^1}\widetilde{\mathcal{E}}$ via a $(\mathbb{Z}/2\mathbb{Z})^3$ quotient and a birational map. We use a singular Ricci-flat K\"ahler form to construct an equivariant special Lagrangian $T^3$ fibration of an open subset of $\mathcal{E}\times_{\mathbb{CP}^1}\widetilde{\mathcal{E}}$. This fibration has many of the hallmarks of the fibration predicted by Strominger, Yau, and Zaslow (SYZ). Outside of this open subset, we find that the $T^3$ fibres are continued by families of special Lagrangian chains. This spoils the fibration. Nevertheless, the special Lagrangian chains have the same periods as the $T^3$ fibres and, together, they cover a dense open subset of $\mathcal{E}\times_{\mathbb{CP}^1}\widetilde{\mathcal{E}}$. We dualise the $T^3$ fibres and propose a similar procedure for the special Lagrangian chains. This leads to special Lagrangian $T^3$ fibrations of three open sets, each equipped with a semi-flat K\"ahler form and holomorphic $3$-form. If and how these open sets can be glued remains to be understood.

\end{abstract}

\tableofcontents

\section{Introduction}

A {\em special Lagrangian submanifold} $L\rightarrow X$  of a Calabi-Yau threefold $X$ is a submanifold of dimension $\dim_\mathbb{R}(L)=\frac{1}{2}\dim_\mathbb{R} X = 3$ such that
\begin{align}
    \label{eq: Lagrangian condition}
        \omega\vert_L&=0\\
        \label{eq: special condition}
        \text{Im}\left(e^{-i\theta}\Omega\right)\vert_L&=0,
\end{align}
where $\omega$ is a K\"ahler form on $X$, $\Omega$ is a nowhere-vanishing holomorphic $3$-form, and $\theta\in\mathbb{R}$. The angle $\theta$ accounts for the fact that the holomorphic $3$-form on $X$ is unique only up to multiplication by a non-zero constant. For a single special Lagrangian submanifold, $\theta$ may be set to zero by a rescaling of $\Omega$. However, these angles are generally unavoidable when one wishes to study two or more special Lagrangian submanifolds.

Special Lagrangian submanifolds are wrapped by supersymmetric D3-branes \cite{Becker:1995kb}  and thus play a central role in many problems related to Calabi-Yau manifolds. The main drawback of working with special Lagrangian submanifolds is that generic examples in compact Calabi-Yau threefolds are very difficult to come by. Most known examples are constructed as fixed loci of anti-holomorphic involutions of $X$~\cite[Chapter~7.2]{AspinwallEtAl2009}.  

In 1996, Strominger, Yau, and Zaslow (SYZ) \cite{Strominger:1996it} proposed that some suitable open subsets of a mirror pair $X$ and $X^\vee$ are fibred by dual special Lagrangian 3-tori. Unlike the standard constructions of mirror Calabi-Yau manifolds~\cite{Greene:1990ud,Batyrev:1993oya, Batyrev:1994pg,Batyrev:1995ca}, the SYZ proposal does not depend on an embedding into an ambient space. 

The central argument of SYZ was that the moduli space of a D0-brane on $X^\vee$ can be identified with all of $X^\vee$. They argued that the mirror of a D0-brane should be a D3-brane that wraps a special Lagrangian submanifold $L\rightarrow X$ with a flat $U(1)$ connection. Because the D0-brane and D3-brane are mirrors, their moduli spaces should agree. In other words, the moduli space of this D3-brane should also recover $X^\vee$. This would be an intrinsic construction of the mirror Calabi-Yau manifold $X^\vee$.

The moduli space of a single D3-brane parametrises deformations of the map $L\rightarrow X$ and the flat $U(1)$ connections on $L$. The deformations are parametrised by a real manifold $\mathcal{B}$. By a theorem of McLean, $\dim_\mathbb{R}\mathcal{B}=b_1(L)$ \cite{McLean1998Deformations}. The flat $U(1)$ connections on $L$ are parametrised by $T^{b_1(L)}$ so, on dimensional grounds, SYZ argued that $b_1(L)=3$ and some suitable open subset of $X^\vee$ is a $T^3$ fibration over some open subset of $\mathcal{B}$. They then went on to argue that dualising the $T^3$ fibres recovers $L=T^3$. This correspondence between the moduli spaces of D0-branes and D3-branes is at the heart of the SYZ proposal.

The $3$-manifold $\mathcal{B}$ can be wrapped by a D3-brane that is the mirror of a D6-brane that wraps $X^\vee$, so $\mathcal{B}$ should embed as a special Lagrangian submanifold in $X$.

The identification of D0-brane and D3-brane moduli spaces is expected to persist away from large volume and large complex structure limits, respectively, as long as the branes remain stable. To understand to what extent this identification still admits a geometric description in terms of dual $T^3$ fibrations, we must first understand how the fibres degenerate on the two sides of the mirror correspondence \cite{joyce2003singularities}.

By imposing the ``special condition'' \eqref{eq: special condition}, and not the Lagrangian condition \eqref{eq: Lagrangian condition}, on a fibred product of elliptic surfaces $\mathcal{E}\times_{\mathbb{CP}^1}\widetilde{\mathcal{E}}$, the author was able to find a $T^3$ fibration of an open subset of $\mathcal{E}\times_{\mathbb{CP}^1}\widetilde{\mathcal{E}}$ in \cite{Elmi:2023hof}. The boundaries of this open set are set by the singular elliptic fibres. Where it exists, this fibration has many of the hallmarks of the fibration predicted by Strominger, Yau, and Zaslow.

The main result of this paper is the observation that, past the singular elliptic fibres, the family of special Lagrangian $T^3$s is continued by special Lagrangian chains. Throughout this paper, Lagrangian means Lagrangian with respect to a singular Ricci-flat K\"ahler form on $\mathcal{E}\times_{\mathbb{CP}^1}\widetilde{\mathcal{E}}$.

We also find a special Lagrangian submanifold $\mathcal{B}\rightarrow \mathcal{E}\times_{\mathbb{CP}^1}\widetilde{\mathcal{E}}$ with an open set $U_{T^3}\subset\mathcal{B}$ that parametrises the deformations of special Lagrangian $T^3$s in $\mathcal{E}\times_{\mathbb{CP}^1}\widetilde{\mathcal{E}}$. We are able to dualise this SYZ fibration over $U_{T^3}$ and find a semi-flat mirror of an open subset of $\mathcal{E}\times_{\mathbb{CP}^1}\widetilde{\mathcal{E}}$. In other words, we construct a special Lagrangian $T^3$ fibration over $U_{T^3}$ with respect to a semi-flat K\"ahler form $\omega^\vee$ and a holomorphic $3$-form $\Omega^\vee$. We also confirm that, as $\phi$ tends to the large complex structure point $\phi=0$, the Ricci form of $\omega^\vee$ tends to zero over any family of $T^3$ fibres whose projections stay in a fixed compact subset of $0<|u|<4$.

Outside of the open set $U_{T^3}\subset\mathcal{B}$, we find two more disjoint open sets $U_{0}\subset\mathcal{B}$ and $U_{\infty}\subset\mathcal{B}$ that now parametrise deformations of the special Lagrangian $3$-chains. The open sets $U_{0}$ and $U_{\infty}$ are not the bases of fibrations. Nevertheless, we propose a slight modification of the usual semi-flat mirror construction and show that it leads to special Lagrangian $T^3$ fibrations over $U_{0}$ and $U_{\infty}$ with respect to semi-flat K\"ahler forms. We show that the induced metrics on $U_{T^3}$, $U_{0}$, and $U_{\infty}$ do not glue smoothly.  

Whereas the computation of the semi-flat mirror over $U_{T^3}$ is entirely algorithmic \cite{hitchin1997moduli}, the proposed semi-flat mirrors over $U_{0}$ and $U_{\infty}$ rely on choices of integration cycles that we do not yet fully understand. If and how these open sets can be glued to $U_{T^3}$ remains to be understood. Perhaps crucially, the expected corrections by disc instantons are missing from our analysis.

A quotient of $\mathcal{E}\times_{\mathbb{CP}^1}\widetilde{\mathcal{E}}$ by a finite group is birationally equivalent to a compact Calabi-Yau threefold $X$. Both the K\"ahler form and holomorphic $3$-form on $\mathcal{E}\times_{\mathbb{CP}^1}\widetilde{\mathcal{E}}$ are invariant under this finite group. The equivariant $T^3$ fibration descends to the quotient. On the common smooth locus of the quotient and $X_\phi$, the quotient map also sends each of our special Lagrangian chains to a special Lagrangian chain.

We will work through a single example in detail, where $X$ is the mirror of a generic intersection of four quadrics in $\mathbb{CP}^7$. This is a compact Calabi-Yau threefold with Hodge numbers $h^{2,1}(X)=1$ and $h^{1,1}(X)=65$. 

We expect that the methods of this paper are also applicable to other examples of compact Calabi-Yau threefolds that can be similarly related to a fibred product of elliptic surfaces. As explained in \cite{Elmi:2023hof}, a large class of examples is provided by families of Calabi-Yau threefolds with a fourth-order Picard-Fuchs operator that is the {\em Hadamard product} of Picard-Fuchs operators. More generally, we expect that the methods in this paper apply equally well to Calabi-Yau threefolds that are fibred by $K3$ surfaces with high Picard rank.

It was already anticipated in \cite{Strominger:1996it} that any special Lagrangian $T^3$ fibrations of $X$ and $X^\vee$ would in general have singular fibres. More recent work of Blum and Liu \cite{BlumLiu2026Valuative} and Li \cite{Li2026Valuative} proves the metric SYZ conjecture which states that, for a polarised maximal degeneration of Calabi-Yau threefolds $X_\phi$, there are open subsets of $X_\phi$ admitting special Lagrangian $T^3$ fibrations with respect to Calabi-Yau metrics that asymptotically account for the entire volume of $X_\phi$ in the large complex structure $\phi\to 0$ limit. 

If $V_\phi\subset\mathcal{E}\times_{\mathbb{CP}^1}\widetilde{\mathcal{E}}$ is the open subset that supports an SYZ fibration with respect to our choice of singular Ricci-flat K\"ahler form, then in the large complex structure limit $\phi\to 0$, we find that
\begin{equation}
    \frac{\text{vol}\left(V_\phi\right)}{\text{vol}\left(\mathcal{E}\times_{\mathbb{CP}^1}\widetilde{\mathcal{E}}\right)}\to 1~.
\end{equation}
We check this explicitly in section~\ref{subsec: A comment on the metric SYZ theorem}. What we find is not quite an example of the metric SYZ theorem because we use a singular Ricci-flat K\"ahler form. What remains to be checked is whether the SYZ fibres that we find remain Lagrangian or admit a special Lagrangian deformation with respect to a Calabi-Yau K\"ahler form.

We give a broad overview of our results in section~\ref{sec: Overview} and detailed calculations in the following sections.

\section{Overview}
\label{sec: Overview}
\subsection{Networks on $\mathbb{CP}^1$}
As in \cite{Elmi:2023hof}, we reduce the problem of finding special Lagrangian chains to the computation of trajectories on $\mathbb{CP}^1$. The main idea is as follows. Consider a birational map between a compact Calabi-Yau threefold $X_\phi$ and a finite quotient of a fibred product of elliptic surfaces $\mathcal{E}\times_{\mathbb{CP}^1}\widetilde{\mathcal{E}}\xrightarrow{\pi}\mathbb{CP}^1$. The Calabi-Yau threefold $X_\phi$ will depend on a complex structure parameter $\phi$. The same parameter controls the position of singular elliptic fibres in $\mathcal{E}\times_{\mathbb{CP}^1}\widetilde{\mathcal{E}}$.

Away from singular fibres, the holomorphic $3$-form on $\mathcal{E}\times_{\mathbb{CP}^1}\widetilde{\mathcal{E}}$ takes the especially simple form
\begin{equation}
    \label{eq: 3-form on fibred product}
    \Omega(\phi) = \frac{dx}{y(u)}\Bigg\vert_{E_u}\wedge \frac{d\widetilde{x}}{\widetilde{y}\left(\frac{\phi}{u}\right)}\Bigg\vert_{\widetilde{E}_{\frac{\phi}{u}}}\wedge \frac{du}{u}
\end{equation}
where $u$ is an inhomogeneous coordinate on $\mathbb{CP}^1$ and $x$, $y$, $\widetilde{x}$, and $\widetilde{y}$ are inhomogeneous coordinates on the product of elliptic fibres $\pi^{-1}(u)=E_u\times \widetilde{E}_{\frac{\phi}{u}}$ when expressed in Legendre form. The important point here is that the first two factors of $\Omega$ are holomorphic $1$-forms on the elliptic curves $E_u$ and $\widetilde{E}_{\frac{\phi}{u}}$.

Let $\Delta=\left\{0,\pm4,\pm\frac{\phi}{4},\infty\right\}$ be the set of points on $\mathbb{CP}^1$ where one or both elliptic fibres degenerate. The structure of the $3$-form in equation~\eqref{eq: 3-form on fibred product} means that we can integrate products of periods of elliptic curves over a contour on $\mathbb{CP}^1\backslash\Delta$ and recover periods of the holomorphic $3$-form on $X_\phi$. In other words, we can construct $3$-cycles in $\mathcal{E}\times_{\mathbb{CP}^1}\widetilde{\mathcal{E}}$ that are the union of $2$-cycles in classes $\mathcal{G}_i\in  H_2\left(E_u\times\widetilde{E}_{\frac{\phi}{u}},\mathbb{Z}\right)$ over contours $\ell_i$ in $\mathbb{CP}^1$. We then map these $3$-cycles to elements of $H_3(X_\phi,\mathbb{Q})$ by matching with the periods of the holomorphic $3$-form on $X_\phi$.

Instead of directly searching for special Lagrangian chains in $X_\phi$, we can now tackle the simpler problem of finding submanifolds $L\rightarrow \mathcal{E}\times_{\mathbb{CP}^1}\widetilde{\mathcal{E}}$ such that 
\begin{equation}
\label{eq: constant phase condition for Omega}
    \text{Im}\left(e^{-i\theta}\Omega\right)\vert_L = 0.
\end{equation}

Suppose that the image of $L$ is the union of a $2$-cycle in the class
$\mathcal{G}\in  H_2\left(E_u\times\widetilde{E}_{\frac{\phi}{u}},\mathbb{Z}\right)$ over some contour in $\mathbb{CP}^1$. In all of the examples in this paper, the precise $2$-cycle in $\mathcal{G}$ will almost always be $S^1\times S^1$ (the exception is at junctions where multiple contours meet). If the fibre $E_u\times \widetilde{E}_\frac{\phi}{u}$ is identified with a quotient of $\mathbb{C}\times\mathbb{C}$ by a lattice, then each $S^1$ will just be the quotient of a straight line in $\mathbb{C}\times\mathbb{C}$. In this way, equation~\eqref{eq: constant phase condition for Omega} reduces to a condition on the contour in $\mathbb{CP}^1$, and we are left with the problem of determining that contour. This is where most of the difficulty lies.

The contour on $\mathbb{CP}^1$ is determined by a system of coupled ordinary differential equations. We first pick generators $\left\{A,B\right\}\subset H_1(E_u,\mathbb{Z})$ and $\left\{\widetilde{A},\widetilde{B}\right\}\subset H_1\left(\widetilde{E}_{\frac{\phi}{u}},\mathbb{Z}\right)$ and compute the periods of elliptic curves
\begin{equation}
    \varpi(u)=\begin{pmatrix} \int_A \frac{dx}{y(u)} \\ \int_B \frac{dx}{y(u)} \end{pmatrix} ~~~~~~~~~~ \text{and} ~~~~~~~~~~ \widetilde{\varpi}\left(\frac{\phi}{u}\right)=\begin{pmatrix} \int_{\widetilde{A}} \frac{d\widetilde{x}}{\widetilde{y}\left(\frac{\phi}{u}\right)} \\ \int_{\widetilde{B}} \frac{d\widetilde{x}}{\widetilde{y}\left(\frac{\phi}{u}\right)} \end{pmatrix}.
\end{equation}
We also compute the periods of the Poincar\'e dual of $\mathcal{G}$ and denote the periods of its mixed K\"unneth part by $G\in\mathbb{Z}^4$. We only have four periods and not six because 
\begin{equation}
    \frac{dx}{y(u)}\Bigg\vert_{E_u}\wedge \frac{d\widetilde{x}}{\widetilde{y}\left(\frac{\phi}{u}\right)}\Bigg\vert_{\widetilde{E}_{\frac{\phi}{u}}}
\end{equation}
vanishes when restricted to $E_u\times\{\widetilde{pt}\}$ or $\{pt\}\times\widetilde{E}_\frac{\phi}{u}$.

We parametrise the contour $u(l)$ in $\mathbb{CP}^1$ by a real coordinate $l$ and integrate the left-hand side of equation~\eqref{eq: constant phase condition for Omega} over $\mathcal{G}$. We then use Riemann bilinear relations to rewrite the integral over $\mathcal{G}$ as a linear combination of products of periods of elliptic curves, with coefficients determined by $G$. This leaves us with the expression
\begin{equation}
    \label{eq: constant phase condition}
    G^T\Sigma_{2,2}\varpi(u)\otimes\widetilde{\varpi}\left(\frac{\phi}{u}\right)\frac{1}{u}\frac{du}{dl}=e^{i\theta(\phi)}
\end{equation}
where $\otimes$ denotes the Kronecker product, $\Sigma_n$ is the standard symplectic matrix
\begin{equation}
\label{eq: definition of Sigma_n and Sigma_m,n}
    \Sigma_n=\begin{pmatrix}0 & I_{\frac{n}{2}}\\ -I_{\frac{n}{2}} & 0\end{pmatrix} ~~~~~~~~~~ \text{and} ~~~~~~~~~~ \Sigma_{m,n}=\Sigma_m\otimes\Sigma_n~. 
\end{equation}
 The parameter $l$ has been chosen so that the absolute value of the right-hand side is equal to unity. We will make a slightly different choice later in the text.
 
 Note that the angle $\theta$ in general depends on the complex structure parameter $\phi$ because 
 \begin{equation}
     \theta(\phi)=\arg\int_L\Omega(\phi)~.
 \end{equation}

The periods $\varpi$ and $\widetilde{\varpi}$ are solutions of second-order ordinary differential equations (their Picard-Fuchs equations), so we are left with a system of coupled ordinary differential equations, which we can solve for the contour $u(l)$. These solutions will be the projections of special Lagrangian chains with boundary to $\mathbb{CP}^1$. 

The constant-phase contours described here should be understood as a generalisation of spectral/exponential networks \cite{Klemm:1996bj,Gaiotto:2012rg,Eager:2016yxd,Banerjee:2022oed}. Whereas the contours of spectral networks are labelled by ordered pairs $(ij)$ such that $i,j\in \{1,2,\ldots,K\}$ with $i\neq j$ for some $K\in\mathbb{Z}_{>0}$ and the contours of exponential networks carry an additional integer label, the contours defined here are labelled by elements of $\mathbb{Z}^4\cong H_1(E_u,\mathbb{Z})\otimes H_1\left(\widetilde{E}_{\frac{\phi}{u}},\mathbb{Z}\right)$.

\subsection{SYZ fibres and special Lagrangian chains}
\label{subsec: introduction SYZ fibration}

\begin{figure}[p]
    \centering
    \includegraphics[trim={50pt, 0, 50pt, 50pt}, width=0.85\linewidth]{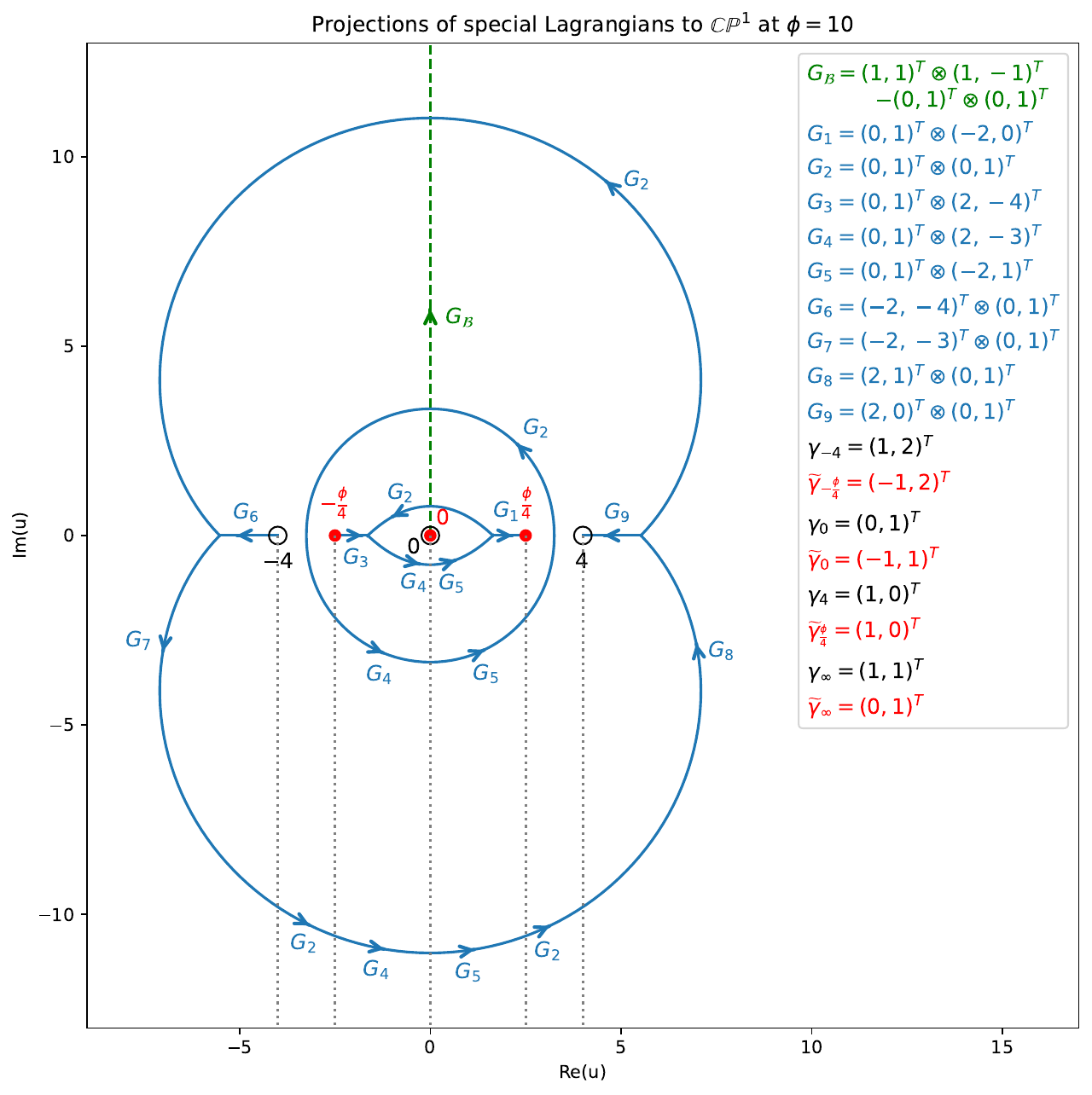}
    \caption{The solid blue and dashed green contours are the projections of special Lagrangian submanifolds and chains to $\mathbb{CP}^1$. Each contour is labelled by a fibre class $G_i\in\mathbb{Z}^4\cong H_1(E_u,\mathbb{Z})\otimes H_1\left(\widetilde{E}_\frac{\phi}{u},\mathbb{Z}\right)$ in some suitable basis. The circular blue contour is the projection of a special Lagrangian $T^3$, which is continued by special Lagrangian $3$-chains past singular elliptic fibres. These, in turn, project to the four-component networks in this figure. The green dashed contour is the projection of a special Lagrangian submanifold $s_{1,1}:\mathcal{B}\rightarrow \mathcal{E}\times_{\mathbb{CP}^1}\widetilde{\mathcal{E}}$ that intersects the $T^3$ and the $3$-chains precisely once ($s_{0,0}\left(\mathcal{B}\right)$ projects to the same contour). The periods of the elliptic curves are multi-valued on $\mathbb{CP}^1\backslash\Delta$ and their branch cuts are represented by the dotted grey lines. The fibre classes $G_i$ jump across these branch cuts. This is just a useful bookkeeping device. The $S^1\times S^1$ fibres themselves do not jump; only their labels do. The hollow black dots are points where $E_{u}$ is singular and the solid red dots are points where $\widetilde{E}_\frac{\phi}{u}$ is singular. Their respective vanishing cycles are listed in the legend as $\gamma_{u_*}$ and $\widetilde{\gamma}_{u_*}$.}
    \label{fig: complete SYZ Fibration}
\end{figure}

We use the method described in the previous subsection to search for the special Lagrangians predicted by SYZ in $\mathcal{E}\times_{\mathbb{CP}^1}\widetilde{\mathcal{E}}$. We find solutions of equation~\eqref{eq: constant phase condition} and plot four ``networks'' in figure~\ref{fig: complete SYZ Fibration}. We claim that the circular blue contour, labelled by $G_2$, is the projection of a special Lagrangian $T^3$ and that the two four-component networks are the projections of special Lagrangian $3$-chains that continue the SYZ fibres past singular elliptic fibres. The single green dashed contour is the projection of a special Lagrangian submanifold $s_{1,1}:\mathcal{B}\rightarrow \mathcal{E}\times_{\mathbb{CP}^1}\widetilde{\mathcal{E}}$ that intersects each $T^3$ and special Lagrangian chain exactly once. We prove the existence of these special Lagrangian chains for $\phi\in\mathbb{R}$ such that $0<|\phi|<16$ and provide numerical evidence that they persist for small complex deformations of $\phi$ away from the large complex structure point $\phi=0$.

We have mentioned special Lagrangians repeatedly, but have not yet specified a symplectic form. Ideally, this symplectic form would be the K\"ahler form of a Ricci-flat Calabi-Yau metric. However, this is not readily available and we are forced to instead use a singular Ricci-flat K\"ahler form on $\mathcal{E}\times_{\mathbb{CP}^1}\widetilde{\mathcal{E}}$, given by
\begin{equation}
        \omega = ig_{u\overline{u}}du\wedge d\overline{u}+\frac{i\nu}{\text{Im}\,\tau}\zeta\wedge\overline{\zeta}+\frac{i\widetilde{\nu}}{\text{Im}\,\widetilde{\tau}}\widetilde{\zeta}\wedge\overline{\widetilde{\zeta}}~,
\end{equation}
where $\nu,\widetilde{\nu}\in \mathbb{R}_{>0}$ are parameters that control the volumes of elliptic fibres. The complex $1$-forms $\zeta$ and $\widetilde{\zeta}$ are defined by
\begin{equation}
    \zeta=dz-\frac{\text{Im}\,z}{\text{Im}\,\tau}d\tau ~~~~~~ \text{and} ~~~~~~ 
    \widetilde{\zeta}=d\widetilde{z}-\frac{\text{Im}\,\widetilde{z}}{\text{Im}\,\widetilde{\tau}}d\widetilde{\tau}
\end{equation}
where $z$ and $\widetilde{z}$ are flat coordinates on the Jacobians of the elliptic curves $E_u$ and $\widetilde{E}_\frac{\phi}{u}$, respectively. The multi-valued functions $\tau(u)$ and $\widetilde{\tau}\left(\phi/u\right)$ parametrise the complex structure of $E_u$ and $\widetilde{E}_\frac{\phi}{u}$ and are given by ratios of periods. Finally, $g_{u\overline{u}}$ is chosen so that $\omega$ is single-valued and Ricci-flat. The SYZ fibres mentioned above are Lagrangian with respect to $\omega$.

Recall that the SYZ proposal is built on the assumption that a special Lagrangian $T^3$ is wrapped by a D3-brane that is mirror to a D0-brane at large volume. It follows that the periods of the holomorphic $3$-form over $T^3$ must be holomorphic at a large complex structure point \cite{Ooguri:1996ck}.

We confirm in section~\ref{subsec: SYZ fibres} that, near the large complex structure point $\phi=0$,
\begin{equation}
    \int_{T^3}\Omega(\phi)=(2\pi i)^3+\mathcal{O}(\phi^2)
\end{equation}
and finite quotients do not change this holomorphicity. In section~\ref{subsec: Moving T3 fibres across singular elliptic fibres}, we confirm that the four-component special Lagrangian $3$-chains that continue the SYZ fibres past singular elliptic fibres lead to the same holomorphic period. 

The $3$-manifold $\mathcal{B}$ can be wrapped by a D3-brane that is the mirror of a D6-brane, so it must also embed as a special Lagrangian submanifold. In particular, $\mathcal{B}$ should have a period that diverges as $\log^3(\phi)$ at the large complex structure point $\phi=0$. We use this to narrow our search and find many embeddings
\begin{equation}
    s_{n,\widetilde{n}}:\mathcal{B}\rightarrow \mathcal{E}\times_{\mathbb{CP}^1}\widetilde{\mathcal{E}},
\end{equation}
that are Lagrangian with respect to $\omega$ if and only if
\begin{equation}
    n\nu-\widetilde{n}\widetilde{\nu}=0~.
\end{equation}

The parameters $\nu,\widetilde{\nu}\in\mathbb{R}_{>0}$ determine the volumes of elliptic fibres, so this allows $n,\widetilde{n}\in\mathbb{Z}_{>0}$, $n,\widetilde{n}\in\mathbb{Z}_{<0}$, or $n=\widetilde{n}=0$. We find that
\begin{equation*}
    \int_{s_{n,\widetilde{n}}(\mathcal{B})}\Omega(\phi)=-\frac{8}{3}\log^3\left(\frac{\phi}{2^8}\right)+(2\pi i)^2\left(\frac{1}{3}+n\widetilde{n}\right)\log\left(\frac{\phi}{2^8}\right)+16\zeta(3)+\mathcal{O}\left(\phi^2\log^3\phi\right)~.
\end{equation*}
The fact that the integers $n$ and $\widetilde{n}$ control the $\log\phi$ divergence indicates that their product $n\widetilde{n}$ determines the D2-brane charge carried by the mirror D6-brane \cite{Ooguri:1996ck}. 

We will see in section~\ref{subsec: Moduli space of T3 and 3-chains} that $s_{n,\widetilde{n}}\left(\mathcal{B}\right)$ intersects each SYZ fibre and each four-component special Lagrangian $3$-chain precisely once. This is visible in figure~\ref{fig: complete SYZ Fibration} where the projection of $s_{1,1}\left(\mathcal{B}\right)$ intersects the projections of the $T^3$ fibres and of the $3$-chains. By varying this intersection point along $s_{n,\widetilde{n}}\left(\mathcal{B}\right)$, we can parametrise deformations of $T^3$ and special Lagrangian $3$-chains.

We finally turn to the problem of dualising the SYZ fibres in section~\ref{sec: Affine Structures and Semi-Flat Mirrors}. We apply the semi-flat prescription of Hitchin \cite{hitchin1997moduli} to dualise the SYZ fibres and propose a modified version of this procedure for the special Lagrangian $3$-chains. We find three Riemannian metrics on disjoint open subsets $U_0, U_{T^3}, U_\infty\subset\mathcal{B}$ that agree in value across the boundaries. However, their first derivatives differ and the metrics do not glue smoothly.

Before moving on, we point out that the $(\mathbb{Z}/2\mathbb{Z})^3$ action on $\mathcal{E}\times_{\mathbb{CP}^1}\widetilde{\mathcal{E}}$ acts non-trivially on $1$-chains in the elliptic fibres $E_u$ and $\widetilde{E}_{\frac{\phi}{u}}$. This means that $1$-chains in $E_u$ and $\widetilde{E}_{\frac{\phi}{u}}$ can close and become primitive $1$-cycles in the quotient. We will see the precise action in sections~\ref{subsec: The Symmetries} and~\ref{sec: Jacobians and Kahler Form} and note that the $1$-cycles in the quotient are primitive if we make the replacement
\begin{equation}
    G_2=\begin{pmatrix} 0 \\ 1\end{pmatrix}\otimes\begin{pmatrix} 0 \\ 1\end{pmatrix} \rightarrow \begin{pmatrix} 0 \\ \frac{1}{2}\end{pmatrix}\otimes\begin{pmatrix} 0 \\ \frac{1}{2}\end{pmatrix}~.
\end{equation}
The other fibre classes are determined by monodromy and conservation of fibre class at the junctions. To avoid carrying around factors of $1/2$ everywhere in this paper, we choose to work with closed cycles on $E_u$ and $\widetilde{E}_{\frac{\phi}{u}}$. However, the reader should keep this in mind when thinking about special Lagrangian submanifolds and chains in $X_\phi$.

\section{The Relevant Varieties and Their Symmetries}
\label{sec: The Relevant Varieties and Their Symmetries}
\subsection{The varieties}

The intersection of four generic quadrics in $\mathbb{CP}^7$ is a Calabi-Yau threefold \cite{Candelas:1985en,Strominger:1985it}. With some modifications, its mirror can be constructed with the method of Greene and Plesser \cite{Greene:1990ud}. A detailed computation can be found in \cite{Bonisch:2022mgw}. We summarise this computation here, add some details, and highlight the parts that are important for the remainder of this paper. 

Consider the intersection of four quadrics $W_\psi\subset\mathbb{CP}^7$, defined by
\begin{equation}
\label{eq: P_j definition}
    W_\psi:P_j=x_j^2+y_j^2-2\psi x_{j+1}y_{j+1}=0,
\end{equation}
where $[x_0,y_0,x_1,y_1,x_2,y_2,x_3,y_3]\in\mathbb{CP}^7$ are homogeneous coordinates and $\psi\in\mathbb{C}$ is a complex parameter.

There is a finite group $\Gamma$, which acts on $W_\psi$ and leaves the holomorphic $3$-form invariant. In this case, the relevant group $\Gamma\cong (\mathbb{Z}/4\mathbb{Z})^3$ is given by
\begin{equation}
\Gamma=\{\xi=(\xi_j)_{j=0,...,3}\in (\mu_4)^4\}/\mu_4^{\text{diag}}
\end{equation}
where $\mu_4$ is the group generated by the primitive fourth roots of unity. It acts on the homogeneous coordinates of $W_\psi$ by
\begin{equation}
    (x_j,y_j)\mapsto(\xi_j x_j,\xi_{j-1}^2\xi_j^{-1} y_j).
\end{equation}

It will be convenient to define and work with the complex parameter $\phi=\left(\frac{2}{\psi}\right)^4$ in place of $\psi$. Away from $\phi\in\left\{0,\pm2^4,\infty\right\}$, the quotient $W_\psi/\Gamma$ may be resolved to a smooth Calabi-Yau threefold $X$ with Hodge numbers $h^{2,1}(X)=1$ and $h^{1,1}(X)=65$.\footnote{We will often write $X_\phi$ when referring to a specific CY and $X$ when referring to a CY at generic $\phi$.}

We may also consider the partial quotient $W_\psi/\Gamma'$ by the subgroup $\Gamma'\subset\Gamma$, defined by
\begin{equation}
    \Gamma'=\{\xi\in\Gamma | \xi_j^2=\xi_{j+1}^2\}.
\end{equation}

The partial quotient $W_\psi/\Gamma'$ can be mapped to the fibred product of elliptic surfaces
\begin{equation}
    \widetilde{W}_\psi: \prod_{i=1}^4\left(Y_i-\frac{1}{Y_i}\right)=\left(\frac{2}{\psi}\right)^4=\phi
\end{equation}
by
\begin{equation}
\label{eq: Y_j definition}
    Y_j = \frac{x_j - i y_j}{x_j + i y_j}
\end{equation}
with the inverse
\begin{align}
    \begin{split}
    \label{eq: inverse from fibred product to partial quotient of W_psi}
        x_{j+1} &= \alpha_j x_j\sqrt{\frac{2}{i\psi}\frac{Y_j}{(Y_{j}+1)^2}\frac{Y_{j+1}+1}{Y_{j+1}-1}}\\
        y_{j} &= i x_j\left(\frac{Y_j-1}{Y_j+1}\right)
    \end{split}
\end{align}

where $j$ is defined modulo $4$ and $\alpha_j=\pm1$, where only three of the $\alpha_j$ can be chosen independently.
Note that different choices of $\alpha_j$ are related by $\Gamma'$ transformations, so equation~\eqref{eq: inverse from fibred product to partial quotient of W_psi} is single valued on $W_\psi/\Gamma'$.

We see the fibration structure of $\widetilde{W}_\psi$ by considering the two factors
\begin{equation}
     \prod_{i=1}^2\left(Y_i-\frac{1}{Y_i}\right)=u ~~~~~~~~~~~~ \text{and} ~~~~~~~~~~~~  \prod_{i=3}^4\left(Y_i-\frac{1}{Y_i}\right)=\frac{\phi}{u}
\end{equation}
separately, where $u$ is an inhomogeneous coordinate on $\mathbb{CP}^1$. The curves defined by the two factors are related to families of Legendre elliptic curves
\begin{align}
    \begin{split}
    \label{eq: the Legendre curves at u}
        E_u:y^2&=x(x-1)\left(x-\lambda(u)\right)\\
        \widetilde{E}_{\frac{\phi}{u}}:\widetilde{y}^2&=\widetilde{x}(\widetilde{x}-1)\left(\widetilde{x}-\lambda\left(\frac{\phi}{u}\right)\right)\\
    \end{split}
\end{align}
where
\begin{equation}
    \lambda(u) = 1-\left(\frac{u}{4}\right)^2.
\end{equation}
The precise maps are given by
\begin{align}
    \begin{split}
    \label{eq: Y_i in terms of x, xt, y, and yt}
        (Y_1,Y_2)=&\left( \frac{xu + 4y}{xu - 4y}, \frac{x(1-x)}{y}\right)\\
        (Y_3,Y_4)=&\left( \frac{\widetilde{x} \left(\frac{\phi}{u}\right)+4\widetilde{y}}{\widetilde{x} \left(\frac{\phi}{u}\right) -4\widetilde{y}}, \frac{\widetilde{x}(1-\widetilde{x})}{\widetilde{y}}\right),
    \end{split}
\end{align}
which can be inverted on a dense open set.

We will mostly work with the fibred product of elliptic surfaces
\begin{equation}
    \mathcal{E}\times_{\mathbb{CP}^1} \widetilde{\mathcal{E}} = \bigcup_{u\in\mathbb{CP}^1} E_u\times\widetilde{E}_{\frac{\phi}{u}}.
\end{equation}
This is a nodal fibred product of the type studied by Schoen \cite{Schoen1988} and later by Kapustka and Kapustka \cite{KapustkaKapustka2009}. We see from equation~\eqref{eq: the Legendre curves at u} that the singular elliptic fibres are located at $u\in\Delta=\left\{0,\pm 4,\pm\frac{\phi}{4},\infty\right\}$. These are the singularities indicated in figure~\ref{fig: complete SYZ Fibration}.

In summary, the various threefolds are related by
\begin{equation}
    \begin{tikzcd}[row sep=3em, column sep=3em]
  \mathcal{E}\times_{\mathbb{CP}^1} \widetilde{\mathcal{E}}\arrow[r, rightarrow,dashed] & \widetilde{W}_\psi \arrow[r, rightarrow,dashed]  & W_\psi/\Gamma'  \arrow[d,"8:1"] \\
   & & W_\psi/\Gamma \arrow[r, leftarrow,dashed] & X_\psi
\end{tikzcd}
\end{equation}
where the dashed arrows are invertible on dense open sets and the solid arrow is an eight to one cover.

\subsection{The symmetries}
\label{subsec: The Symmetries}
Note that the SYZ fibration proposed in section~\ref{subsec: introduction SYZ fibration} and represented by figure~\ref{fig: complete SYZ Fibration} is an SYZ fibration of an open subset of $\mathcal{E}\times_{\mathbb{CP}^1}\widetilde{\mathcal{E}}$. It turns out that this SYZ fibration is equivariant with respect to the group $\Gamma/\Gamma'\cong \left(\mathbb{Z}/2\mathbb{Z}\right)^3$, so we can take its quotient and define an SYZ fibration of an open subset of $X_\psi$. We will confirm this in sections~\ref{sec: Jacobians and Kahler Form} and~\ref{sec: The Networks and Special Lagrangian Submanifolds}.  For now, note that the action of $\Gamma/\Gamma'$ on $\widetilde{W}_\psi$ is generated by
\begin{align}
    \begin{split}
       g_1: (Y_1,Y_2,Y_3,Y_4)\mapsto&\left(\frac{1}{Y_1},Y_2,Y_3,\frac{1}{Y_4}\right)\\
        g_2:(Y_1,Y_2,Y_3,Y_4)\mapsto&\left(Y_1,\frac{1}{Y_2},\frac{1}{Y_3},Y_4\right)\\
        g_3:(Y_1,Y_2,Y_3,Y_4)\mapsto&\left(\frac{1}{Y_1},\frac{1}{Y_2},Y_3,Y_4\right).
    \end{split}
\end{align}
On $\mathcal{E}\times_{\mathbb{CP}^1}\widetilde{\mathcal{E}}$, this is equivalent to
\begin{align}
    \begin{split}
       g_1 &: ( x,y,\widetilde{x},\widetilde{y},u)\mapsto \left( x,y,\frac{\lambda\left(\frac{\phi}{u}\right)}{\widetilde{x}}, -\frac{\widetilde{y}\lambda\left(\frac{\phi}{u}\right)}{\widetilde{x}^2},-u\right) \\  
       g_2 &: ( x,y,\widetilde{x},\widetilde{y},u) \mapsto \left( \frac{\lambda(u)}{x} , -\frac{y\lambda(u)}{x^2} , \widetilde{x}, \widetilde{y},  -u \right)  \\
       g_3 &: ( x,y,\widetilde{x},\widetilde{y},u) \mapsto \left( \frac{\lambda(u)}{x} , -\frac{y\lambda(u)}{x^2} , \widetilde{x}, \widetilde{y},u\right).
    \end{split}
\end{align}

In particular, we expect that the projections of the relevant special Lagrangians to $\mathbb{CP}^1$ are invariant under $u\rightarrow-u$. This symmetry is clearly visible in figure~\ref{fig: complete SYZ Fibration} on page~\pageref{fig: complete SYZ Fibration}.

\subsection{The holomorphic $3$-form}
\label{subsec: the holomorphic 3-form}

The holomorphic $3$-form on $W_\psi$ is given by the residue of an $8$-form
\begin{equation}
    \label{eq: holomorphic 3-form on W_psi}
    \Omega(\psi) = \frac{8(2\psi)^4}{(2\pi i)^5}\int_{S^1\times\prod_{j=0}^3T({P_j)}} \frac{dx_0\wedge dy_0\wedge dx_1\wedge dy_1\wedge dx_2\wedge dy_2\wedge dx_3\wedge dy_3}{\prod_{j=0}^3 P_j}
\end{equation}
where $T(P_j)$ is a small contour around the $P_j=0$ locus. Integrating over the four $T(P_j)$ factors defines a $4$-form on an affine cone over $W_\psi$. The remaining $S^1$ integral is an integral over this scaling coordinate. Note that, by definition, the group $\Gamma$ leaves $\Omega(\psi)$ invariant.

We want to rewrite $\Omega(\psi)$ as a $3$-form on the fibred product of elliptic surfaces, so we define $s_j=(x_j+iy_j)^2$ and $Y_j$ as in \eqref{eq: Y_j definition}, and then compute
\begin{equation}
    \Omega(\psi) = -\frac{8}{(2\pi i)^5}\frac{1}{\phi}\int_{S^1\times\prod_{j=0}^3T({P_j)}} \frac{dY_1\wedge dY_2\wedge dY_3\wedge dY_4 \wedge ds_0\wedge ds_1\wedge ds_2\wedge ds_3}{\prod_{j=0}^3 P_j}.
\end{equation}
The polynomials $P_j$ in \eqref{eq: P_j definition} are linear in $s_j$, so we can integrate them out and find
\begin{equation}
\label{eq: Omega as a residue of a 4-form in Y_j}
    \Omega(\psi)=\frac{16}{2\pi i}\int_{T\left(\det \left(\frac{\partial P_i}{\partial s_j}\right)\right)}\frac{dY_1\wedge dY_2\wedge dY_3\wedge dY_4}{\phi \det \left(\frac{\partial P_i}{\partial s_j}\right)},
\end{equation}
where 
\begin{equation}
    \phi \det \left(\frac{\partial P_i}{\partial s_j}\right)=\phi\prod_{j=1}^4Y_j-\prod_{j=1}^4\left(Y_j^2-1\right)
\end{equation}

Now consider the expression
\begin{equation}
\label{eq: Omega as a residue involving Y_i and u_j}
    \Omega(\psi)=\frac{16}{(2\pi i)^3}\int_{T(F)\times T(G)\times T(H)}\frac{dY_1\wedge dY_2\wedge dY_3\wedge dY_4\wedge du_1\wedge du_2\,u_3}{FGH}
\end{equation}
where
\begin{align}
    \begin{split}
        F &= u_1\prod_{j=1}^2Y_j-u_3\prod_{j=1}^2(1-Y_j^2) \\
        G &= u_2\prod_{j=3}^4Y_j-u_1 \prod_{j=3}^4(1-Y_j^2) \\
        H &= -u_2+\phi u_3~.
    \end{split}
\end{align}
We recover the expression in \eqref{eq: Omega as a residue of a 4-form in Y_j} by using the following trick. We note that the integrand in \eqref{eq: Omega as a residue involving Y_i and u_j} is invariant under scaling of $u_i$, so we are free to introduce unity as $\frac{1}{2\pi i}\int_{T(u_3)}\frac{du_3}{u_3}=1$. We can then change variables, integrate out $dF\wedge dG\wedge dH$, and recover \eqref{eq: Omega as a residue of a 4-form in Y_j}. 

Finally, we use the scale invariance of the integrand to set $u_3=1$ and note that
\begin{equation}
    \Omega(\psi)=16\left(\frac{1}{2\pi i}\int_{T(F)}\frac{dY_1\wedge dY_2}{F|_{u_1=u,u_3=1}}\right)\wedge \left(\frac{1}{2\pi i}\int_{T(G)}\frac{dY_3\wedge dY_4}{G|_{u_1=1,u_2=\frac{\phi}{u}}}\right) \wedge \frac{du}{u}.
\end{equation}
We can now use equation~\eqref{eq: Y_i in terms of x, xt, y, and yt} to change variables and show that
\begin{equation}
    \Omega(\psi)=\frac{dx}{y}\Bigg\vert_{E_u}\wedge \frac{d\widetilde{x}}{\widetilde{y}}\Bigg\vert_{\widetilde{E}_{\frac{\phi}{u}}}\wedge\frac{du}{u},
\end{equation}
which has the form that was mentioned in section~\ref{sec: Overview}. Because $\Omega$ depends only on the combination $\phi=\left(\frac{2}{\psi}\right)^4$, we will abuse notation and often write $\Omega(\phi)$ instead of $\Omega(\psi)$. We will do the same with $X_\psi$ and often write $X_\phi$.

Let $q$ denote the $(\mathbb{Z}/2\mathbb{Z})^3$ quotient map on the common smooth locus of $\mathcal{E}\times_{\mathbb{CP}^1}\widetilde{\mathcal{E}}$ and $X_\phi$. The holomorphic $3$-form $\Omega_{X_\phi}$ on $X_\phi$ is related to $\Omega$ by
\begin{equation}
    q^*\Omega_{X_\phi}=8\Omega(\phi)~.
\end{equation}
As we will see in sections~\ref{subsec: Periods of holomorphic 3-form} and~\ref{subsec: SYZ fibres}, the normalisation of $\Omega_{X_\phi}$ is fixed by the requirement that the unique holomorphic integral period of $\Omega_{X_\phi}$ has leading term $(2\pi i)^3$ at $\phi$=0.

\section{Period Integrals}

\subsection{Periods of elliptic curves}
\label{subsec: Elliptic periods}

The periods of the Legendre family of elliptic curves are standard elliptic integrals. For the family of elliptic curves, defined by
\begin{equation}
    E_u:y^2z=x(x-z)\left(x-\lambda(u)z\right);~~~~~~~~~~~~\lambda(u)=1-\frac{u^2}{4^2},
\end{equation}
it is straightforward to find generators $A,B\in H_1(E_u,\mathbb{Z})$. We represent $E_u$ by a double cover of the complex $x$-plane with branch points at $x\in\{0,\lambda(u),1,\infty\}$. For $u\in\mathbb{R}$ such that $0<u<4$, we choose a branch cut along the negative real axis, from $x=-\infty$ to $x=0$. The second branch cut connects $x=\lambda(u)$ to $x=1$ along the real axis. We represent $A$ by a clockwise contour, which encircles the branch points $x=\lambda(u)$ and $x=1$. The homology class $B$ is represented by a counter-clockwise contour, which encircles the branch points $x=0$ and $x=\lambda(u)$. 

A variation of the parameter $u$ will vary the location of the branch points, so the $A$ and $B$ contours must be deformed to avoid them. We pick a contour that starts from a point $u_0\in\mathbb{R}$ such that $0<u_0<4$, then moves to the upper-half $u$-plane, encircles a single singularity $u_*\in\{0,\pm 4,\infty\}$ in an anti-clockwise fashion, and then returns to $u_0$. This leads to monodromy matrices $m_{u_*}$, such that
\begin{equation}
    \begin{pmatrix}
        A\\
        B
    \end{pmatrix}
    \mapsto m_{u_*} \begin{pmatrix}
        A\\
        B
    \end{pmatrix}.
\end{equation}
With some patience, the reader can draw representative $A$ and $B$ contours on the complex $x$-plane and confirm that
\begin{equation}
\label{eq: mono mats for elliptic PF equation}
    m_{-4}=\begin{pmatrix} 5 & -2 \\ 8 & -3\end{pmatrix},~~~~~~m_{0} = \begin{pmatrix} 1 & 0 \\ 4 & 1 \end{pmatrix},~~~~~~\text{and}~~~~~~m_{4} = \begin{pmatrix} 1 & -2\\ 0 & 1\end{pmatrix}~.
\end{equation}
The monodromy matrix around $u=\infty$ is given by $m_\infty=(m_{-4}m_0m_4)^{-1}$.

If the reader objects to excessive drawing, the monodromy matrices can be computed more systematically by noting that, as $u$ is varied in a closed loop, the motion of the branch points in time defines a braid. We can identify each generator of $\pi_1(\mathbb{CP}^1\backslash\{0,\pm4,\infty\},u_0)$ with an element of $B_3$ (the braid group of $3$ strands) and find the subgroup they generate. The braid group acts on elements of $\pi_1(\mathbb{CP}^1\backslash\{0,\lambda(u),1,\infty\},x_0)$, which leads to the above monodromy matrices \cite{artin1947theory}.

Note that $A$ and $B$ are vanishing cycles at $u=0$ and $u=4$, respectively (they can be shrunk down to a point). It follows that the periods over $A$ and $B$ are holomorphic at $u=0$ and $u=4$, respectively. Their series expansions are readily computable from the integrals
\begin{equation}
\label{eq: integrals for varpi of u}
    \varpi(u)=\begin{pmatrix} \int_A \frac{dx}{y(u)}\big|_{E_u}\\ \int_B \frac{dx}{y(u)}|_{E_u}\end{pmatrix}=\begin{pmatrix}2i\int_{\lambda(u)}^1\frac{dx}{\sqrt{x(1-x)(x-\lambda(u))}}\\ -2\int_0^{\lambda(u)}\frac{dx}{\sqrt{x(x-1)(x-\lambda(u))}}
    \end{pmatrix}.
\end{equation}
which give 
\begin{equation}
    \label{eq: varpi(u) with holomorphic A and B periods}
    \varpi(u)=\sum_{n=0}^\infty \binom{2n}{n}^2\begin{pmatrix}2\pi i (u/16)^{2n}\\ -\frac{2\pi}{4^{2n}}  \left(1-\frac{u^2}{4^2}\right)^n\end{pmatrix}
\end{equation}
The expression for the $A$ period can be derived by first changing the integration variable to $x=1-\left(\frac{u}{4}\right)^2x'$, expanding the integrand as a power series in $u^2$, and then evaluating the resulting integrals with the identity
\begin{equation}
    \int_0^1\frac{(x')^n dx'}{\sqrt{x'(1-x')}}=\pi \binom{2n}{n}\frac{1}{4^n}.
\end{equation}
A similar computation, with $x=\lambda(u)x'$, yields the series expansion of the $B$-period.

The periods $\varpi(u)$ are annihilated by the Picard-Fuchs differential operator
\begin{equation}
\label{eq: pullback of L_A}
    \theta_u^2-\left(\frac{u}{4}\right)^2\left(\theta_u+1\right)^2
\end{equation}
where $\theta_u=u\frac{d}{du}$. The singularity structure of the periods is summarised by the Riemann symbol
\begin{equation}
    \label{eq: R-symbol for pullback of L_A}
    \mathcal{P}\left\{\begin{array}{c c c} 0 & \pm 4 & \infty\\
    \hline
    0 & 0 & 1\\
    0 & 0 & 1\\
    \end{array}~; u\right\}
\end{equation}
and the periods undergo monodromy
\begin{equation}
    \varpi(u)\mapsto m_{u_*}\varpi(u)
\end{equation}
when analytically continued in an anti-clockwise loop around a singular point $u_*$.

It is helpful to have an expansion of both periods around $u=0$. This is given by
\begin{equation}
\label{eq: varpi(u) around u=0}
     \varpi(u)=
    \begin{pmatrix} 2\pi i & 0\\ -2\log 2^8 & 4\end{pmatrix}
     \left(\begin{array}{l}f_0(u) \\ f_0(u)\log(u) + f_1(u)\end{array}\right)
\end{equation}
where
\begin{align}
    \label{eq: f_j for pullback of L_A}
    \begin{split}
   f_0(u)&=\sum_{n=0}^\infty \binom{2n}{n}^2\left(\frac{u}{16}\right)^{2n}=1+\frac{u^2}{64}+\frac{9 u^4}{16384}+\frac{25
   u^6}{1048576}+\frac{1225 u^8}{1073741824}+\ldots\\
    f_1(u)&=2\sum_{n=0}^\infty\binom{2n}{n}^2\left(H_{2n}-H_n\right)\left(\frac{u}{16}\right)^{2n}=\frac{u^2}{64}+\frac{21
   u^4}{32768}+\frac{185
   u^6}{6291456}+\ldots~.
    \end{split}
\end{align}
and $H_n=\sum_{k=1}^n\frac{1}{k}$ is the $n^{\text{th}}$ harmonic number and $H_0=0$. The diagonal terms and the $0$ in the change of basis matrix in equation~\eqref{eq: varpi(u) around u=0} follow from equation~\eqref{eq: varpi(u) with holomorphic A and B periods} and the monodromy matrix $m_0$ in equation~\eqref{eq: mono mats for elliptic PF equation}. The other off-diagonal term is fixed by the observation that the $B$ period is holomorphic at $u=4$ while the $A$ period must have a logarithmic singularity there. We look for some constant $c\in\mathbb{C}$ such that the series
\begin{equation}
    c\,f_0(u)+4f_0(u)\log(4) + 4f_1(u)
\end{equation}
converges at $u=4$. The high order terms in this sum are approximated by Stirling's formula and the identity
\begin{equation}
    H_n= \log n+\gamma+\frac{1}{2n}+\mathcal{O}\left(\frac{1}{n^2}\right),
\end{equation}
where $\gamma$ is the Euler–Mascheroni constant. Stirling's formula implies that
\begin{equation}
    \binom{2n}{n}^2\left(\frac{4}{16}\right)^{2n}\sim\frac{1}{\pi n},
\end{equation}
 so the terms in the sum decay like $\frac{1}{n^2}$ when $c=-2\log 2^8$ and $u=4$. By the comparison test, the series is absolutely convergent at $u=4$, so $c$ must be the non-zero off diagonal term in the change of basis matrix in equation~\eqref{eq: varpi(u) around u=0}.

The other family of elliptic curves we consider in this paper is defined by
\begin{equation}
    \widetilde{E}_{\frac{\phi}{u}}:\widetilde{z}\widetilde{y}^2=\widetilde{x}\left(\widetilde{x}-\widetilde{z}\right)\left(\widetilde{x}-\lambda\left(\frac{\phi}{u}\right)\widetilde{z}\right),
\end{equation}
and the associated period integrals at large $u$ are given by
\begin{equation}
\label{eq: tilde elliptic periods expansion}
     \widetilde{\varpi}\left(\frac{\phi}{u}\right)=
     \begin{pmatrix} 2\pi i & 0\\ -2\log 2^8 & 4\end{pmatrix}
     \left(\begin{array}{l}f_0\left(\frac{\phi}{u}\right) \\ f_0\left(\frac{\phi}{u}\right)\log\left(\frac{\phi}{u}\right) + f_1\left(\frac{\phi}{u}\right)\end{array}\right).
\end{equation}
For $\phi\in\mathbb{R}$ such that $0<\phi<16$, all of the series expansions in \eqref{eq: varpi(u) around u=0} and \eqref{eq: tilde elliptic periods expansion} converge in the interval $\frac{\phi}{4}<u<4$. The periods at all other values of $\phi$ and $u$ are determined by analytic continuation from this interval. 

The monodromy matrices of $\widetilde{\varpi}$ are generated by
\begin{equation}
\label{eq: mono mats for varpi tilde with positive phi}
    \widetilde{m}_{-\frac{\phi}{4}}=\begin{pmatrix} -3 & -2 \\ 8 & 5\end{pmatrix},~~~~~~\widetilde{m}_{0} = \begin{pmatrix} -3 & -4 \\ 4 & 5 \end{pmatrix},~~~~~~\text{and}~~~~~~\widetilde{m}_{\frac{\phi}{4}} = \begin{pmatrix} 1 & -2\\ 0 & 1\end{pmatrix}~.
\end{equation}

We use the Picard-Lefschetz formula to read off the vanishing cycles at each of the singularities in $\Delta=\left\{0,\pm\frac{\phi}{4},\pm 4,\infty\right\}$ from the monodromy matrices in equations~\eqref{eq: mono mats for elliptic PF equation} and~\eqref{eq: mono mats for varpi tilde with positive phi}.

If $m_{u_*}\gamma=\gamma$ for some $\gamma\in\mathbb{Z}^2$, then the integral over the vanishing cycle is given by 
\begin{equation}
\label{eq: gammaT Sigma varpi}
    \gamma^T\Sigma_2\varpi(u)~.
\end{equation} 
More precisely, the components of $\gamma\in\mathbb{Z}^2$ are the periods of the Poincar\'e dual of the vanishing cycle in $H_1(E_u,\mathbb{Z})$. The periods $\gamma$ are computed in the same basis of $A$ and $B$ cycles that were used to compute $\varpi(u)$, so we can use the Riemann bilinear relations to rewrite the integral over the vanishing cycle as in equation~\eqref{eq: gammaT Sigma varpi}.

Finally, we note that the operator in equation~\eqref{eq: pullback of L_A} is hypergeometric after a change of variables, so \eqref{eq: varpi(u) with holomorphic A and B periods} and standard connection formulae for $_2F_1$ imply the change of basis/monodromy matrices computed in this section \cite{NIST:DLMF:15}. The periods are given by
\begin{equation}
    \varpi(u)=(2\pi i)\begin{pmatrix} {}_2F_1\left(\frac{1}{2}, \frac{1}{2}, 1,\left(\frac{u}{4}\right)^2\right) \\ i\,{}_2F_1\left(\frac{1}{2}, \frac{1}{2}, 1,1-\left(\frac{u}{4}\right)^2\right) \end{pmatrix}
\end{equation}
where $_2F_1$ is the Gauss hypergeometric function.

\subsection{Complex conjugation matrices $f^*_\infty\otimes\widetilde{f}^*_\infty$}
\label{subsec: Complex conjugation matrices}

If $\phi\in\mathbb{R}$ and $u\in\mathbb{R}$, both of the elliptic fibres $E_u$ and $\widetilde{E}_{\frac{\phi}{u}}$ are invariant under the complex conjugation map that acts on their homogeneous coordinates. The pull-backs of the complex conjugation maps define
\begin{equation}
    f_{\infty}^* :H^1(E_u,\mathbb{Z})\rightarrow H^1(E_u,\mathbb{Z}) ~~~~~ \text{and} ~~~~~
    \widetilde{f}_{\infty}^*:H^1\left(\widetilde{E}_{\frac{\phi}{u}},\mathbb{Z}\right)\rightarrow H^1\left(\widetilde{E}_{\frac{\phi}{u}},\mathbb{Z}\right)
\end{equation}
which can be computed from the periods at $u$. We abuse notation and identify $f_\infty^*$ and $\widetilde{f}_\infty^*$ with the matrices
\begin{equation}
    f_{\infty}^*\varpi(u)=\overline{\varpi(u)} ~~~~~ \text{and} ~~~~~ \widetilde{f}_\infty^*\widetilde{\varpi}\left(\frac{\phi}{u}\right)=\overline{\widetilde{\varpi}\left(\frac{\phi}{u}\right)}
\end{equation}

The matrices $f_\infty^*$ and $\widetilde{f}_\infty^*$ are constant on the real $u$-line between any two adjacent singularities. The monodromy of the periods requires that they change as one crosses a singularity. For example, for $0<\phi<16$, we have
\begin{equation}
    f_\infty^*=\begin{cases} 
    \begin{pmatrix} 3 & -2 \\ 4 & -3\end{pmatrix}~, & \text{if}~ u\in(-\infty,-4) \\[20pt]
    \begin{pmatrix} -1 & 0 \\ -4 & 1\end{pmatrix}~, & \text{if}~ u\in(-4,0) \\[20pt]
    \begin{pmatrix} -1 & 0 \\ 0 & 1\end{pmatrix}~, & \text{if}~ u\in(0,4) \\[20pt]
    \begin{pmatrix} -1 & 2 \\ 0 & 1\end{pmatrix}~, & \text{if}~ u\in(4,\infty) 
    \end{cases} 
    ~~ \text{and} ~~
    \widetilde{f}_\infty^*=\begin{cases} 
    \begin{pmatrix} -1 & 0 \\ 4 & 1\end{pmatrix}~, & \text{if}~ u\in\left(-\infty,-\frac{\phi}{4}\right) \\[20pt]
    \begin{pmatrix} 3 & 2 \\ -4 & -3\end{pmatrix}~, & \text{if}~ u\in\left(-\frac{\phi}{4},0\right) \\[20pt]
    \begin{pmatrix} -1 & -2 \\ 0 & 1\end{pmatrix}~, & \text{if}~ u\in\left(0,\frac{\phi}{4}\right) \\[20pt]
    \begin{pmatrix} -1 & 0 \\ 0 & 1\end{pmatrix}~, & \text{if}~ u\in\left(\frac{\phi}{4},\infty\right) 
    \end{cases}
\end{equation}

There are a number of ways we can compute the matrices $f_\infty^*$ and $\widetilde{f}_\infty^*$ listed above. For example, we can identify a basis of $A$ and $B$ cycles in a double cover of the complex $x$-plane (as in subsection~\ref{subsec: Elliptic periods}) and consider how complex conjugation acts on these homology classes when $u$ is valued in any of the above intervals. Alternatively, we might study the analytic continuation of hypergeometric functions with the help of Mellin-Barnes integrals. 

We find it easiest to simply compute the periods numerically from $u\in\left(\frac{\phi}{4},4\right)$ to another interval on the real $u$-line. We do this by numerically integrating the Picard-Fuchs equation~\eqref{eq: pullback of L_A} along the upper-half $u$-plane. Because the components of $f_\infty^*$ and $\widetilde{f}_\infty^*$ must be integers, a single decimal place of precision is sufficient for identifying the relevant matrices. Moreover, Mezzarobba's SageMath package \cite{Mezzarobba2016} provides rigorous error bounds for numerical connection matrices, so this approach for computing $f_\infty^*$ and $\widetilde{f}_\infty^*$ is, in fact, rigorous.

\subsection{Periods of Calabi-Yau threefolds}
\label{subsec: Periods of holomorphic 3-form}

Before we can study the special Lagrangian fibration of $\mathcal{E}\times_{\mathbb{CP}^1}\widetilde{\mathcal{E}}$ and $X_\phi$, we will need the periods
\begin{equation}
\Pi(\phi)=\begin{pmatrix}\int_{A_I}\Omega_{X_\phi}(\phi) \\ \int_{B^I}\Omega_{X_\phi}(\phi)\end{pmatrix}
\end{equation}
where $\Omega_{X_\phi}(\phi)$ is the holomorphic $3$-form on $X_\phi$ and $A_I,B^J\in H_3\left(X_\phi,\mathbb{Z}\right)$ are generators which satisfy $A_I\cap B^J=-B_J\cap A^I=\delta_I^J$. Note that $b_3(X_\phi)=4$, so $I,J\in\{0,1\}$.

Intersections of four quadrics in $\mathbb{CP}^7$ were among the first known examples of Calabi-Yau threefolds \cite{Candelas:1985en,Strominger:1985it}. If, instead of $\phi$, we use the parameter $\varphi=\left(\frac{\phi}{2^8}\right)^2$, the Picard-Fuchs operator is given by\footnote{Almkvist, Enckevort, van Straten and Zudilin have compiled a list of fourth order, linear
differential operators of ``Calabi-Yau type" \cite{AESZ2010}. This particular operator is the third entry in their list. For this reason, it is sometimes referred to as AESZ 3.}
\begin{equation}
\label{eq: AESZ 3}
    \theta_\varphi^4-2^8\varphi\left(\theta_\varphi+\frac{1}{2}\right)^4
\end{equation}
where $\theta_{\varphi}=\varphi\frac{d}{d\varphi}$ and the associated Riemann symbol is given by
\begin{equation}
    \mathcal{P}\left\{\begin{array}{c c c} 0 & 1/2^8 & \infty\\
    \hline
    0 & 0 & 1/2\\
    0 & 1 & 1/2\\
    0 & 1 & 1/2\\
    0 & 2 & 1/2
    \end{array}~; \varphi\right\}~.
\end{equation}

When working with the fibred product $\mathcal{E}\times_{\mathbb{CP}^1}\widetilde{\mathcal{E}}$, described in section~\ref{sec: The Relevant Varieties and Their Symmetries}, $\phi$ is the more natural parameter. In this parameter, the Picard-Fuchs operator becomes
\begin{equation}
\label{eq: pullback of AESZ 3}
    \mathcal{L}=\theta_\phi^4-\frac{\phi^2}{2^8}\left(\theta_\phi+1\right)^4
\end{equation}
and the associated Riemann symbol is given by
\begin{equation}
    \mathcal{P}\left\{\begin{array}{c c c} 0 & \pm 16 & \infty\\
    \hline
    0 & 0 & 1\\
    0 & 1 & 1\\
    0 & 1 & 1\\
    0 & 2 & 1
    \end{array}~; \phi\right\}~.
\end{equation}

The ordinary differential equation $\mathcal{L}\Pi(\phi)=0$ is straightforward to solve around $\phi=0$ by the method of Frobenius. The solutions are given by
\begin{equation}
    \Pi(\phi)=\rho\Pi^{(Frob)}(\phi)
\end{equation}
where $\rho$ is a $4\times 4$ matrix that encodes the choice of basis and, for $j\in\{0,1,2,3\}$,
\begin{equation}
    \Pi^{(Frob)}_j(\phi)=\sum_{k=0}^j\binom{j}{k}F_k(\phi)\log^{j-k}(\phi)
\end{equation}
are the solutions that one obtains by applying the Frobenius method. The $F_j(\phi)$ are power series in $\phi$ with coefficients that are determined recursively by the Picard-Fuchs equation. We give a closed form expression for $F_0$ and the first few terms for the remaining $F_j$. They are
\begin{align}
    \label{eq: F_j for pullback of AESZ3}
    \begin{split}
            F_0(\phi)&=\sum_{n=0}^\infty \binom{2n}{n}^4\left(\frac{\phi}{2^8}\right)^{2n}=1+\frac{\phi ^2}{4096}+\frac{81 \phi ^4}{268435456}+\frac{625 \phi ^6}{1099511627776}+\ldots\\
             F_1(\phi)&=\frac{\phi ^2}{2048}+\frac{189 \phi
   ^4}{268435456}+\frac{4625 \phi ^6}{3298534883328}+\frac{22852375 \phi
   ^8}{6917529027641081856}+\ldots\\
   F_2(\phi)&=\frac {\phi ^2} {4096}+\frac {729 \phi
       ^4} {1073741824}+\frac {63925 \phi ^6} {39582418599936}+\frac {687049825 \phi
       ^8} {166020696663385964544}+\ldots\\
       F_3(\phi)&=-\frac {3\phi^2} {4096}-\frac {1611\phi^4} {2147483648}-\frac {80735\phi^6} {79164837199872}+\ldots~.
    \end{split}
\end{align}

It is important that we choose the matrix $\rho$ so that the solutions $\Pi(\phi)$ are integrals of $\Omega_{X_\phi}(\phi)$ over a set of $A^I$ and $B_J$ cycles that intersect as $A_I\cap B^J=-B^J\cap A_I=\delta_I^J$. This lets us use Riemann-bilinear identities like
\begin{equation}
    i\int_{X_\phi}\Omega_{X_\phi}(\phi)\wedge\overline{\Omega_{X_\phi}(\phi)}=-i\Pi(\phi)^\dagger\Sigma_4\Pi(\phi)
\end{equation}
to rewrite an integral over all of $X_\phi$ as a bilinear in the periods. The matrix $\Sigma_4$ is the $4\times 4$ symplectic matrix
\begin{equation}
    \Sigma_4=\begin{pmatrix} 0 & I_2\\-I_2 & 0\end{pmatrix}.
\end{equation}
Identities of this kind will be used repeatedly throughout this paper.

In section~\ref{subsec: Elliptic periods}, we were able to compute the matrix $\rho$ for a family of elliptic curves by explicitly identifying $A$ and $B$ cycles on the elliptic curves and directly evaluating the integrals of the holomorphic $1$-form. Finding the analogous  $3$-cycles on a Calabi-Yau threefold is much more difficult. Fortunately, there is a way to circumvent this problem.

In their seminal paper \cite{Candelas:1990rm}, Candelas, de la Ossa, Green, and Parkes used an earlier four-loop $\beta$-function computation of Grisaru, van de Ven, and Zanon \cite{Grisaru:1986px} to determine the pre-potential near a large volume point that is mirror to a MUM point like $\phi=0$. The pre-potential is a rational function of the periods and is naturally expressed in a ``flat coordinate" that is also a ratio of periods.\footnote{If $\Pi(\phi)=\left(\mathcal{F}_I(\phi), X^I(\phi)\right)^T$, then the pre-potential $\mathcal{F}$ is given by $2\mathcal{F}=X^I\mathcal{F}_I$.
}
The leading terms of this pre-potential are determined by invariants of the mirror manifold (Chern classes and intersection numbers) and this can be used to determine the matrix $\rho$ up to an overall scalar multiple and left multiplication by an $Sp(4,\mathbb{Z})$ matrix (see \cite{Braun:2015jdy} for a few detailed examples). In our case, we find
\begin{align}
\label{eq: rho matrix for pullback of AESZ 3}
\begin{split}
    \rho= (2\pi i)^3&\begin{pmatrix} 
    \frac{\zeta(3)}{(2\pi i)^3}\chi(X^\vee) & \frac{c_2(X^\vee)\cdot H}{24(2\pi i)} & 0 & \frac{H^3}{3!(2\pi i)^3}\\
    \frac{c_2(X^\vee)\cdot H}{24} & \frac{\sigma}{2(2\pi i)} & -\frac{H^3}{2!(2\pi i)^2} & 0\\
    1 & 0 & 0 & 0\\
    0 & \frac{1}{2\pi i} & 0 & 0
    \end{pmatrix}\\[5pt]
    &\times \begin{pmatrix} 
    1 & 0 & 0 & 0\\
    2\log\frac{1}{2^8} & 2 & 0 & 0\\
    2^2\log^2\frac{1}{2^8} & 2^3 \log\frac{1}{2^8} & 2^2 & 0\\
    2^3 \log^3\frac{1}{2^8} & 2^3\cdot 3 \log^2\frac{1}{2^8} &  2^3\cdot 3\log\frac{1}{2^8} & 2^3
    \end{pmatrix}
\end{split}
\end{align}
where $\chi(X^\vee)$ is the Euler characteristic of the mirror manifold $X^\vee$, $c_2(X^\vee)$ is its second Chern class, and $H\in H^2(X^\vee,\mathbb{Z})$ is a generator (recall that $b_2(X^\vee)=1$).\footnote{Note that the right matrix factor of $\rho$ would be absent if we used the most natural coordinate $\varphi$ on the complex structure moduli space. When we pull-back to the $\mathbb{CP}^1$ parametrised by $\phi$, the logarithmic periods lead to the right matrix factor in equation~\eqref{eq: rho matrix for pullback of AESZ 3}.} The remaining entry $\sigma$ is determined by
\begin{equation}
    \sigma = \begin{cases} ~0& \text{if $H^3$ is even}\\ ~1& \text{if $H^3$ is odd}.\end{cases}.
\end{equation}
A discussion of this term can be found in appendix B of \cite{Bonisch:2022slo}. When $X^\vee$ is a generic intersection of four quadrics in $\mathbb{CP}^7$, the invariants are given by $\chi(X^\vee)=-128$, $c_2(X^\vee)\cdot H=64$, and $H^3=16$ \cite{ChenYangYui2008}.

Recall that the intersection condition $A_I\cap B^J=-B^J\cap A_I=\delta_I^J$ implies that the monodromy matrices of $\Pi(\phi)$ are valued in $Sp(4,\mathbb{Z})$. We choose a base point $\phi_0$ in the upper-half $\phi$-plane and choose all the branch cuts along the lower-half $\phi$ plane. If $\phi$ is continued in an anti-clockwise loop that encloses a single singular point $\phi_*$, the periods transform as
\begin{equation}
    \Pi(\phi)\mapsto M_{\phi_*}\Pi(\phi), ~~~~~~~~~ \text{where} ~~~~~~~ M_{\phi_*}\in Sp(4,\mathbb{Z})
\end{equation}

The Picard-Fuchs operator in equation~\eqref{eq: AESZ 3} is hypergeometric with a MUM point at $\varphi=0$. At this MUM point, there is a basis of solutions, determined by the left factor of equation~\eqref{eq: rho matrix for pullback of AESZ 3}, with monodromy matrices in $Sp(4,\mathbb{Z})$ \cite{ChenYangYui2008}. It follows that the periods $\Pi(\phi)$ also have monodromy matrices in $Sp(4,\mathbb{Z})$.

We compute the monodromy matrices $M_{\phi_*}$ by numerically integrating the Picard-Fuchs equation. Because we know a-priori that the monodromy matrices have entries in $\mathbb{Z}$, a single decimal place of certified precision is enough for a rigorous computation. We once again use Mezzarobba's SageMath package \cite{Mezzarobba2016} and find

\begin{equation}
\label{eq: monodromy matrices for pullback of AESZ3}
    \begin{alignedat}{2}
        M_{-16}&=\left(
\begin{array}{cccc}
 -7 & -8 & 64 & -64 \\
 8 & 9 & -64 & 64 \\
 -1 & -1 & 9 & -8 \\
 -1 & -1 & 8 & -7 \\
\end{array}
\right),
~~~~~~~~~~~~~~~~~~~M_{0}=&&\left(
\begin{array}{cccc}
 1 & -2 & 32 & 32 \\
 0 & 1 & -32 & -32 \\
 0 & 0 & 1 & 0 \\
 0 & 0 & 2 & 1 \\
\end{array}
\right)~\\
M_{16}&=\left(
\begin{array}{cccc}
 1 & 0 & 0 & 0 \\
 0 & 1 & 0 & 0 \\
 -1 & 0 & 1 & 0 \\
 0 & 0 & 0 & 1 \\
\end{array}
\right),~~M_{\infty}=(M_{-16}M_{0}M_{16})^{-1}=&&\left(
\begin{array}{cccc}
 -7 & -6 & 32 & -32 \\
 -8 & -7 & 32 & -32 \\
 -6 & -5 & 25 & -24 \\
 -1 & -1 & 6 & -7 \\
\end{array}
\right)~.
\end{alignedat}
\end{equation}

\section{Jacobians, K\"ahler forms, and $(\mathbb{Z}/2\mathbb{Z})^3$ symmetries}
\label{sec: Jacobians and Kahler Form}

The goal of this paper is to find and study special Lagrangian submanifolds that are relevant for the SYZ proposal. We know the holomorphic $3$-form explicitly, but we still need a K\"ahler form. Ideally, we would use a Ricci-flat Calabi-Yau metric to define the K\"ahler form, but we do not know one explicitly. Instead, we note that there is a natural singular K\"ahler form on an elliptic surface \cite{berndt1982arithmetique,Yang2007InvariantMetrics}. This, in turn, defines a K\"ahler form on the fibred product of elliptic surfaces. We slightly modify this K\"ahler form so that it is Ricci-flat and confirm that it is invariant under the symmetries described in section~\ref{subsec: The Symmetries}.

Consider the elliptic surface
\begin{equation}
    \mathcal{E}\xrightarrow{\pi}\mathbb{CP}^1,~~~~~~~~\pi^{-1}(u)=E_u,
\end{equation}
where $E_u$ is an elliptic curve, which we choose to be
\begin{equation}
    E_u:zy^2=x(x-z)\left(x-\lambda(u)z\right),~~~~~~~\text{and}~~~~~~~\lambda(u)=1-\frac{u^2}{4^2}~.
\end{equation} 
There are singular fibres at $\left\{0,\pm4,\infty\right\}\subset\mathbb{CP}^1$ and an invertible map 
\begin{equation}
    \mathcal{E}\backslash\pi^{-1}\left(\left\{0,\pm4,\infty\right\}\right)\rightarrow\frac{\mathbb{H}\times \mathbb{C}}{(\Gamma^1(4)\cap\Gamma_0(2)) \ltimes \mathbb{Z}^2}
\end{equation}
can be defined by period and Abel-Jacobi maps, where $\mathbb{H}$ is the upper half-plane and 
\begin{equation}
    \Gamma^1(4)\cap\Gamma_0(2)\subset SL(2,\mathbb{Z})
\end{equation}
is isomorphic to the group generated by the monodromy matrices in equation~\eqref{eq: mono mats for elliptic PF equation}.\footnote{$\Gamma_0(N)$ and $\Gamma_1(N)$ are the standard congruence subgroups of $SL(2,\mathbb{Z})$ \cite{DiamondShurman2005}. The subgroups with raised indices use transposed matrices. 
}
For $u\in\mathbb{CP}^1$ and $pt\in \pi^{-1}(u)$, the map is given by $\tau(u)\in\mathbb{H}$ and $z(u,pt)\in\mathbb{C}$ where
\begin{equation}
    \tau(u)=\frac{\varpi_1(u)}{\varpi_0(u)}~~~~~~~\text{and}~~~~~~~
     z(u,pt)=\frac{1}{\varpi_0(u)}
     \int_0^{pt}\frac{dx}{y(u)}~.
\end{equation}
and $\varpi(u)=\left(\varpi_0(u),\varpi_1(u)\right)^T$ are the elliptic $A$ and $B$ periods.

These maps are well-defined because any ambiguity introduced by the choice of integration contour and the multi-valuedness of the periods is compensated by the action of (the subgroup of) the Jacobi group $SL(2,\mathbb{Z})\ltimes \mathbb{Z}^2$. This action is given by
\begin{equation}
 (\tau,z) \mapsto \left( \ \frac{a\tau + b}{c\tau + d},\frac{z+m\tau+n}{c\tau + d} \right)
\end{equation}
where
\begin{equation}
    \begin{pmatrix} a & b\\ c &d \end{pmatrix}\in \Gamma^1(4)\cap\Gamma_0(2)\subset SL(2,\mathbb{Z})~~~~~~~~\text{and}~~~~~~~~\begin{pmatrix}m\\n\end{pmatrix}\in\mathbb{Z}^2.
\end{equation}
Also note that, if monodromy acts on the periods as $\varpi\mapsto m\varpi$, then our conventions imply that
\begin{equation}
    \tau\mapsto \left[\begin{pmatrix} 0 & 1\\ 1 & 0\end{pmatrix}m\begin{pmatrix} 0 & 1\\ 1 & 0\end{pmatrix}\right]\tau,
\end{equation}
where $SL(2,\mathbb{Z})$ acts on the upper-half plane by M\"obius transformations. 

We define analogous maps for the other elliptic surface
\begin{equation}
    \widetilde{E}_{\frac{\phi}{u}}:\widetilde{z}\widetilde{y}^2=\widetilde{x}\left(\widetilde{x}-\widetilde{z}\right)\left(\widetilde{x}-\lambda\left(\frac{\phi}{u}\right)\widetilde{z}\right),
\end{equation}
by
\begin{equation}
   \widetilde{ \tau}\left(\frac{\phi}{u}\right)=\frac{\widetilde{\varpi}_1\left(\frac{\phi}{u}\right)}{\widetilde{\varpi}_0\left(\frac{\phi}{u}\right)}~~~~~~~\text{and}~~~~~~~
     \widetilde{z}(u,\widetilde{pt})=\frac{1}{\widetilde{\varpi}_0\left(\frac{\phi}{u}\right)}
     \int_0^{\widetilde{pt}}\frac{d\widetilde{x}}{\widetilde{y}\left(\frac{\phi}{u}\right)}
\end{equation}

The natural K\"ahler form on the quotient of $(\mathbb{H}\times\mathbb{C})^2$ is given by
\begin{equation}
\label{eq: Kahler form on product of elliptic surfaces}
    \omega_{\mathcal{E}\times\widetilde{\mathcal{E}}} = 2i\partial\overline{\partial}\left(-2\mu\log\text{Im}\,\tau+\nu\frac{(\text{Im}\,z)^2}{\text{Im}\,\tau}-2\widetilde{\mu}\log\text{Im}\,\widetilde{\tau}+\widetilde{\nu}\frac{(\text{Im}\,\widetilde{z})^2}{\text{Im}\,\widetilde{\tau}} \right).
\end{equation}
where $\mu,\widetilde{\mu},\nu,\widetilde{\nu}\in\mathbb{R}$ are free parameters, subject to the constraint that $\omega_{\mathcal{E}\times\widetilde{\mathcal{E}}}$ remains positive definite. We restrict this K\"ahler form to $\mathcal{E}\times_{\mathbb{CP}^1}\widetilde{\mathcal{E}}\subset\mathcal{E}\times\widetilde{\mathcal{E}}$.

As explained in section~\ref{subsec: The Symmetries}, $\mathcal{E}\times_{\mathbb{CP}^1}\widetilde{\mathcal{E}}$ admits the  action of the finite group $\Gamma/\Gamma'\cong \left(\mathbb{Z}/2\mathbb{Z}\right)^3$. This action is easiest to understand after we identify the elliptic fibres with their Jacobians. For example, some of the elements of $\Gamma/\Gamma'\cong \left(\mathbb{Z}/2\mathbb{Z}\right)^3$ that were described in section~\ref{subsec: The Symmetries} involve the map
\begin{equation}
    (x,y)\mapsto\left(x',y'\right)=\left(\frac{\lambda(u)}{x} , -\frac{y\lambda(u)}{x^2}\right).
\end{equation}
We can check that 
\begin{equation}
    z\left( u,\frac{\lambda(u)}{pt}\right)=\frac{1}{\varpi_0( u)}\int_0^{\frac{\lambda(u)}{pt}}\frac{dx}{y(u)}=z\left( u,pt\right)-\frac{1}{2}\mod\tau\,\mathbb{Z}+\mathbb{Z},
\end{equation}
which follows by a change of variables to $(x',y')$ and the observation that
\begin{equation}
    \int_0^\infty \frac{dx}{y(u)}=\frac{1}{2}\int_A\frac{dx}{y(u)}.
\end{equation}
We similarly find that
\begin{equation}
    \widetilde{z}\left( u,\frac{\lambda\left(\frac{\phi}{u}\right)}{\widetilde{pt}}\right)=\widetilde{z}\left(u,\widetilde{pt}\right)-\frac{1}{2}\mod\widetilde{\tau}\,\mathbb{Z}+\mathbb{Z}.
\end{equation}

The remaining elements of $\Gamma/\Gamma'\cong \left(\mathbb{Z}/2\mathbb{Z}\right)^3$ involve maps from the elliptic curves $E_u$ and $\widetilde{E}_{\frac{\phi}{u}}$ to $E_{-u}$ and $\widetilde{E}_{-\frac{\phi}{u}}$, respectively. This is visible in the periods. For example, consider the expressions for the periods in equations~\eqref{eq: varpi(u) around u=0} and \eqref{eq: tilde elliptic periods expansion}. The power series $f_j(u)$ contain only even powers of $u$. If we analytically continue from $u$ to $-u$ along the upper-half $u$-plane in the annulus $\frac{|\phi|}{4}<|u|<4$, we find that
\begin{equation}
\label{eq: symmetry of elliptic periods}
    \varpi(-u)=\begin{pmatrix} 1 & 0\\ 2 & 1\end{pmatrix} \varpi(u)
    ~~~~~~~~\text{and}~~~~~~~~
    \widetilde{\varpi}\left(-\frac{\phi}{u}\right)=\begin{pmatrix} ~1 & 0\\ -2 & 1\end{pmatrix}\widetilde{\varpi}\left(\frac{\phi}{u}\right).
\end{equation} 
Different choices of path from $+u$ to $-u$ will simply multiply these matrices by known monodromy matrices.

We note that $\omega_{\mathcal{E}\times\widetilde{\mathcal{E}}}$ is a sum of two K\"ahler forms and each is, by design, invariant under a full copy of the Jacobi group $SL\left(2,\mathbb{Z}\right)\ltimes\mathbb{Z}^2$. Moreover, it is invariant under $z\mapsto z+c$ and $\widetilde{z}\mapsto \widetilde{z}+\widetilde{c}$ for any $c,\widetilde{c}\in\mathbb{R}$. It follows that $\omega_{\mathcal{E}\times\widetilde{\mathcal{E}}}$ is invariant under the $\left(\mathbb{Z}/2\mathbb{Z}\right)^3$ group described in subsection~\ref{subsec: The Symmetries}.

We now turn to the question of curvature. Restricting the K\"ahler form in equation~\eqref{eq: Kahler form on product of elliptic surfaces} to the fibred product $\mathcal{E}\times_{\mathbb{CP}^1}\widetilde{\mathcal{E}}$ leaves us with
\begin{equation}
\label{eq: Kahler form on fibred product}
        \omega = ig_{u\overline{u}}du\wedge d\overline{u}+\frac{i\nu}{\text{Im}\,\tau}\zeta\wedge\overline{\zeta}+\frac{i\widetilde{\nu}}{\text{Im}\,\widetilde{\tau}}\widetilde{\zeta}\wedge\overline{\widetilde{\zeta}}
\end{equation}
where
\begin{equation}
    g_{u\overline{u}}=\frac{\mu}{\left(\text{Im}\,\tau\right)^2}\left\vert\frac{d\tau}{du}\right\vert^2+\frac{\widetilde{\mu}}{\left(\text{Im}\,\widetilde{\tau}\right)^2}\left\vert\frac{d\widetilde{\tau}}{du}\right\vert^2
\end{equation}
and
\begin{align}
    \zeta&=dz-\frac{\text{Im}\,z}{\text{Im}\,\tau}d\tau\\
    \widetilde{\zeta}&=d\widetilde{z}-\frac{\text{Im}\,\widetilde{z}}{\text{Im}\,\widetilde{\tau}}d\widetilde{\tau}~.
\end{align}

The Ricci form is given by
\begin{equation}
    \mathcal{R}=i\partial\overline\partial\log\det\left(g_{a\overline{b}}\right)
\end{equation}
where
\begin{equation}
    \det\left(g_{a\overline{b}}\right)=\frac{\nu\widetilde{\nu}g_{u\overline{u}}}{\text{Im}\tau\,\text{Im}\widetilde{\tau}}
\end{equation}

It follows that $\mathcal{R}$ has a single non-vanishing component, given by
\begin{equation}
    \mathcal{R}=iR_{u\overline{u}}du\wedge d\overline{u}
\end{equation}
where
\begin{equation}
    R_{u\overline{u}}=\partial_u\partial_{\overline{u}}\log g_{u\overline{u}} + \frac{1}{4\left(\text{Im}\,\tau\right)^2}\left\vert\frac{d\tau}{du}\right\vert^2+ \frac{1}{4\left(\text{Im}\,\widetilde{\tau}\right)^2}\left\vert\frac{d\widetilde{\tau}}{du}\right\vert^2~.
\end{equation}
However, we observe that if $\mu$ and $\widetilde{\mu}$ are allowed to depend on the coordinate $u$, $\omega$ will remain a closed $2$-form. \textbf{Of course, the K\"ahler potential in equation~\eqref{eq: Kahler form on product of elliptic surfaces} will have to be modified when we do this.} We can choose $u$-dependent functions $\mu(u,\overline{u})$ and $\widetilde{\mu}(u,\overline{u})$ so that
\begin{equation}
    g_{u\overline{u}}(u,\overline{u})=\text{Im}\left(\tau(u)\right)\,\text{Im}\left(\widetilde{\tau}\left(\frac{\phi}{u}\right)\right)|h(u)|^2
\end{equation}
for some holomorphic function $h$. This ensures that $\mathcal{R}=0$ and $\omega$ is a singular Ricci-flat K\"ahler form. 

The function $h$ is constrained by the single-valuedness of $g_{u\overline{u}}$. We know that $\text{Im}(\tau)$ and $\text{Im}(\widetilde{\tau})$ transform as 
\begin{equation}
    \text{Im}\tau\mapsto \frac{\text{Im}\tau}{|c\tau+d|^2} ~~~~~~~~~~~~ \text{and} ~~~~~~~~~~~~ \text{Im}\widetilde{\tau}\mapsto \frac{\text{Im}\widetilde{\tau}}{|\widetilde{c}\widetilde{\tau}+\widetilde{d}|^2}
\end{equation}
under $SL(2,\mathbb{Z})\times SL(2,\mathbb{Z})$ monodromy transformations, so $h$ must transform as
\begin{equation}
    h\mapsto (c\tau+d)(\widetilde{c} \widetilde{\tau}+\widetilde{d}) h
\end{equation}
in order to compensate. This leads us to the choice
\begin{equation}
    g_{u\overline{u}}(u,\overline{u})=\frac{\text{Im}\left(\tau(u)\right)\,\text{Im}\left(\widetilde{\tau}\left(\frac{\phi}{u}\right)\right)}{\nu\widetilde\nu}\left|\frac{\varpi_0\left(u\right)\widetilde{\varpi}_0\left(\frac{\phi}{u}\right)}{u}\right|^2~.
\end{equation}
The monodromy of the periods $\varpi_0$ and $\widetilde{\varpi}_0$ ensure that $g_{u\overline{u}}$ is single-valued and the factors of $\nu$, $\widetilde{\nu}$ and $u$ are there to ensure that
\begin{equation}
    \Omega\wedge\overline{\Omega}=\frac{i^3}{3!}\omega^3~.
\end{equation}

The singular K\"ahler form $\omega$ is, by design, invariant under M\"obius transformations and shifts of $z$ and $\widetilde{z}$ by real numbers. It follows that $\omega$ is invariant under the finite group $(\mathbb{Z}/2\mathbb{Z})^3$.

\section{The Networks and Special Lagrangian Submanifolds}
\label{sec: The Networks and Special Lagrangian Submanifolds}

\subsection{Conventions and period identities}
\label{subsec: Conventions and period identities}

We start with some conventions. If $E_u$ is an elliptic curve and $[C_1]\in H_1\left(E_u,\mathbb{Q}\right)\cong \mathbb{Q}^2$, then we will represent $[C_1]$ by some $g\in\mathbb{Q}^2$. More precisely, if $\eta_{C_1}\in H^1\left(E_u,\mathbb{Q}\right)$ is the Poincar\'e dual of $[C_1]$, then 
\begin{equation}
\label{eq: periods of Poincare dual of 1-cycle on elliptic curve}
g=\begin{pmatrix}\int_{A}\eta_{C_1} \\ \int_{B}\eta_{C_1}\end{pmatrix}\in\mathbb{Q}^2~.
\end{equation}

We will assume that the $1$-cycles in equation~\eqref{eq: periods of Poincare dual of 1-cycle on elliptic curve} are the same $A$ and $B$ cycles that were used in section~\ref{subsec: Elliptic periods} to compute the periods $\varpi(u)$ of the holomorphic $1$-form on $E_u$. This lets us use the Riemann-bilinear relations and write
\begin{equation}
    \int_{C_1} \frac{dx}{y\left(u\right)}=\int_{E_u}\eta_{C_1}\wedge\frac{dx}{y\left(u\right)}=g^T\Sigma_2\varpi\left(u\right)
\end{equation}
where
\begin{equation}
\label{eq: definition of Sigma_n}
    \Sigma_n=\begin{pmatrix}0 & I_{\frac{n}{2}}\\ -I_{\frac{n}{2}} & 0\end{pmatrix}
\end{equation}

We will similarly represent $C_1\otimes \widetilde{C}_1\in H_1\left(E_u,\mathbb{Q}\right)\otimes H_1\left(\widetilde{E}_\frac{\phi}{u},\mathbb{Q}\right)$ by the Kronecker product $g\otimes \widetilde{g} \in\mathbb{Q}^4$ of $g\in\mathbb{Q}^2$ and $\widetilde{g}\in\mathbb{Q}^2$, which are the periods of the Poincar\'e duals of $[C_1]$ and $[\widetilde{C}_1]$, respectively. We will find it helpful to define
\begin{equation}
    \Sigma_{m,n}=\Sigma_m\otimes\Sigma_n
\end{equation}
which we use in identities like
\begin{equation}
    \int_{C_1\times\widetilde{C}_1}\frac{dx}{y\left(u\right)}\wedge\frac{d\widetilde{x}}{\widetilde{y}\left(\frac{\phi}{u}\right)} = \left(g^T\otimes\widetilde{g}^T\right)\Sigma_{2,2}\left(\varpi\left(u\right)\otimes \widetilde{\varpi}\left(\frac{\phi}{u}\right)\right)
\end{equation}

We will use similar identities in the case of Calabi-Yau threefolds. Given $C_3\in H_3\left(X,\mathbb{Q}\right)$, we write 
\begin{equation}
    \int_{C_3}\Omega_X(\phi)=\Gamma^T\Sigma_4\Pi(\phi)
\end{equation}
where $\Gamma\in\mathbb{Q}^4$ are the periods of the Poincar\'e dual of $[C_3]$ over the same homology basis that was used to compute the periods $\Pi(\phi)$ of $\Omega_{X_{\phi}}(\phi)$ (see section~\ref{subsec: Periods of holomorphic 3-form}).

We saw in section~\ref{sec: The Relevant Varieties and Their Symmetries} that there is a quotient of $\mathcal{E}\times_{\mathbb{CP}^1}\widetilde{\mathcal{E}}$ by the finite group $(\mathbb{Z}/2\mathbb{Z})^3$ that is birationally equivalent to a compact Calabi-Yau threefold. The fibred product $\mathcal{E}\times_{\mathbb{CP}^1}\widetilde{\mathcal{E}}$ carries the $(\mathbb{Z}/2\mathbb{Z})^3$ invariant holomorphic $3$-form
\begin{equation}
    \Omega(\phi)=\frac{dx}{y}\Bigg\vert_{E_u}\wedge \frac{d\widetilde{x}}{\widetilde{y}}\Bigg\vert_{\widetilde{E}_{\frac{\phi}{u}}}\wedge\frac{du}{u}.
\end{equation}

We want to integrate $\Omega$ over $3$-cycles in $\mathcal{E}\times_{\mathbb{CP}^1}\widetilde{\mathcal{E}}$ and compare with periods of $\Omega_{X_\phi}$ over an integral basis of $3$-cycles. For $\Omega_{X_\phi}$, normalised as in sections~\ref{subsec: the holomorphic 3-form} and~\ref{subsec: Periods of holomorphic 3-form}, we expect identities of the form
\begin{equation}
\label{eq: generic Hadamard convolution identity}
    \sum_{i=1}^NG_i^T\Sigma_{2,2}\int_{\ell_i}\varpi(u)\otimes\widetilde{\varpi}\left(\frac{\phi}{u}\right)\frac{du}{u}=\Gamma^T\Sigma_{4}\Pi(\phi)
\end{equation}
where $G_i\in\mathbb{Z}^4$, $\ell_i$ is a contour on $\mathbb{CP}^1\backslash\Delta$, and $\Gamma\in\frac{1}{8}\mathbb{Z}^4$. The factor of $\frac{1}{8}$ is a result of the $8:1$ quotient described in section~\ref{subsec: The Symmetries}. Said differently, a $3$-cycle $C_3\in H_3(X_\phi,\mathbb{Z})$ might lift to eight different $3$-cycles in $\mathcal{E}\times_{\mathbb{CP}^1}\widetilde{\mathcal{E}}$ so that the period of $\Omega$ over any one of these $3$-cycles is $\frac{1}{8}\int_{C_3}\Omega_{X_\phi}$. On the other hand, $C_3$ might lift to a single $3$-cycle and the period of $\Omega$ is precisely $\int_{C_3}\Omega_{X_\phi}$. We will see both kinds of examples in the following subsections.

We stress that, for a generic choice of $G_i\in\mathbb{Z}^4$ and contours $\ell_i$, the sum of integrals
\begin{equation}
    \sum_{i=1}^NG_i^T\Sigma_{2,2}\int_{\ell_i}\varpi(u)\otimes\widetilde{\varpi}\left(\frac{\phi}{u}\right)\frac{du}{u}
\end{equation}
will not be annihilated by the Picard-Fuchs equation in $\phi$, and we cannot expect an identity like equation~\eqref{eq: generic Hadamard convolution identity}. This is because the union of the $2$-cycles, represented by $G_i$, over the contours $\ell_i$ will generically define a $3$-chain with real two dimensional boundary components. Uncancelled boundary components can lead to inhomogeneous terms in the Picard-Fuchs equations (this is discussed in more detail in \cite{Elmi:2023hof}).

\subsection{SYZ fibres}
\label{subsec: SYZ fibres}

As pointed out in \cite{Elmi:2023hof}, the period identity
\begin{equation}
\label{eq: Hadamard identity for SYZ fibre}
    \left(0,1\right)\otimes \left(0,1\right)\Sigma_{2,2}\oint_{\ell_{-\frac{\phi}{4}}\ell_{0}\ell_{\frac{\phi}{4}}} \varpi\left(u\right)\otimes\widetilde{\varpi}\left(\frac{\phi}{u}\right)\frac{du}{u}=\left(1,0,0,0\right)\Sigma_4\Pi(\phi)~.
\end{equation}
provides a clue for how the SYZ fibre should be embedded. The contours $\ell_{-\frac{\phi}{4}},\ell_{0},\ell_{\frac{\phi}{4}}\in\pi_1\left(\mathbb{CP}^1\backslash\Delta,u_0\right)$ each enclose a single singularity anti-clockwise for some choice of base point $u_0$ in the upper-half $u$-plane. The product $\ell_{-\frac{\phi}{4}}\ell_{0}\ell_{\frac{\phi}{4}}$ should be read left to right i.e. first loop anti-clockwise around $-\frac{\phi}{4}$, then anti-clockwise around $0$, and finally anti-clockwise around $\frac{\phi}{4}$.

Equation~\eqref{eq: Hadamard identity for SYZ fibre} is derived by application of the residue theorem. We first note that
\begin{align}
\label{eq: (0,1) period over first factor}
(0,1)\Sigma_2\varpi\left(u\right) &= -2\pi i f_0(u)=-2\pi i \sum_{m=0}^\infty \binom{2m}{m}^2\left(\frac{u}{16}\right)^{2m}\\
\label{eq: (0,1) period over second factor}
(0,1)\Sigma_2\widetilde{\varpi}\left(\frac{\phi}{u}\right) &= -2\pi i f_0\left(\frac{\phi}{u}\right)=-2\pi i \sum_{n=0}^\infty \binom{2n}{n}^2\left(\frac{\phi}{16u}\right)^{2n}~.
\end{align}
For $0<|\phi|<16$, both of the above series converge in the annulus $\left|\frac{\phi}{4}\right|<|u|<4$. We integrate over a circle in this annulus in the homotopy class $\ell_{-\frac{\phi}{4}}\ell_{0}\ell_{\frac{\phi}{4}}$ so that the left-hand side of \eqref{eq: Hadamard identity for SYZ fibre} becomes
\begin{equation}
    (2\pi i)^2\sum_{m=0}^\infty\sum_{n=0}^\infty \binom{2m}{m}^2 \binom{2n}{n}^2 \frac{\phi^{2n}}{16^{2m+2n}}\oint_{\ell_{-\frac{\phi}{4}}\ell_{0}\ell_{\frac{\phi}{4}}}u^{2m-2n-1}du~.
\end{equation}
 We can now compute residues and recover the right-hand side of equation~\eqref{eq: Hadamard identity for SYZ fibre}, which is given by\footnote{
Note that the coefficient of $\phi^n$ in the expansion of $F_0(\phi)$ around $\phi=0$ is the square of the coefficient of $u^n$ in the expansion of $f_0(u)$ around $u=0$ (see equations~\eqref{eq: (0,1) period over first factor},~\eqref{eq: (0,1) period over second factor}, and~\eqref{eq: expansion of holomorphic period around phi=0}). For this reason, $F_0(\phi)$ is often referred to as the \textit{Hadamard product} of $f_0(u)$ with itself. It is also common to refer to the fourth order Picard-Fuchs operator that annihilates $F_0(\phi)$ as a Hadamard product or Hadamard square.}
\begin{equation}
\label{eq: expansion of holomorphic period around phi=0}
    \left(1,0,0,0\right)\Sigma_4\Pi(\phi)=(2\pi i)^3F_0(\phi)=(2\pi i)^3\sum_{n=0}^\infty \binom{2n}{n}^4\left(\frac{\phi}{2^8}\right)^{2n}~.
\end{equation}

The left-hand side of equation~\eqref{eq: Hadamard identity for SYZ fibre} should be understood as an integral of $\Omega(\phi)$ over a topological $T^3$. To see this, note that $(0,1)^T\otimes (0,1)^T$ can be represented by the union of $S^1\times S^1$ in $\pi^{-1}(u)=E_u\times \widetilde{E}_{\frac{\phi}{u}}$ over a third circle on the base $\mathbb{CP}^1\backslash\Delta$ in the homotopy class $\ell_{-\frac{\phi}{4}}\ell_{0}\ell_{\frac{\phi}{4}}$. These three circles form a $T^3$. 

There is a subtle point here. In principle, one or both $S^1$ factors might undergo non-trivial monodromy when $u$ is varied in a closed loop in $\mathbb{CP}^1\backslash\Delta$. However, this will not happen here. The essential point is that $(0,1)^T\otimes (0,1)^T$ is invariant under the monodromy matrix
\begin{equation}
\label{eq: monodromy matrix for fibre of SYZ fibre}
    m_0\otimes\widetilde{m}_\infty^{-1}=
    \begin{pmatrix} 1 & 0 \\ 4 & 1 \end{pmatrix}
    \otimes
    \begin{pmatrix} 1 & 0 \\ -4 & 1 \end{pmatrix}
\end{equation} 
Equivalently, the periods in equations~\eqref{eq: (0,1) period over first factor} and~\eqref{eq: (0,1) period over second factor} are single valued along this annular loop, so the $S^1$ factors do not undergo monodromy.

Another hint that we are looking at an SYZ fibre is the fact that integrating $\Omega(\phi)$ over this $T^3$ leads to the period $\left(1,0,0,0\right)\Sigma_4\Pi(\phi)=(2\pi i)^3F_0(\phi)$. Up to an overall scalar multiple, this is the unique holomorphic solution of the Picard-Fuchs equation at the large complex structure point $\phi=0$. The other solutions all have $\log^n(\phi)$ divergences at $\phi=0$ with $n\in\{1,2,3\}$.

In the original proposal of Strominger, Yau and Zaslow, an SYZ fibre is a special Lagrangian $T^3$ that is the mirror of a D0-brane \cite{Strominger:1996it}. In particular, the integral of $\Omega(\phi)$ over an SYZ fibre should be holomorphic at a large complex structure point $\phi=0$ \cite{Ooguri:1996ck}. We have found such a $T^3$, so we ask - is it special Lagrangian?

We first consider the ``special condition"
\begin{equation}
\label{eq: special condition on T3}
    \text{Im}\left(e^{-i\theta}\Omega\right)\vert_{T^3}=0~.
\end{equation}
Our $T^3$ is an $S^1\times S^1$ fibred over a closed contour on $\mathbb{CP}^1\backslash\Delta$. We identify the elliptic fibres $E_u\times\widetilde{E}_\frac{\phi}{u}$ with a product of their Jacobians and note that the special condition can be satisfied by a simple linear embedding of $S^1\times S^1$ (see equations~\eqref{eq: z(l) for S^1 x S^1 in a product homology class} and~\eqref{eq: widetilde z(l) for S^1 x S^1 in a product homology class} below). This leaves us with the embedding of the remaining circle in $\mathbb{CP}^1\backslash\Delta$, which must satisfy a calibration condition. This is much more non-trivial.

We integrate the ``special condition" in equation~\eqref{eq: special condition on T3} over an $S^1\times S^1$ represented by $(0,1)^T\otimes(0,1)^T$ and find
\begin{equation}
\label{eq: constant phase condition on CP^1 for the standard SYZ fibre}
    \text{Im}\left(e^{-i\theta}\times(0,1)\otimes(0,1)\Sigma_{2,2}\varpi(u)\otimes\widetilde{\varpi}\left(\frac{\phi}{u}\right)\frac{du}{u}\right)\bigg\vert_\ell=0
\end{equation}
where $\ell$ is a contour on $\mathbb{CP}^1\backslash\Delta$. We parametrise the contour $\ell$ by $l^{0}\in\mathbb{R}$ so that equation~\eqref{eq: constant phase condition on CP^1 for the standard SYZ fibre} reduces to the differential equation
\begin{equation}
\label{eq: constant phase contour for standard SYZ fibre}
     \left(0,1\right)\otimes \left(0,1\right)\Sigma_{2,2}\varpi(u)\otimes\widetilde{\varpi}\left(\frac{\phi}{u}\right)\frac{1}{u}\frac{du}{dl^0}=\left(1,0,0,0\right)\Sigma_4\Pi(\phi).
\end{equation}
for the contour $u(l^0)$ on $\mathbb{CP}^1\backslash\Delta$. We have dropped the differential $dl^0$ in the above equation because it is a real differential.

The choice of parameter $l^0$ is, of course, arbitrary. We can choose a different parametrisation which will change the absolute value of the right-hand side of equation~\eqref{eq: constant phase contour for standard SYZ fibre}, but not its phase. The phase is set by the condition that the integral of $\Omega$ over the special Lagrangian $T^3$ satisfies equation~\eqref{eq: Hadamard identity for SYZ fibre}. In other words, 
\begin{equation}
    \theta(\phi)=\arg \left(1,0,0,0\right)\Sigma_4\Pi(\phi)~.
\end{equation}
We choose a parameter $l^0$ such that the right-hand side of equation~\eqref{eq: constant phase contour for standard SYZ fibre} is given by $\left(1,0,0,0\right)\Sigma_4\Pi(\phi)$. The benefit of this choice is that the contour on the base $\mathbb{CP}^1\backslash\Delta$ is parametrised by $l^0$ in the interval $0\leq l^0<1$, which does not depend on $\phi$. 

\begin{figure}[p]
    \centering
    \includegraphics[trim={50pt, 0, 50pt, 50pt}, width=0.85\linewidth]{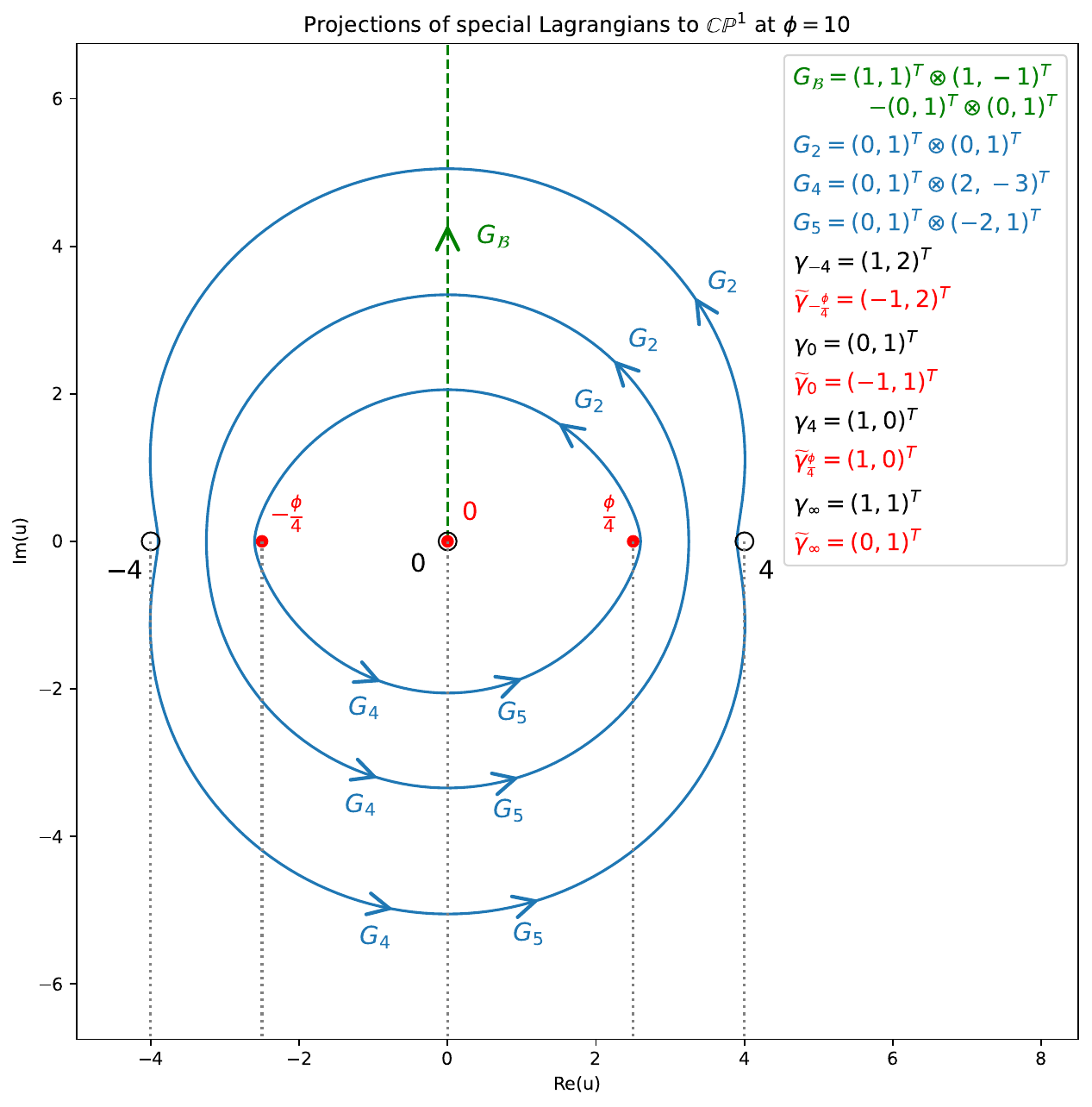}
    \caption{The contours represented by solid blue lines are projections of special Lagrangian $3$-tori to $\mathbb{CP}^1$. Each contour is found by numerically integrating equation~\eqref{eq: constant phase contour for standard SYZ fibre} at $\phi=10$. The dashed green contour is a projection of another special Lagrangian submanifold $s_{1,1}:\mathcal{B}\rightarrow \mathcal{E}\times_{\mathbb{CP}^1}\widetilde{\mathcal{E}}$ that intersects each $T^3$ once. The special Lagrangian $s_{0,0}:\mathcal{B}\rightarrow \mathcal{E}\times_{\mathbb{CP}^1}\widetilde{\mathcal{E}}$ projects down to the same contour (see section~\ref{subsec: Moduli space of T3 and 3-chains}). The dotted grey lines are branch cuts for the elliptic periods. The legend displays the vanishing cycles $\gamma_{u_*}$ and $\widetilde{\gamma}_{u_*}$ for singular elliptic fibres $E_{u_*}$ and $\widetilde{E}_{\frac{\phi}{u_*}}$, respectively.}
    \label{fig: standard SYZ fibres for real phi}
\end{figure}

We can now choose a base point $u(0)$ and check that the solution $u(l^0)$ of equation~\eqref{eq: constant phase contour for standard SYZ fibre} is a closed contour in the homotopy class $\ell_{-\frac{\phi}{4}}\ell_{0}\ell_{\frac{\phi}{4}}$. For initial values $u(0)$ in a topological annulus in $\mathbb{CP}^1\backslash\Delta$, this is confirmed by figure~\ref{fig: standard SYZ fibres for real phi}. Outside of this annulus, the SYZ fibres must be modified. We will return to this point in the following subsection.

The fact that the circular contours in figure~\ref{fig: standard SYZ fibres for real phi} all close is a non-trivial check that each is the projection of a special Lagrangian $T^3$ in $\mathcal{E}\times_{\mathbb{CP}^1}\widetilde{\mathcal{E}}$. 

For real $\phi$ such that $0<|\phi|<16$, there is one constant-phase contour that is relatively easy to find. To see this, we rewrite equation~\eqref{eq: constant phase contour for standard SYZ fibre} as
\begin{equation}
\label{eq: constant phase condition in terms of f0 and F0}
    f_0(u)f_0\left(\frac{\phi}{u}\right)\frac{1}{u}\frac{du}{dl^0}=(2\pi i)F_0(\phi)~
\end{equation}
and note that $\frac{\phi}{u}= \pm\overline{u}$ on the circle $|u|=\sqrt{|\phi|}$. In other words, if $u(l^0)=\sqrt{|\phi|} e^{i\alpha}$ then
\begin{equation}
    \frac{d\alpha}{dl^0}=\frac{2\pi F_0(\phi)}{|f_0(u)|^2}>0,
\end{equation}
and $u(l^0)$ is a constant-phase contour. Integrating the differential equation gives
\begin{equation}
\label{eq: F0 integral time}
(2\pi i)F_0(\phi)T = \oint_{|u|=\sqrt{|\phi|}}f_0(u)f_0\left(\frac{\phi}{u}\right)\frac{du}{u} = (2\pi i)F_0(\phi)
\end{equation}
so the return time $T=1$. Because $f_0$ is even, a halfway rotation takes half the time i.e. $u\left(l^0+\frac{1}{2}\right)=-u(l^0)$.


As we can see in figure~\ref{fig: standard SYZ fibres for real phi}, there is a family of constant-phase contours near the circle $|u|=\sqrt{|\phi|}$. In fact, we can prove something stronger. For real $\phi$ such that $0<|\phi|<16$, the constant-phase $G_2$ contours foliate the entire upper-half $u$-plane. Moreover, each contour that starts from $u(0)\in\mathbb{R}_{>0}$ will end at $-u(0)$. We prove the $0<\phi<16$ case and the $-16<\phi<0$ case follows by evenness of $f_0$ and $F_0$.

We recall the integral representation of $f_0(u)$ in equation~\eqref{eq: integrals for varpi of u}. After the change of variables $x=1-\left(\frac{u}{4}\right)^2x'$, we find
\begin{equation}
\label{eq: xprime integral for f0 of u}
    f_0(u)=\frac{1}{\pi}\int_0^1\frac{dx'}{\sqrt{x'(1-x')}\sqrt{1-x'\left(\frac{u}{4}\right)^2}}~.
\end{equation}
For 
$u=r e^{i\alpha}$ such that $0<\alpha\leq\frac{\pi}{2}$, we have
\begin{equation}
    0\leq \arg\left(1-x'\left(\frac{u}{4}\right)^2\right)^{-\frac{1}{2}}\leq\frac{\pi}{2}-\alpha~
\end{equation}
while the other square root is positive for the integration contour. The same integral for $f_0\left(\frac{\phi}{u}\right)$ has
\begin{equation}
    -\frac{\pi}{2}+\alpha\leq\arg\left(1-x'\left(\frac{\phi}{4u}\right)^2\right)^{-\frac{1}{2}}\leq0~.
\end{equation}
Together, they imply that
\begin{equation}
    \left|\arg\left(f_0(u)f_0\left(\frac{\phi}{u}\right)\right)\right| \leq \frac{\pi}{2}-\alpha~
\end{equation}
and 
\begin{equation}
\label{eq: real part of f0f0}
\text{Re}\left(f_0(u)f_0\left(\frac{\phi}{u}\right)\right)>0~.
\end{equation}

We can now use the fact that the constant-phase contours with fibre class $G_2$ are level sets of the harmonic function
\begin{equation}
R_\phi(u) = \text{Im}\left(\frac{G^T_2\Sigma_{2,2}\int^u\varpi(u)\otimes\widetilde{\varpi}\left(\frac{\phi}{u}\right)\frac{du}{u}}{(1,0,0,0)\Sigma_4\Pi(\phi)} \right)=-\frac{1}{2\pi}\text{Re}\int^uP_\phi(w)\frac{dw}{w}~
\end{equation}
where 
\begin{equation}
    P_\phi(u)=\frac{f_0(u)f_0\left(\frac{\phi}{u}\right)}{F_0(\phi)}~.
\end{equation}
The level sets of a harmonic function $R_\phi(u)$ will foliate the region where $dR_\phi\neq0$. Because periods of smooth elliptic curves cannot vanish, $dR_\phi\neq0$ on the entire upper-half $u$-plane. All that is left to do is argue that the level sets of $R_\phi(u)$ are connected on the upper-half plane. We can then note that $R_\phi(u)=R_\phi(-u)$ so that $u\in\mathbb{R}_{>0}\backslash\Delta$ and $-u\in\mathbb{R}_{<0}\backslash\Delta$ are necessarily connected by a constant-phase contour.

We switch to polar coordinates $u=r e^{i\alpha}$ and note that equation~\eqref{eq: real part of f0f0} implies
\begin{equation}
    \frac{\partial R_\phi\left(r e^{i\alpha}\right)}{\partial\log r}=-\frac{1}{2\pi}\text{Re}P_\phi(re^{i\alpha})<0
\end{equation}
for $0<\alpha\leq\frac{\pi}{2}$. The identity $P_\phi(-\overline{u})=\overline{P_\phi(u)}$ extends this inequality to $0<\alpha<\pi$ and implies that $R_\phi(-\overline{u})=R_\phi(u)$. Continuity implies that $\text{Re}P_\phi(u) \geq 0$ on the real axis and the complex conjugation matrices of section~\ref{subsec: Complex conjugation matrices} imply that $\text{Re}P_\phi(u)$ is not identically zero between any two singular points. The asymptotics of the elliptic periods (see equation~\eqref{eq: R-symbol for pullback of L_A}) imply that, as $r\to 0$ and $r\to\infty$, $R_\phi\left(re^{i\alpha}\right)$ tends to limits that are independent of $\alpha$. Because $R_\phi\left(r e^{i\alpha}\right)$ is strictly decreasing with $r$, for each $\alpha$ and intermediate level $c$, there is a unique point $u(\alpha)=r(\alpha)e^{i\alpha}$ such that $R_\phi(r(\alpha)e^{i\alpha})=c$. By the implicit function theorem $u(\alpha)=r(\alpha)e^{i\alpha}$ is smooth and the entire $c$ level is contained in this constant phase contour.

Up to a change of orientation, equation~\eqref{eq: constant phase condition in terms of f0 and F0} is invariant under $u\mapsto -\overline{u}$, so we reflect the contour from $u_0$ to the imaginary axis and find
\begin{equation}
    u(2l_*^0)=-u(0)~.
\end{equation}
for $l_*^0\in\mathbb{R}_{>0}$. Equation~\eqref{eq: F0 integral time} implies that $G_2$ contours starting from $\frac{\phi}{4}<u(0)<4$ satisfy $u\left(\frac{1}{2}\right)=-u(0)$.


The lower half contour is a reflection of the upper half contour after a reversal of orientation. This is implied by the complex conjugation matrices
\begin{equation}
    (f_\infty^*\otimes\widetilde{f}_\infty^*)G_2=G_2
\end{equation}
from section~\ref{subsec: Complex conjugation matrices}. Putting the upper and lower contours together gives $u(l^0+1)=u(l^0)$.

\begin{figure}[p]
    \centering
    \includegraphics[trim={50pt, 0, 50pt, 50pt}, width=0.85\linewidth]{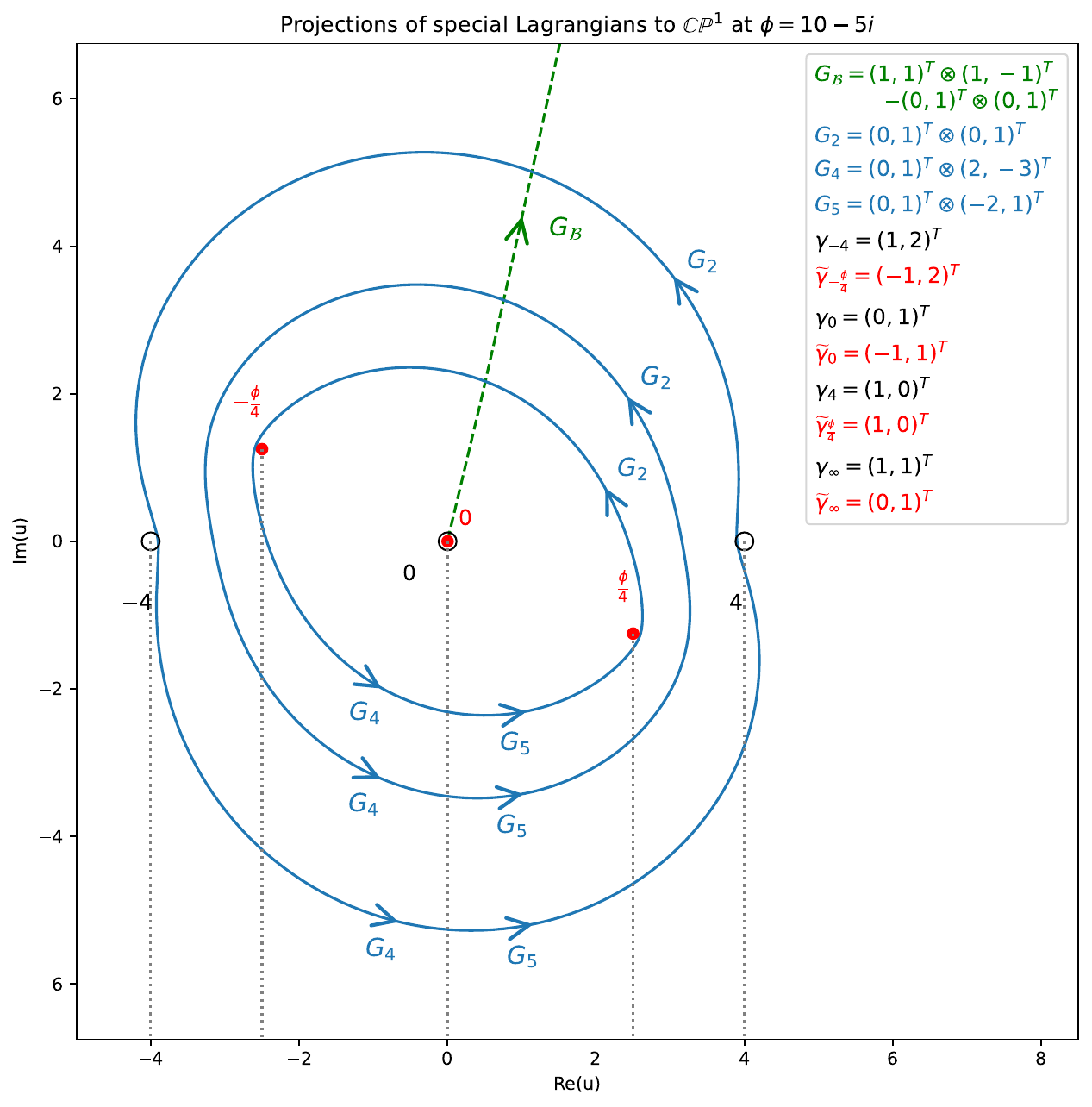}
    \caption{The contours represented by solid blue lines are projections of special Lagrangian $3$-tori to $\mathbb{CP}^1$. Each contour is found by numerically integrating equation~\eqref{eq: constant phase contour for standard SYZ fibre} at $\phi=10-5i$. The dashed green contour is a projection of another special Lagrangian submanifold $s_{1,1}:\mathcal{B}\rightarrow \mathcal{E}\times_{\mathbb{CP}^1}\widetilde{\mathcal{E}}$ that intersects each $T^3$ once (see section~\ref{subsec: Moduli space of T3 and 3-chains}). The dotted grey lines are branch cuts for the elliptic periods. The legend displays the vanishing cycles $\gamma_{u_*}$ and $\widetilde{\gamma}_{u_*}$ for singular elliptic fibres $E_{u_*}$ and $\widetilde{E}_{\frac{\phi}{u_*}}$, respectively.}
    \label{fig: standard SYZ fibres for complex phi}
\end{figure}

For a small deformation of complex structure $\phi\mapsto \phi+\delta\phi$, it is expected that the embedding of a special Lagrangian submanifold can be deformed so that it remains special Lagrangian. For example, figure~\ref{fig: standard SYZ fibres for complex phi} shows a few numerically computed projections of SYZ fibres at $\phi=10-5i$. Of course, for a large deformation of complex structure, the SYZ fibres, like any special Lagrangian submanifolds, may degenerate at certain walls of marginal stability. Understanding how this happens and how the SYZ fibration changes when transported to regions far from the large complex structure point $\phi=0$ is an important problem that deserves further study.

Now that we understand how one of the circles of the $T^3$ is embedded in $\mathbb{CP}^1\backslash\Delta$, we return to the two other circles. The $S^1\times S^1$ fibres in $\pi^{-1}(u)=E_u\times \widetilde{E}_\frac{\phi}{u}$ are embedded as follows. Suppose the two circle factors represent classes whose Poincar\'e-dual period vectors, in the conventions of section~\ref{subsec: Conventions and period identities}, are $\gamma$ and $\widetilde{\gamma}$, respectively. We represent the product class by $\gamma\otimes\widetilde{\gamma}$. If $l^1$ and $l^2$ are coordinates on each of the $S^1\times S^1$ factors, we identify $E_u\times \widetilde{E}_\frac{\phi}{u}$ with a product of Jacobians and define 
\begin{align}
\label{eq: z(l) for S^1 x S^1 in a product homology class}
    z(u(l^0),pt(l))&=l^1\gamma^T\Sigma_2\begin{pmatrix} 1 \\ \tau(u(l^0))\end{pmatrix}+(a+b\tau(u(l^0)))\in\frac{\mathbb{C}}{\tau\left(u(l^0)\right)\mathbb{Z}+\mathbb{Z}}\\
\label{eq: widetilde z(l) for S^1 x S^1 in a product homology class}
    \widetilde{z}(u(l^0),\widetilde{pt}(l))&=l^2\widetilde{\gamma}^T\Sigma_2\begin{pmatrix} 1 \\ \widetilde{\tau}\left(\frac{\phi}{u(l^0)}\right)\end{pmatrix}+\left(\widetilde{a}+\widetilde{b}\widetilde{\tau}\left(\frac{\phi}{u(l^0)}\right)\right)\in\frac{\mathbb{C}}{\widetilde{\tau}\left(\frac{\phi}{u(l^0)}\right)\mathbb{Z}+\mathbb{Z}}
\end{align}
where $a,b,\widetilde{a},\widetilde{b}\in\mathbb{R}$.

The moduli space of a special Lagrangian $T^3$ has dimension equal to $b_1(T^3)=3$ and we can see these three moduli explicitly. If $\gamma\otimes\widetilde{\gamma}=(0,1)^T\otimes (0,1)^T$, $a$ and $\widetilde{a}$ can be set equal to zero by linear shifts of $l^1$ and $l^2$. In other words, only $b$ and $\widetilde{b}$ are moduli of the special Lagrangian $T^3$. The third modulus controls the size of the circular contours in figure~\ref{fig: standard SYZ fibres for real phi}, which we can identify with $u(0)$. It is bounded by the location of the singular elliptic fibres at $u=\pm 4$ and $u=\pm\frac{\phi}{4}$.

We have found a convincing candidate for the SYZ fibre $T^3$ in a real six-dimensional open set in $\mathcal{E}\times_{\mathbb{CP}^1}\widetilde{\mathcal{E}}$. However, we still need to confirm that it is Lagrangian and invariant under the action of the finite group $\left(\mathbb{Z}/2\mathbb{Z}\right)^3$, as described in sections~\ref{subsec: The Symmetries} and~\ref{sec: Jacobians and Kahler Form}.

We can check that
\begin{equation}
    \zeta|_{T^3}=-dl^1 ~~~~~~~~~~ \text{and} ~~~~~~~~~~ \widetilde{\zeta}|_{T^3}=-dl^2~,
\end{equation}
so $\zeta\wedge\overline{\zeta}|_{T^3}=\widetilde{\zeta}\wedge\overline{\widetilde{\zeta}}|_{T^3}=0$. Moreover, $du$ and $d\overline{u}$ pull back to multiples of $dl^0$ so $du\wedge d\overline{u}|_{T^3}=0$. It follows that the K\"ahler form in equation~\eqref{eq: Kahler form on fibred product} satisfies
\begin{equation}
    \omega|_{T^3}=0~,
\end{equation}
and our proposed SYZ fibre is indeed special Lagrangian. The key point here is that the fibre class $\gamma\otimes\widetilde{\gamma}=(0,1)^T\otimes (0,1)^T$ can be written as a tensor product. If this were not the case, and the fibre class was instead a sum of tensor products, then the Lagrangian condition may fail. We will see an example of this in section~\ref{subsec: Moduli space of T3 and 3-chains} where the parameters $\nu$ and $\widetilde{\nu}$ of the K\"ahler form are constrained by the Lagrangian condition.

Finally, we recall that the finite group $\left(\mathbb{Z}/2\mathbb{Z}\right)^3$ acts on the elliptic fibres via shifts
\begin{equation}
    z\mapsto z-\frac{1}{2} ~~~~~~~~~~ \text{and} ~~~~~~~~~~ \widetilde{z}\mapsto \widetilde{z}-\frac{1}{2}~.
\end{equation}
This action preserves the embedding of $S^1\times S^1$ in $E_u\times \widetilde{E}_\frac{\phi}{u}$ because, if $S^1\times S^1$ is embedded as in equations~\eqref{eq: z(l) for S^1 x S^1 in a product homology class} and~\eqref{eq: widetilde z(l) for S^1 x S^1 in a product homology class} with $\gamma\otimes\widetilde{\gamma}=(0,1)^T\otimes (0,1)^T$, then the above shifts can be undone by
\begin{equation}
    l^1\mapsto l^1-\frac{1}{2} ~~~~~~~~~~ \text{and} ~~~~~~~~~~ l^2\mapsto l^2-\frac{1}{2}~.
\end{equation}

There is also a $u\mapsto-u$ action that we have to consider. As was previously mentioned, the choice of parameter $l^0$ is such that, for an SYZ fibre, $u\left(l^0\pm\frac{1}{2}\right)=-u(l^0)$. This acts on the $T^3$ fibres as
\begin{equation}
    \left(l^0,l^1,l^2\right)\mapsto \left( l^0+\frac{1}{2}, l^1+2b,l^2-2\widetilde{b}\right)~.
\end{equation}
We see that the finite group $(\mathbb{Z}/2\mathbb{Z})^3$ maps $T^3$ fibres to $T^3$ fibres. Acting twice identifies the coordinates
\begin{equation}
    \left(l^0,l^1,l^2\right)\sim \left( l^0+1, l^1+4b,l^2-4\widetilde{b}\right)~.
\end{equation}

\subsection{A comment on the metric SYZ theorem}
\label{subsec: A comment on the metric SYZ theorem}

We comment on the metric SYZ theorem which roughly states that the subset of a Calabi-Yau manifold supporting an SYZ fibration asymptotically accounts for the entire volume of a Calabi-Yau manifold in the large complex structure limit \cite{BlumLiu2026Valuative,Li2026Valuative}. We find that a very similar result holds in our construction.

Let $V_\phi\subset \mathcal{E}\times_{\mathbb{CP}^1}\widetilde{\mathcal{E}}$ be the open subset fibred by special Lagrangian $3$-tori with respect to the singular Ricci-flat K\"ahler form $\omega$. The boundaries of $V_\phi$ are set by the singular elliptic fibres at $u=\pm4$ and $u=\pm\frac{\phi}{4}$, of which the pair $u=\pm\frac{\phi}{4}$ tends to $u=0$ as $\phi$ tends to the large complex structure point $\phi=0$. We show that $V_\phi$ asymptotically accounts for the entire volume of $\mathcal{E}\times_{\mathbb{CP}^1}\widetilde{\mathcal{E}}$ as $\phi\rightarrow 0$.

The volume form on the smooth locus of $\mathcal{E}\times_{\mathbb{CP}^1}\widetilde{\mathcal{E}}$ is given by
\begin{equation}
    \frac{\omega^3}{3!}=i\Omega(\phi)\wedge\overline{\Omega\left(\phi\right)}
\end{equation}
where
\begin{equation}
    \Omega=\varpi_0(u)\widetilde{\varpi}_0\left(\frac{\phi}{u}\right)dz\wedge d\widetilde{z}\wedge d\log u~.
\end{equation}
Integrating the volume form over the fibres of $\mathcal{E}\times_{\mathbb{CP}^1}\widetilde{\mathcal{E}}\xrightarrow{\pi} \mathbb{CP}^1$ leaves us with
\begin{equation}
    4i\left|\varpi_0(u)\widetilde{\varpi}_0\left(\frac{\phi}{u}\right)\right|^2 \text{Im}\tau(u)\, \text{Im}\widetilde{\tau}\left(\frac{\phi}{u}\right)d\log u\wedge d\overline{\log u}~.
\end{equation}
Now fix $0<\epsilon<1$ and consider the annulus
\begin{equation}
    A_\epsilon(\phi)=\left\{u\in\mathbb{C}:\frac{|\phi|}{\epsilon}<|u|<\epsilon\right\}~
\end{equation}
for $0<|\phi|<\frac{\epsilon^2}{4}$. The elliptic periods in section~\ref{subsec: Elliptic periods} give us
\begin{align}
    \left|\varpi_0(u)\right|^2\text{Im}\tau(u)&=-8\pi\log|u|+\mathcal{O}\left(1\right)\\
    \left|\widetilde{\varpi}_0\left(\frac{\phi}{u}\right)\right|^2\text{Im}\widetilde{\tau}\left(\frac{\phi}{u}\right)&=-8\pi\log\frac{|\phi|}{|u|}+\mathcal{O}\left(1\right)~.
\end{align}
We use this to compute the volume of $\pi^{-1}A_\epsilon(\phi)$. If $u=|u| e^{i\alpha}$, we note that $d\log u\wedge d\overline{\log{u}}=-2id\log |u|\wedge d\alpha$ and integrate over $\alpha$. This leaves us with
\begin{align}
\begin{split}
    \text{vol}\left(\pi^{-1}A_\epsilon(\phi)\right)&=1024\pi^3\int^{\log \epsilon}_{\log\frac{|\phi|}{\epsilon}}\log |u|\log\frac{|\phi|}{|u|}d\log |u|+\mathcal{O}\left(\log^2 |\phi|\right)\\
    &=-\frac{512\pi^3}{3}\log^3 |\phi|+\mathcal{O}\left(\log^2|\phi|\right)
    \end{split}
\end{align}

The region $|u|\geq \epsilon$ contributes $\mathcal{O}\left(\log|\phi|\right)$ to the volume. This follows from the fact that $|\varpi_0|^2\text{Im}\tau$ has a logarithmic singularity at $u=\pm 4$ and the indices of the Picard-Fuchs equation tell us that it decays like $\mathcal{O}\left(|u|^{-2}\log|u|\right)$ at $u=\infty$ while $|\widetilde{\varpi}_0|^2\text{Im}\widetilde{\tau}$ grows like $\mathcal{O}\left(-\log|\phi|+\log(1+|u|)\right)$ in this region. The substitution $v=\frac{\phi}{u}$ gives the same estimate for the region $|u|\leq\frac{|\phi|}{\epsilon}$.

Now we argue that $\pi^{-1}\left(A_\frac{\epsilon}{2}(\phi)\right)$ is contained in $V_\phi$. To see this, we recall that the constant phase contours are level sets of
\begin{equation}
R_\phi(u) = \text{Im}\left(\frac{G^T_2\Sigma_{2,2}\int^u\varpi(u)\otimes\widetilde{\varpi}\left(\frac{\phi}{u}\right)\frac{du}{u}}{(1,0,0,0)\Sigma_4\Pi(\phi)} \right)=-\frac{1}{2\pi}\text{Re}\int^uP_\phi(w)\frac{dw}{w}~
\end{equation}
where 
\begin{equation}
    P_\phi(u)=\frac{f_0(u)f_0\left(\frac{\phi}{u}\right)}{F_0(\phi)}~.
\end{equation}
We have seen that the integral of $P_\phi(u)\frac{du}{u}$ is $(2\pi i)$ around the annulus, so the function $R_\phi(u)$ is single valued. We recall that
\begin{align}
    f_0(u)&=\sum_{n=0}^\infty a_n u^{2n}=1+ \frac{u^2}{64}+\frac{9u^4}{16384}+\mathcal{O}\left(u^6\right)\\
    F_0(\phi)&=\sum_{n=0}^\infty a_n^2\phi^{2n}=1+\frac{\phi^2}{4096}+\frac{81\phi^4}{268435456}+\mathcal{O}\left(\phi^6\right)
\end{align}
where
\begin{equation}
    a_n=\frac{1}{16^{2n}}\binom{2n}{n}^2
\end{equation}
satisfies
\begin{equation}
    a_{n+1}=\frac{(2n+1)^2}{64(n+1)^2}a_n<\frac{a_n}{16}~.
\end{equation}
We start with $a_1=\frac{1}{64}$, sum the geometric series for $|u|<1$ and $|\phi|<1$, and find
\begin{align}
    |f_0(u)-1|&\leq \frac{|u|^2}{64\left(1-\frac{|u|^2}{16}\right)}\leq\frac{|u|^2}{60} \\
    |F_0(\phi)-1|&\leq \frac{|\phi|^2}{4096\left(1-\frac{|\phi|^2}{256}\right)}
     \leq \frac{|\phi|^2}{4080}~.
\end{align}
On $A_\epsilon$, we have $|u|<\epsilon$, $\left|\frac{\phi}{u}\right|<\epsilon$, and $|\phi|<\epsilon^2$. This implies that, for $0 <\epsilon< 1$,
\begin{equation}
    |P_\phi(u)-1|\leq\frac{\left(1+\frac{\epsilon^2}{60}\right)^2}{1-\frac{\epsilon^4}{4080}}-1\leq c\epsilon^2.
\end{equation}
where we can take $c= \frac{2072}{61185}$. This leads to
\begin{align}
    \frac{\partial R_\phi}{\partial\log|u|}&=-\frac{1}{2\pi}\text{Re}\,P_\phi\leq -\frac{1-c\epsilon^2}{2\pi}<0 \\
    \left|\frac{\partial R_\phi}{\partial\alpha}\right|&=\frac{1}{2\pi}\left|\text{Im}\,P_\phi\right|\leq \frac{c \epsilon^2}{2\pi}~.
\end{align}
Now consider a point $u_0=r_0e^{i\alpha_0}$ in $A_{\frac{\epsilon}{2}}$. At fixed $r_0$, changing $\alpha$ by up to $2\pi$ changes $R_\phi(u_0)$ by at most $c \epsilon^2$. After a full turn, $R_\phi$ returns to its initial value by single-valuedness. Similarly, doubling the radial coordinate $r_0$ at fixed $\alpha$ decreases $R_\phi(u_0)$ by at least $\frac{1}{2\pi}\left(1-c\epsilon^2\right)\log2$ while halving it increases $R_\phi(u_0)$ by at least the same amount. The radial change exceeds the angular change i.e.
\begin{equation}
    2\pi c \epsilon^2\leq 2\pi c< \left(1-c\right)\log2 \leq \left(1-c\epsilon^2\right)\log2 
\end{equation}
Since $u_0\in A_{\frac{\epsilon}{2}}(\phi)$, both $\frac{r_0}{2}$ and $2r_0$ lie between $\frac{|\phi|}{\epsilon}$ and $\epsilon$. Moreover, the strict negativity and the intermediate value theorem applied to 
\begin{equation}
    R_{\phi}\left(2r_0e^{i\alpha}\right)< R_\phi\left(r_0e^{i\alpha_0}\right)<R_\phi\left(\frac{1}{2}r_0e^{i\alpha}\right)
\end{equation}
tell us that there is a unique radius $r(\alpha)$ such that $R_\phi\left(r(\alpha) e^{i\alpha}\right)=R_\phi\left(r_0 e^{i\alpha_0}\right)$. By the implicit function theorem, $r(\alpha)$ depends smoothly on $\alpha$ and $u_0=r_0e^{i\alpha_0}$ lies on some constant-phase contour in $A_\epsilon$. Note that $R_\phi\left(r_0 e^{i\alpha_0}\right)=R_\phi\left(r_0 e^{i(\alpha_0+2\pi)}\right)$, so uniqueness implies $r(\alpha_0+2\pi)=r(\alpha_0)=r_0$.

These constant-phase contours are projections of SYZ fibres, so $\pi^{-1}\left(A_\frac{\epsilon}{2}(\phi)\right)\subset V_\phi$ and 
\begin{equation}
    \frac{\text{vol}\left(\mathcal{E}\times_{\mathbb{CP}^1}\widetilde{\mathcal{E}}\backslash V_\phi\right)}{\text{vol}\left(\mathcal{E}\times_{\mathbb{CP}^1}\widetilde{\mathcal{E}}\right)}=\mathcal{O}\left(\frac{1}{\log^2\left(|\phi|\right)}\right)
\end{equation}

We have shown that the volume estimate predicted by the metric SYZ theorem holds in our explicit example. What is unclear is whether our $T^3$ fibres remain Lagrangian or admit a special Lagrangian deformation when the singular Ricci-flat K\"ahler form $\omega$ is replaced by a smooth Calabi-Yau K\"ahler form.

\subsection{Moving $T^3$ fibres across singular elliptic fibres}
\label{subsec: Moving T3 fibres across singular elliptic fibres}

The SYZ fibration found in section~\ref{subsec: SYZ fibres} is only defined for a real $6$-dimensional open set in $\mathcal{E}\times_{\mathbb{CP}^1}\widetilde{\mathcal{E}}$. We saw that each special Lagrangian $T^3$ projects to a closed contour in $\mathbb{CP}^1$. However, as illustrated by figures~\ref{fig: standard SYZ fibres for real phi} and~\ref{fig: standard SYZ fibres for complex phi}, this contour cannot be deformed beyond the locations of the singular elliptic fibres at $u=\pm4$ and $u=\pm\frac{\phi}{4}$. This is due to monodromy. Unless the contour crosses the relevant branch cut, the fibre class at the end of the lower contour will be $G_5$ or $G_8$ and not $G_2$ as in section~\ref{subsec: SYZ fibres}. In other words, the singular elliptic fibres obstruct the deformation of SYZ fibres to all of $\mathcal{E}\times_{\mathbb{CP}^1}\widetilde{\mathcal{E}}$.

\begin{figure}[p]
    \centering
    \includegraphics[trim={50pt, 0, 50pt, 50pt}, width=0.85\linewidth]{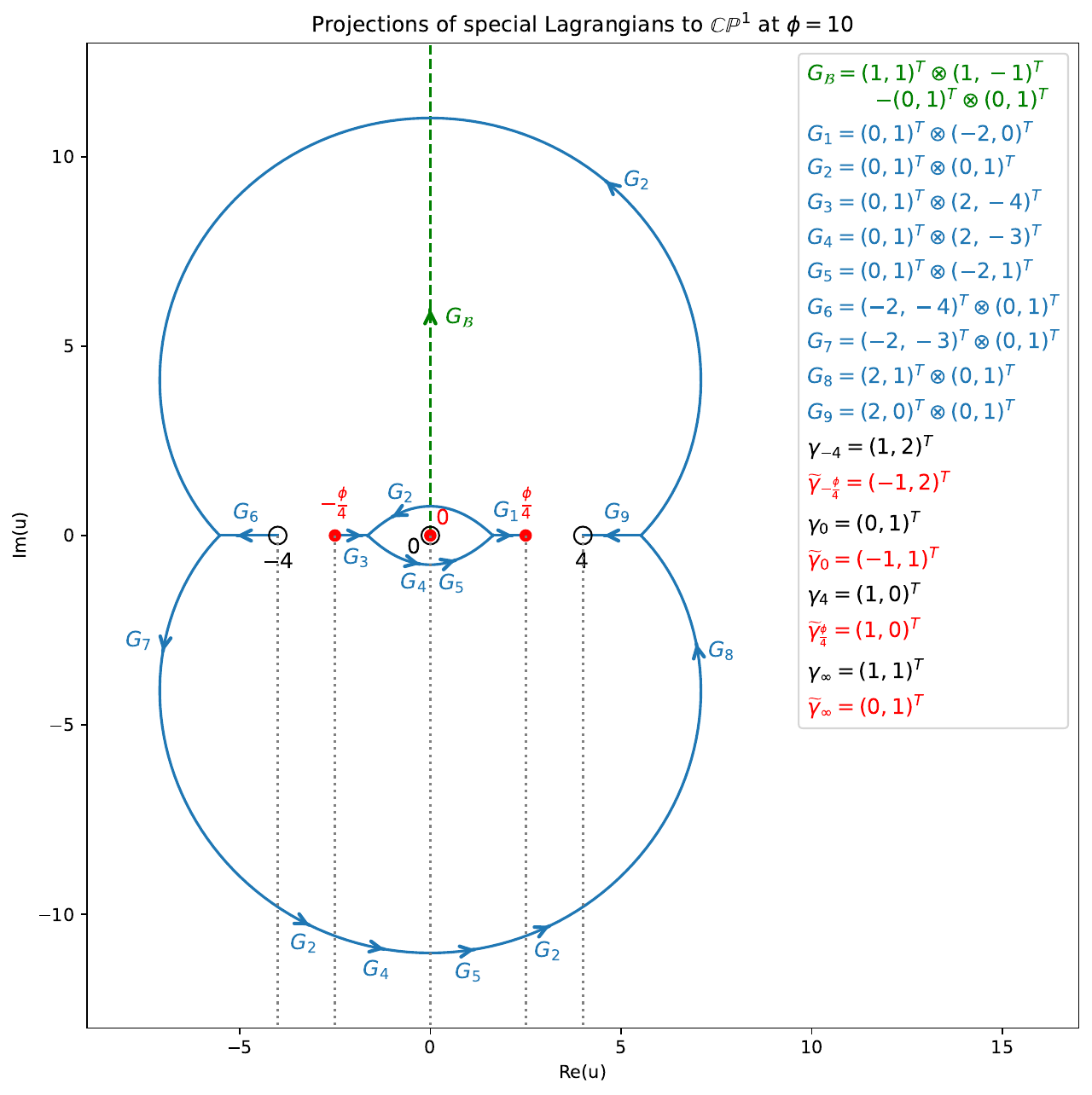}
    \caption{Each solid blue contour is the projection of a special Lagrangian chain $L_0^{(a)}\rightarrow\mathcal{E}\times_{\mathbb{CP}^1}\widetilde{\mathcal{E}}$ or $L_\infty^{(a)}\rightarrow\mathcal{E}\times_{\mathbb{CP}^1}\widetilde{\mathcal{E}}$ to $\mathbb{CP}^1$. Each chain has the same phase $\theta(\phi)$ as an SYZ fibre and both $\sum_{a\in\{1,2,3,4\}}\int_{L_0^{(a)}}\Omega(\phi)$ and $\sum_{a\in\{2,6,7,9\}}\int_{L_\infty^{(a)}}\Omega(\phi)$ have the same period. The dashed green contour is a projection of another special Lagrangian submanifold $s_{1,1}:\mathcal{B}\rightarrow \mathcal{E}\times_{\mathbb{CP}^1}\widetilde{\mathcal{E}}$ where $\mathcal{B}$ is the moduli space of the SYZ fibres and the chains that continue them. There are many such choices e.g. $s_{0,0}:\mathcal{B}\rightarrow \mathcal{E}\times_{\mathbb{CP}^1}\widetilde{\mathcal{E}}$ that project to the same green dashed contour (see section~\ref{subsec: Moduli space of T3 and 3-chains}). The dotted grey lines are branch cuts for the elliptic periods. The legend displays the vanishing cycles $\gamma_{u_*}$ and $\widetilde{\gamma}_{u_*}$ for singular elliptic fibres $E_{u_*}$ and $\widetilde{E}_{\frac{\phi}{u_*}}$, respectively.}
    \label{fig: non-standard SYZ fibres for real phi}
\end{figure}

Past the singular elliptic fibres, we propose that the special Lagrangian $T^3$s are continued by special Lagrangian $3$-chains. These special Lagrangian chains project to $\mathbb{CP}^1$ and define a four-component network. We plot two such networks in figure~\ref{fig: non-standard SYZ fibres for real phi}: one near $u=0$ and another near $u=\infty$.

Let $L^{(a)}_0\rightarrow\mathcal{E}\times_{\mathbb{CP}^1}\widetilde{\mathcal{E}}$ and $L^{(a)}_\infty\rightarrow\mathcal{E}\times_{\mathbb{CP}^1}\widetilde{\mathcal{E}}$ be special Lagrangian $3$-chains that project down to a contour labelled by $G_a$ in figure~\ref{fig: non-standard SYZ fibres for real phi}. Here $a\in\{1,2,3,4\}$ defines the four-component network near $u=0$, while $a\in\{2,6,7,9\}$ defines the four-component network near $u=\infty$.\footnote{Some of the contours cross branch cuts and carry multiple labels/fibre classes. We use only the initial fibre class as a label. The subscripts $0$ and $\infty$ are there to differentiate the two possible $L^{(2)}$s. There is one near $u=0$ and another near $u=\infty$.} The boundaries of the four special Lagrangian chains cancel in the sense that
\begin{align}
    \label{eq: sum of La for inner networkis a D0 period}
    \sum_{a\in\{1,2,3,4\}}\int_{L_0^{(a)}}\Omega(\phi)&=\int_{T^3}\Omega(\phi)\\
    \label{eq: sum of La for outer networkis a D0 period}
    \sum_{a\in\{2,6,7,9\}}\int_{L_\infty^{(a)}}\Omega(\phi)&=\int_{T^3}\Omega(\phi)
,\end{align}
where the final $T^3$ is an SYZ fibre. The $T^3$ integral is holomorphic at $\phi=0$ so, at the level of periods, the special Lagrangian $3$-chains are also mirrors of D0-branes.

Consider the inner networks, labelled by $a\in\{1,2,3,4\}$. The identity in equation~\eqref{eq: sum of La for inner networkis a D0 period} is equivalent to 
\begin{align}
\begin{split}
\label{eq: Hadamard identity for SYZ fibre in inner region}
    &~~~G_3^T\Sigma_{2,2}\int_{-\frac{\phi}{4}}^{-u_*}\varpi\left(u\right)\otimes\widetilde{\varpi}\left(\frac{\phi}{u}\right)\frac{du}{u}\\
    &+G_4^T\Sigma_{2,2}\int_{-u_*}^{u_*}\varpi\left(u\right)\otimes\widetilde{\varpi}\left(\frac{\phi}{u}\right)\frac{du}{u}\\
    &+G_1^T\Sigma_{2,2}\int_{u_*}^{\frac{\phi}{4}}\varpi\left(u\right)\otimes\widetilde{\varpi}\left(\frac{\phi}{u}\right)\frac{du}{u}\\
    &+G_2^T\Sigma_{2,2}\int_{u_*}^{-u_*}\varpi\left(u\right)\otimes\widetilde{\varpi}\left(\frac{\phi}{u}\right)\frac{du}{u}=\left(1,0,0,0\right)\Sigma_4\Pi(\phi)
\end{split}
\end{align}
where $u_*$ is the location of the right-most three-way junction and the contours between $u_*$ and $-u_*$ should be taken anti-clockwise around $u=0$.

To see why equation~\eqref{eq: Hadamard identity for SYZ fibre in inner region} holds, recall equation~\eqref{eq: Hadamard identity for SYZ fibre}. We saw that the integral of $\Omega$ over the $T^3$ represented by a circular contour is equal to $\left(1,0,0,0\right)\Sigma_4\Pi(\phi)$. We now want to shrink the circular contours in figures~\ref{fig: standard SYZ fibres for real phi} and~\ref{fig: standard SYZ fibres for complex phi} past the singularities $\pm \frac{\phi}{4}$ and still find a $3$-cycle such that the integral of $\Omega$ is equal to the period $\left(1,0,0,0\right)\Sigma_4\Pi(\phi)$. The immediate problem with this process is that the shrunken contour near $u=0$ does not enclose the singularities at $u=\pm \frac{\phi}{4}$, so they do not contribute to the period of $\Omega$. We remedy this by including the contours ending on the singularities $u=\pm\frac{\phi}{4}$. Said differently, we derive equation~\eqref{eq: Hadamard identity for SYZ fibre in inner region} from equation~\eqref{eq: Hadamard identity for SYZ fibre} by using the identities
\begin{align}
    G_2^T\Sigma_{2,2}\oint_{\ell_{-\frac{\phi}{4}}}\varpi(u)\otimes\widetilde{\varpi}\left(\frac{\phi}{u}\right)\frac{du}{u}=&G_3^T\Sigma_{2,2}\int_{-\frac{\phi}{4}}^{-u_*}\varpi(u)\otimes\widetilde{\varpi}\left(\frac{\phi}{u}\right)\frac{du}{u}\\   
    G_2^T\Sigma_{2,2}\oint_{\ell_{\frac{\phi}{4}}}\varpi(u)\otimes\widetilde{\varpi}\left(\frac{\phi}{u}\right)\frac{du}{u}~=&G_1^T\Sigma_{2,2}\int_{u_*}^{\frac{\phi}{4}}\varpi(u)\otimes\widetilde{\varpi}\left(\frac{\phi}{u}\right)\frac{du}{u}
\end{align}
where $\ell_{\pm\frac{\phi}{4}}\in\pi_1\left(\mathbb{CP}^1\backslash\Delta,\pm u_*\right)$ is the class of a contour that encloses $\pm\frac{\phi}{4}$ (and no other singularity) in an anti-clockwise fashion. To derive these identities, we rewrite the closed integral on the left-hand side as a sum of two integrals from $u_*$ to $\pm\frac{\phi}{4}$ and back. One of these contours is on the other side of the branch cut, so we have to multiply $G_2$ by one of the monodromy matrices in section~\ref{subsec: Elliptic periods}. We then note that
\begin{align}
    -G_2+\left(I_2\otimes \widetilde{m}_{\frac{\phi}{4}}\right)G_2&=G_1\\
    -G_2+\left(I_2\otimes \widetilde{m}^{-1}_{-\frac{\phi}{4}}\right)G_2&=G_3
\end{align}

By the Picard-Lefschetz formula, $G_1$ and $G_3$ are vanishing cycles at $\frac{\phi}{4}$ and $-\frac{\phi}{4}$, respectively. This ensures that the $2$-boundaries of the special Lagrangian chains, which project onto the contours ending on $\pm\frac{\phi}{4}$, cancel. Moreover, we see that the total fibre classes are conserved at each of the three-way junctions in figure~\ref{fig: non-standard SYZ fibres for real phi} e.g.
\begin{align}
\label{eq: sum of fibre classes at left inner junction}
    G_2+G_3=&G_4\\
\label{eq: sum of fibre classes at right inner junction}
    G_1+G_2=&G_5~.
\end{align}
This guarantees that the sum of the four special Lagrangian chains, which project onto each of the four contours near $u=0$, has a vanishing $2$-boundary when considered as homology classes.

An almost identical argument applies to the four-component network near $u=\infty$, which leads to the identity
\begin{align}
\begin{split}
\label{eq: Hadamard identity for SYZ fibre in outer region}
    &~~~G_6^T\Sigma_{2,2}\int_{-4}^{-u_*}\varpi\left(u\right)\otimes\widetilde{\varpi}\left(\frac{\phi}{u}\right)\frac{du}{u}\\
    &+G_7^T\Sigma_{2,2}\int_{-u_*}^{u_*}\varpi\left(u\right)\otimes\widetilde{\varpi}\left(\frac{\phi}{u}\right)\frac{du}{u}\\
    &+G_9^T\Sigma_{2,2}\int_{u_*}^{4}\varpi\left(u\right)\otimes\widetilde{\varpi}\left(\frac{\phi}{u}\right)\frac{du}{u}\\
    &+G_2^T\Sigma_{2,2}\int_{u_*}^{-u_*}\varpi\left(u\right)\otimes\widetilde{\varpi}\left(\frac{\phi}{u}\right)\frac{du}{u}=\left(1,0,0,0\right)\Sigma_4\Pi(\phi)
\end{split}
\end{align}
where $u_*$ is the location of the right-most three-way junction. 

Each component of the four-component networks in figure~\ref{fig: non-standard SYZ fibres for real phi} is the projection of a special Lagrangian chain $L$. For $\phi\in\mathbb{R}$ such that $0<\phi<16$, the ``special condition"
\begin{equation}
    \text{Im}\left(e^{-i\theta}\Omega\right)\vert_{L}=0
\end{equation}
can be checked by a slight modification of the argument in section~\ref{subsec: SYZ fibres}. 

If $\ell$ is a contour that is the projection of a special Lagrangian chain (represented by a solid blue line in figure~\ref{fig: non-standard SYZ fibres for real phi}), we first check that it satisfies the differential equation\footnote{Note that the upper limit of the coordinate $l^0$ is set by the location of the three-way junction in figure~\ref{fig: non-standard SYZ fibres for real phi}. }
\begin{equation}
\label{eq: generic constant phase contour for SYZ fibre}
     G_i^T\Sigma_{2,2}\varpi(u)\otimes\widetilde{\varpi}\left(\frac{\phi}{u}\right)\frac{1}{u}\frac{du}{dl^0}=\left(1,0,0,0\right)\Sigma_4\Pi(\phi)~.
\end{equation}

For $0<\phi<16$, the contours ending on the singularities $u=\pm 4$ and $u=\pm\frac{\phi}{4}$ lie on the real $u$-axis and satisfy equation~\eqref{eq: generic constant phase contour for SYZ fibre}. This follows from the observation
\begin{equation}
    (1,0,0,0)\Sigma_4\Pi(\phi)\in i\mathbb{R}_{<0}
\end{equation}
and the complex conjugation matrices $f_\infty^*\otimes \widetilde{f}_\infty^*$ that we computed in section~\ref{subsec: Complex conjugation matrices}. For example,
\begin{align}
    \begin{split}
        \overline{G_1^T\Sigma_{2,2}\varpi(u)\otimes\widetilde{\varpi}\left(\frac{\phi}{u}\right)}=&G_1^T\Sigma_{2,2}\left(f_\infty^*\otimes \widetilde{f}_\infty^*    \right)\varpi(u)\otimes\widetilde{\varpi}\left(\frac{\phi}{u}\right)\\
        &=-G_1^T\Sigma_{2,2}\varpi(u)\otimes\widetilde{\varpi}\left(\frac{\phi}{u}\right)
    \end{split}
\end{align}
In other words,
\begin{equation}
    G_1^T\Sigma_{2,2}\varpi(u)\otimes\widetilde{\varpi}\left(\frac{\phi}{u}\right)\in i\mathbb{R}
\end{equation}
for $0<u<\frac{\phi}{4}$. A similar calculation leads to
\begin{equation}
    G_3^T\Sigma_{2,2}\varpi(u)\otimes\widetilde{\varpi}\left(\frac{\phi}{u}\right)\in i\mathbb{R}
\end{equation}
for $-\frac{\phi}{4}<u<0$.

The contours, labelled by $G_1$ and $G_3$, therefore satisfy the constant-phase condition in equation~\eqref{eq: generic constant phase contour for SYZ fibre} up to an orientation. This orientation is fixed by equation~\eqref{eq: Hadamard identity for SYZ fibre in inner region} with $u_*=0$, which becomes 
\begin{align}
\begin{split}
    &~~~\lim_{u_*\to 0^-}G_3^T\Sigma_{2,2}\int_{-\frac{\phi}{4}}^{u_*}\varpi\left(u\right)\otimes\widetilde{\varpi}\left(\frac{\phi}{u}\right)\frac{du}{u}\\
    &+\lim_{u_*\to 0^+}G_1^T\Sigma_{2,2}\int_{u_*}^{\frac{\phi}{4}}\varpi\left(u\right)\otimes\widetilde{\varpi}\left(\frac{\phi}{u}\right)\frac{du}{u}
    =\left(1,0,0,0\right)\Sigma_4\Pi(\phi)
\end{split}
\end{align}
We note that the two integrals on the left-hand side are equal. This is because we can change variables to $-u$ in either one of the integrals and use the $u\mapsto -u$ symmetry of the periods i.e.\footnote{Note that the second factor differs from the expression in equation~\eqref{eq: symmetry of elliptic periods} by a monodromy matrix. This reflects the different choice of analytic continuation path between $u$ and $-u$.}
\begin{equation}
    \begin{pmatrix} 1 & 0 \\ 2 & 1\end{pmatrix}\otimes \begin{pmatrix} 1 & 2 \\ -2 & -3\end{pmatrix}\varpi(u)\otimes\widetilde{\varpi}\left(\frac{\phi}{u}\right)=\varpi(-u)\otimes\widetilde{\varpi}\left(\frac{\phi}{-u}\right)~.
\end{equation}
We also note that
\begin{equation}
\label{eq: u to minus u symmetry on G1 and G3}
    -G_3=\begin{pmatrix} 1 & 0 \\ 2 & 1\end{pmatrix}\otimes \begin{pmatrix} 1 & 2 \\ -2 & -3\end{pmatrix}G_1~.
\end{equation}

This fixes the orientation in figure~\ref{fig: non-standard SYZ fibres for real phi} for the two straight contours near $u=0$. An entirely analogous argument can be used to show that the contours labelled $G_6$ and $G_9$ also satisfy the constant-phase condition in equation~\eqref{eq: generic constant phase contour for SYZ fibre}.

The group $(\mathbb{Z}/2\mathbb{Z})^3$ preserves $\omega$ and $\Omega$, so each translate of a special Lagrangian chain has the same phase. Equation~\eqref{eq: u to minus u symmetry on G1 and G3} describes the induced action on the fibre classes of the two legs.

We saw in section~\ref{subsec: SYZ fibres} that the $G_2$ contours foliate the upper-half $u$-plane. The foliation of the lower-half plane follows by complex conjugation e.g.
\begin{equation}
    (f_\infty^*\otimes\widetilde{f}_\infty^*)G_2=G_5
\end{equation}
in the interval $0<u<\frac{\phi}{4}$,
\begin{equation}
    (f_\infty^*\otimes\widetilde{f}_\infty^*)G_2=G_2
\end{equation}
in the interval $\frac{\phi}{4}<u<4$, and
\begin{equation}
    (f_\infty^*\otimes\widetilde{f}_\infty^*)G_2=G_4~.
\end{equation}
in the interval $-\frac{\phi}{4}<u<0$. It follows that the SYZ fibres and the special Lagrangian chains that continue them cover a dense open subset of $\mathcal{E}\times_{\mathbb{CP}^1}\widetilde{\mathcal{E}}$.

\begin{figure}[p]
    \centering
    \includegraphics[trim={50pt, 0, 50pt, 50pt}, width=0.85\linewidth]{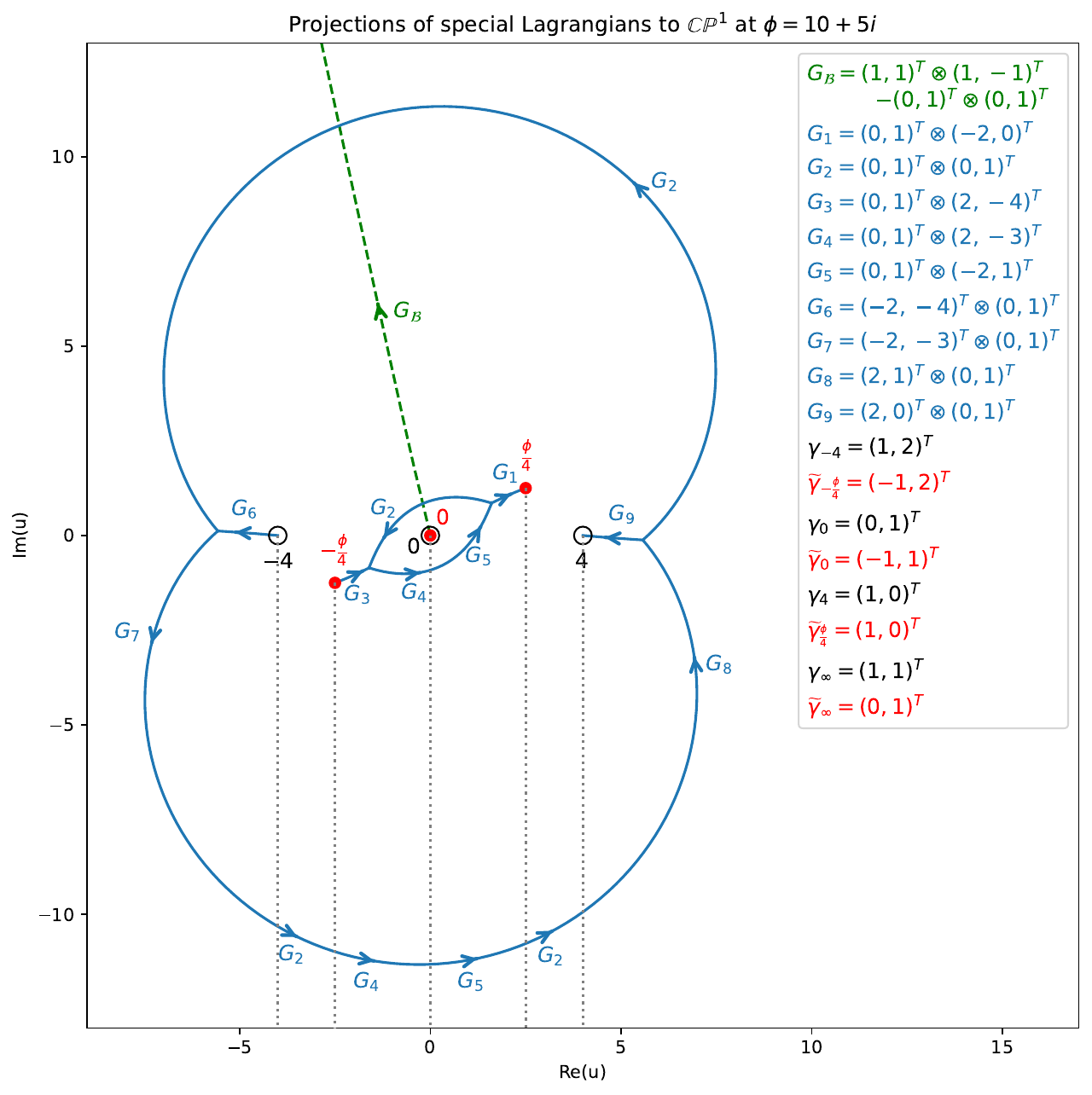}
    \caption{Each solid blue contour is the projection of a special Lagrangian chain $L_0^{(a)}\rightarrow\mathcal{E}\times_{\mathbb{CP}^1}\widetilde{\mathcal{E}}$ or $L_\infty^{(a)}\rightarrow\mathcal{E}\times_{\mathbb{CP}^1}\widetilde{\mathcal{E}}$ to $\mathbb{CP}^1$. Each chain has the same phase $\theta(\phi)$ as an SYZ fibre and both $\sum_{a\in\{1,2,3,4\}}\int_{L_0^{(a)}}\Omega(\phi)$ and $\sum_{a\in\{2,6,7,9\}}\int_{L_\infty^{(a)}}\Omega(\phi)$ have the same period. The dashed green contour is a projection of another special Lagrangian submanifold $s_{1,1}:\mathcal{B}\rightarrow \mathcal{E}\times_{\mathbb{CP}^1}\widetilde{\mathcal{E}}$ where $\mathcal{B}$ is the moduli space of the SYZ fibres and the chains that continue them. The dotted grey lines are branch cuts for the elliptic periods. The legend displays the vanishing cycles $\gamma_{u_*}$ and $\widetilde{\gamma}_{u_*}$ for singular elliptic fibres $E_{u_*}$ and $\widetilde{E}_{\frac{\phi}{u_*}}$, respectively.}
    \label{fig: non-standard SYZ fibres for complex phi}
\end{figure}

We confirm numerically that the networks in figure~\ref{fig: non-standard SYZ fibres for real phi} survive a small deformation of complex structure $\phi$. This is illustrated by figure~\ref{fig: non-standard SYZ fibres for complex phi}.

Just as in section~\ref{subsec: SYZ fibres}, all of the fibre classes $G_a$ that label the four-component networks are of the form $\gamma\otimes\widetilde{\gamma}$. It follows that all of the $L_0^{(a)}\rightarrow \mathcal{E}\times_{\mathbb{CP}^1}\widetilde{\mathcal{E}}$ and $L_\infty^{(a)}\rightarrow \mathcal{E}\times_{\mathbb{CP}^1}\widetilde{\mathcal{E}}$ are Lagrangian with respect to the K\"ahler form $\omega$ in equation~\eqref{eq: Kahler form on fibred product}.

In any discussion of the SYZ proposal, the moduli of special Lagrangians play a central role. Our claim is that the SYZ fibres are continued by special Lagrangian $3$-chains, so we need to understand their moduli/parameters. With this in mind, consider a four-component network near $u=0$. Our point applies equally well to networks near $u=\infty$.

The fibres above a junction $u_*$ are of the form 
\begin{equation}
    S^1\times\left( S^1\cup S^1 \cup S^1\right)\subset E_{u_*}\times\widetilde{E}_\frac{\phi}{u_*}~.
\end{equation}
Each circle in $S^1\cup S^1 \cup S^1\subset \widetilde{E}_{\frac{\phi}{u_*}}$ is the image of a straight line in the Jacobian of $\widetilde{E}_{\frac{\phi}{u_*}}$. We can arrange these straight lines so that they form the edges of a triangle in $\mathbb{C}$. This relates the moduli of the $S^1$s. If one of the straight lines in $\mathbb{C}$ is moved, the others must also move in order to preserve the triangle that they form. In this way, we are able to parametrise deformations of the four-component networks by three real parameters. We have a single modulus that controls the embedding of the first $S^1$ factor in $E_u$ and another that controls the embedding of either $S^1$ (away from a junction) or $S^1\cup S^1\cup S^1$ (at a junction).  The third modulus controls the location of the junctions and can be taken to be the intersection of the four-component network with the positive imaginary axis. The holomorphic triangles appear naturally in the fibre above a junction, and we cannot help but speculate that they have a role to play as disc instantons.

\subsection{Moduli space of $T^3$ and special Lagrangian $3$-chains}
\label{subsec: Moduli space of T3 and 3-chains}

The green dashed contour in figure~\ref{fig: non-standard SYZ fibres for real phi} is the projection of a special Lagrangian submanifold $s_{0,0}:\mathcal{B}\rightarrow\mathcal{E}\times_{\mathbb{CP}^1}\widetilde{\mathcal{E}}$.\footnote{$s_{0,0}(\mathcal{B})$ and $s_{1,1}(\mathcal{B})$ project down to the same contour for real $\phi$ such that $0<\phi<16$.} It has three open sets $U_0\subset \mathcal{B}$, $U_{T^3}\subset \mathcal{B}$, and $U_{\infty}\subset \mathcal{B}$ that parametrise deformations of the various special Lagrangian submanifolds and chains. The open set $U_{T^3}$ parametrises the deformations of special Lagrangian $T^3$s while $U_{0}$ and $U_{\infty}$ parametrise the deformations of special Lagrangian chains.

What we have is not quite a fibration because of the ``legs'' of the four-component networks that end on $u\in\left\{\pm\frac{\phi}{4},\pm4\right\}$. Without these legs, $\mathcal{B}$ would be the base of an SYZ fibration and we would look for special Lagrangian sections
\begin{equation}
    s_{n,\widetilde{n}}:\mathcal{B}\rightarrow \mathcal{E}\times_{\mathbb{CP}^1}\widetilde{\mathcal{E}}.
\end{equation}

 We keep the notation $\mathcal{B}$ and $s_{n,\widetilde{n}}$ for ``base" and ``section" to remind the reader of the intuition, but stress that there is no fibration. We will find many suitable $s_{n,\widetilde{n}}$ and label the possible choices by $n,\widetilde{n}\in\mathbb{Z}$. We will see later in this section that not all choices $n,\widetilde{n}\in\mathbb{Z}$ lead to special Lagrangians.

We assume that the image of $\mathcal{B}\xrightarrow{s_{n,\widetilde{n}}}\mathcal{E}\times_{\mathbb{CP}^1}\widetilde{\mathcal{E}}$ is the union of $S^1\times S^1\rightarrow E_u\times\widetilde{E}_{\frac{\phi}{u}}$ over a contour in $\mathbb{CP}^1$. We assume that the $S^1\times S^1$ map to straight lines in the product of Jacobians of elliptic curves so, once again, the problem of satisfying the ``special condition" of equation \eqref{eq: special condition} is reduced to the problem of finding a suitable contour in $\mathbb{CP}^1$.

As before, we denote the periods of the Poincar\'e dual of $[S^1\times S^1]\in H_2\left(E_u\times \widetilde{E}_{\frac{\phi}{u}},\mathbb{Z}\right)$ by $G_\mathcal{B}\in\mathbb{Z}^4$. The holomorphic $3$-form cannot have $dz\wedge d\overline{z}$ and $d\widetilde{z}\wedge d\overline{\widetilde{z}}$ components, so it only detects the mixed K\"unneth  components of $[S^1\times S^1]$ in $\mathbb{Z}^4\cong H_1(E_u,\mathbb{Z})\otimes H_1\left(\widetilde{E}_{\frac{\phi}{u}},\mathbb{Z}\right)$. We also work with the inhomogeneous coordinate $u$ on $\mathbb{CP}^1$ that was used in the computation of the Picard-Fuchs operator~\eqref{eq: pullback of L_A}.

As in previous sections, the ``special condition" over the fibre class represented by $G_\mathcal{B}$ now leaves us with the non-linear ODE
\begin{equation}
    \label{eq: constant phase condition with b^0}
    G_\mathcal{B}^T\Sigma_{2,2}\varpi(u)\otimes\widetilde{\varpi}\left(\frac{\phi}{u}\right)\frac{1}{u}\frac{du}{db^0}=\left(0,\frac{n\widetilde{n}+1}{2},\frac{1}{8},0\right)\Sigma_4\Pi(\phi)~
\end{equation}
for some $n,\widetilde{n}\in\mathbb{Z}$. The absolute value of the right-hand side can be changed by a reparametrisation. With the benefit of hindsight, we have chosen a right-hand side that guarantees that $0<b^0<1$. This will be justified shortly. 

We want to find a suitable solution of equation~\eqref{eq: constant phase condition with b^0} and we start by observing figure~\ref{fig: complete SYZ Fibration} on page \pageref{fig: complete SYZ Fibration}. Each of the solid blue contours is the projection under $\mathcal{E}\times_{\mathbb{CP}^1}\widetilde{\mathcal{E}}\xrightarrow{\pi}\mathbb{CP}^1$ of a special Lagrangian chain. We note that each of the networks they form intersects the positive imaginary axis exactly once. This is what you would expect of the projection $\pi\circ s_{n,\widetilde{n}}\left(\mathcal{B}\right)\subset\mathbb{CP}^1\backslash\Delta$, so we suspect that it is a deformation of $i\mathbb{R}_{>0}$ with the same end points. In fact, for real $\phi$ such that $0<\phi<16$, we will show that $\pi\circ s_{n,\widetilde{n}}\left(\mathcal{B}\right)=i\mathbb{R}_{>0}$. The associated fibre class $G_\mathcal{B}$ is determined as follows.

For $0<\phi<16$ and $u\in i\mathbb{R}_{>0}$, the expansions of $\varpi(u)$ and $\widetilde{\varpi}\left(\frac{\phi}{u}\right)$ in equations~\eqref{eq: varpi(u) around u=0} and~\eqref{eq: tilde elliptic periods expansion} imply that
\begin{align}
    (0,1)\Sigma_2\varpi(u)&=-(2\pi i) f_0(u)\in-i\mathbb{R}_{>0} \\
    (0,1)\Sigma_2\widetilde{\varpi}\left(\frac{\phi}{u}\right)&=-(2\pi i) f_0\left(\frac{\phi}{u}\right)\in-i\mathbb{R}_{>0}~.
\end{align}
for $u$ sufficiently small and large, respectively. In fact, they are true on all of $i\mathbb{R}_{>0}$ because the Picard-Fuchs operator  (equation~\eqref{eq: pullback of L_A}) contains only even powers of $u$. In other words, the problem of analytic continuation on $i\mathbb{R}_{>0}$ reduces to the problem of solving a real ODE. We also use the fact that a period of a smooth elliptic curve cannot vanish and all of the elliptic fibres above $i\mathbb{R}_{>0}$ are smooth. A similar argument (now involving logarithms) implies that
\begin{equation}
    (1,1)\Sigma_2\varpi(u)\in\mathbb{R}_{<0} ~~~~~~ \text{and} ~~~~~~ (1,-1)\Sigma_2\widetilde{\varpi}\left(\frac{\phi}{u}\right)\in\mathbb{R}_{<0}
\end{equation}
for $0<\phi<16$ and $u\in i\mathbb{R}_{>0}$. In summary, we have found the identities
\begin{align}
\label{eq: constant phase condition on iR_>0 for positive phi}
    -(0,1)\otimes(0,1)\Sigma_{2,2}\varpi(u)\otimes\widetilde{\varpi}\left(\frac{\phi}{u}\right)&\in\mathbb{R}_{>0}\\
    (1,1)\otimes(1,-1)\Sigma_{2,2}\varpi(u)\otimes\widetilde{\varpi}\left(\frac{\phi}{u}\right)&\in\mathbb{R}_{>0}
\end{align}
for $u\in i\mathbb{R}_{>0}$ and $0<\phi<16$. It follows that equation~\eqref{eq: constant phase condition with b^0} can be solved by a contour that runs upward along the imaginary axis with $\theta=0$. The fibre class can be chosen to be $G=-\left(0,1\right)^T\otimes\left(0,1\right)^T$,  $G=\left(1,1\right)^T\otimes\left(1,-1\right)^T$ or any positive integer linear combination of these two classes.

We find the following identities
\begin{align}
\label{eq: Hadamard integral identity for (0,1)x(0,1) over positive imaginary axis}
    -(0,1)\otimes(0,1)\Sigma_{2,2}\int_0^{+i\infty}\varpi(u)\otimes\widetilde{\varpi}\left(\frac{\phi}{u}\right)\frac{du}{u}&=\left(0,\frac{1}{2},0,0\right)\Sigma_4\Pi(\phi)\\
\label{eq: Hadamard integral identity for (1,1)x(1,-1) over positive imaginary axis}     (1,1)\otimes(1,-1)\Sigma_{2,2}\int_0^{+i\infty}\varpi(u)\otimes\widetilde{\varpi}\left(\frac{\phi}{u}\right)\frac{du}{u}&=\left(0,\frac{1}{2},\frac{1}{8},0\right)\Sigma_4\Pi(\phi)~.
\end{align}
We expect such identities because the union of either $-\left(0,1\right)^T\otimes\left(0,1\right)^T$ or $\left(1,1\right)^T\otimes\left(1,-1\right)^T$ over $i\mathbb{R}_{>0}$ determines a $3$-cycle. It follows that the integral of $\Omega(\phi)$ over either $3$-cycle is a solution of the Picard-Fuchs equation. These integrals are displayed on the left-hand sides of equations~\eqref{eq: Hadamard integral identity for (0,1)x(0,1) over positive imaginary axis} and~\eqref{eq: Hadamard integral identity for (1,1)x(1,-1) over positive imaginary axis}. They are $\frac{1}{8}\mathbb{Z}$ linear combinations of the components of $\Pi(\phi)$ where, as always, the factor of $\frac{1}{8}$ is a result of the fact that the periods $\Pi(\phi)$ are computed over a basis of integral $3$-cycles on an $8:1$ quotient of $\mathcal{E}\times_{\mathbb{CP}^1}\widetilde{\mathcal{E}}$. We fix the precise linear combinations on the right-hand side of equations~\eqref{eq: Hadamard integral identity for (0,1)x(0,1) over positive imaginary axis} and~\eqref{eq: Hadamard integral identity for (1,1)x(1,-1) over positive imaginary axis} by numerically computing both the periods on the left-hand side and all of the components of $\Pi(\phi)$ for several values of $\phi$ such that $0<\phi<16$. We then solve linear equations and find the fractions on the right-hand side. The denominators of these fractions are bounded by $8$. This bound, together with a certified computation of these identities, leads to a proof.

We are now left with the question - which linear combinations of the above $3$-cycles should we use to define the special Lagrangian $s_{n,\widetilde{n}}\left(\mathcal{B}\right)$?

In the original proposal of SYZ \cite{Strominger:1996it}, the SYZ fibres are parametrised by another special Lagrangian submanifold of $X_\phi$ that is the mirror of a D6-brane on the mirror $X_\phi^\vee$. The mirror of a D6-brane is expected to have periods that grow like $\log^3\phi$ near a large complex structure point \cite{Ooguri:1996ck}. This provides some constraints. For example, the fibre class $-(0,1)^T\otimes(0,1)^T$ is immediately ruled out because
\begin{equation}
    \left(0,\frac{1}{2},0,0\right)\Sigma_4\Pi(\phi)=(2\pi i)^2\log\left(\frac{\phi}{2^8}\right)+\mathcal{O}\left(\phi^2\log(\phi)\right)~.
\end{equation}
On the other hand, 
\begin{equation}
    \left(0,\frac{1}{2},\frac{1}{8},0\right)\Sigma_4\Pi(\phi)=-\frac{8}{3}\log^3\left(\frac{\phi}{2^8}\right)+\frac{(2\pi i)^2}{3}\log\left(\frac{\phi}{2^8}\right)+16\zeta(3)+\mathcal{O}\left(\phi^2\log^3\phi\right)~,
\end{equation}
so the fibre class $(1,1)^T\otimes(1,-1)^T$ over the interval $i\mathbb{R}_{>0}$ leads to periods with the expected growth at $\phi=0$. However, we are still free to add positive multiples of $-(0,1)^T\otimes(0,1)^T$ to $(1,1)^T\otimes(1,-1)^T$ without changing the image of $u(b^0)$ or the leading asymptotics of the period of $\Omega(\phi)$.

It follows that
\begin{equation}
    G_\mathcal{B}^T\Sigma_{2,2}\int_0^{i\infty}\varpi(u)\otimes\widetilde{\varpi}\left(\frac{\phi}{u}\right)\frac{du}{u}=\left(0,\frac{n\widetilde{n}+1}{2},\frac{1}{8},0\right)\Sigma_4\Pi(\phi)~
\end{equation}
for 
\begin{equation}
\label{eq: fibre class for section s_n(B)}
    G_\mathcal{B}=\begin{pmatrix} 1 \\ 1\end{pmatrix}\otimes\begin{pmatrix} 1 \\ -1\end{pmatrix}-\begin{pmatrix} 0 \\ n\end{pmatrix}\otimes\begin{pmatrix} 0 \\ \widetilde{n}\end{pmatrix}
\end{equation}

\begin{figure}
    \centering
    \includegraphics[trim={50pt, 400pt, 50pt, 100pt}, width=0.85\linewidth]{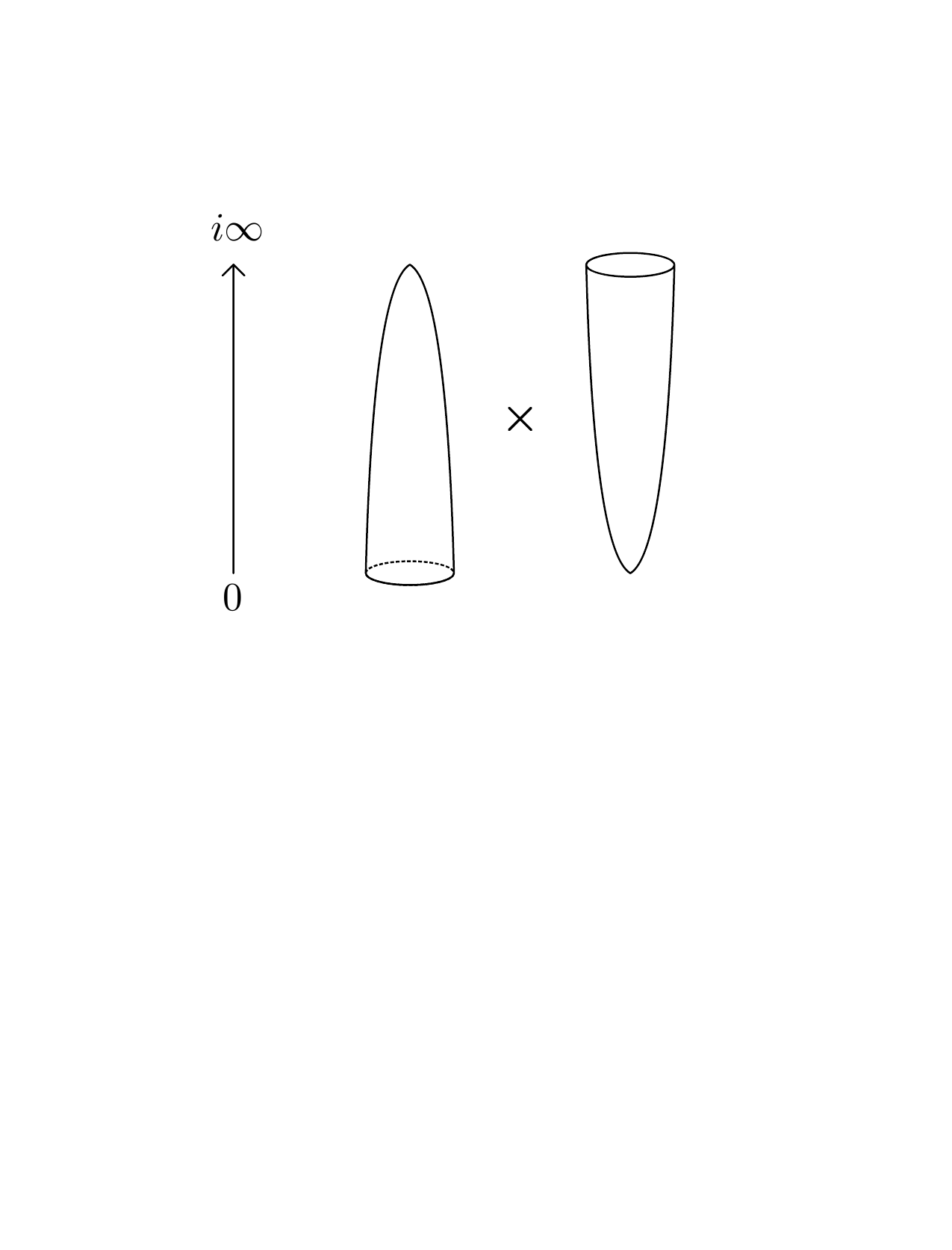}
    \caption{The fibred product of two discs with inverted radii is topologically an $S^3$.}
    \label{fig: gluing two discs with inverted radii}
\end{figure}

We note that $s_{0,0}\left(\mathcal{B}\right)$ is the union of $S^1\times S^1$ in the class $\left(1,1\right)^T\otimes\left(1,-1\right)^T$ over the interval $i\mathbb{R}_{>0}$. This has the topology $S^3\backslash(S^1\sqcup S^1)\cong T^2\times (0,1)$ where the two circles form a Hopf link. This follows from the observation that $(1,1)^T$ and $(1,-1)^T$ represent the vanishing cycles of $E_\infty$ and $\widetilde{E}_{\frac{\phi}{0}}$, respectively. The union of a circle in either homology class over the positive imaginary axis $i\mathbb{R}_{>0}$ is topologically a punctured disc. We can construct an $S^3$ as the fibred product of the two discs over an interval (see figure~\ref{fig: gluing two discs with inverted radii}). A one line proof that this is topologically an $S^3$ begins by representing the two discs by $|Z_1|\leq 1$ and $|Z_2|\leq 1$ with $Z_i\in\mathbb{C}$. An $S^3$ in $\mathbb{C}^2$ is then given by $|Z_1|^2+|Z_2|^2= 1$. If one of the discs is at large radius, the other disc must be at small radius. We do not include the end points $u=0$ and $u=\infty$ of $i\mathbb{R}_{>0}$, so we find $S^3\backslash(S^1\sqcup S^1)$ instead of $S^3$. The closure of $s_{0,0}\left(\mathcal{B}\right)$ depends on the type of singular elliptic fibres at $u=0$ and $u=\infty$ as well as the precise embeddings of $S^1\times S^1\rightarrow E_u\times\widetilde{E}_\frac{\phi}{u}$. A closure that just includes the centres of the discs at $u=0$ and $u=\infty$ would leave us with an $S^3$, as predicted by Gross \cite{Gross2001Topological}.

An identical argument shows that the union of $S^1\times S^1$ in the class $-(0,1)^T\otimes(0,1)^T$ over the interval $i\mathbb{R}_{>0}$ has the topology $S^3\backslash(S^1\sqcup S^1)\cong T^2\times (0,1)$.

We want $s_{n,\widetilde{n}}\left(\mathcal{B}\right)$ to be Lagrangian and this restricts our choice of K\"ahler form. We see this by being more specific about the embedding of the fibres. We identify the product of elliptic fibres $E_u\times \widetilde{E}_{\frac{\phi}{u}}$ with the product of the Jacobians and, given a choice of fibre class $G=\gamma_1\otimes\widetilde{\gamma}_1-\gamma_2\otimes\widetilde{\gamma}_2$, we define the embeddings

\begin{align}
\label{eq: embedding of G_+ fibres}
    \begin{split}
    z\left(u(b^0),pt(b^i)\right) 
    &= \left[b^1\gamma_1 + b^2\gamma_2\right]^T\Sigma_2\begin{pmatrix} 1 \\ \tau\left(u(b^0)\right)\end{pmatrix}+\left(a+b\tau(u(b^0))\right)\\    
    \widetilde{z}(u(b^0),\widetilde{pt}\left(b^i)\right) &= \left[b^1\widetilde{\gamma}_2 + b^2\widetilde{\gamma}_1\right]^T\Sigma_2\begin{pmatrix} 1 \\ \widetilde{\tau}\left(\frac{\phi}{u(b^0)}\right)\end{pmatrix} + \widetilde{a}+\widetilde{b}\widetilde{\tau}\left(\frac{\phi}{u(b^0)}\right)
    \end{split}
\end{align}
where $a,b,\widetilde{a},\widetilde{b}\in\mathbb{R}$ are parameters. These embeddings are periodic with respect to the $S^1$ coordinates $b^1$ and $b^2$. At fixed $b^0$, they satisfy the key property
\begin{equation}
    dz\wedge d\widetilde{z}|_{S^1\times S^1}=G^T\Sigma_{2,2}\begin{pmatrix} 1 \\\tau(u(b^0))\end{pmatrix}\otimes\begin{pmatrix} 1 \\\widetilde{\tau}\left(\frac{\phi}{u(b^0)}\right)\end{pmatrix} db^1\wedge db^2~.
\end{equation}

A straightforward computation leads to
\begin{equation}
\label{eq: SJ Kahler form restricted to B for non-seperate G}
\omega|_{s_{n,\widetilde{n}}\left(\mathcal{B}\right)}=2\left(\nu\gamma_1^T\Sigma_2\gamma_2-\widetilde{\nu}\widetilde{\gamma}_1^T\Sigma_2\widetilde{\gamma}_2\right)db^1\wedge db^2
\end{equation}

The K\"ahler form $\omega$ in equation~\eqref{eq: Kahler form on fibred product} has parameters $\nu$ and $\widetilde{\nu}$. We set $G=G_\mathcal{B}$ and  find that $\omega|_{s_{n,\widetilde{n}}\left(\mathcal{B}\right)}=0$ if and only if they satisfy the constraint
\begin{equation}
    \nu n-\widetilde{\nu}\widetilde{n}=0~.
\end{equation}

We note that a choice of $s_{n,\widetilde{n}}(\mathcal{B})$ is mapped by the $\left(\mathbb{Z}/2\mathbb{Z}\right)^3$ symmetry described in section~\ref{subsec: The Symmetries} to other special Lagrangian submanifolds. For example, $g_1$ and $g_2$ map $u$ to $-u$. It follows that $g_1s_{n,\widetilde{n}}\left(\mathcal{B}\right)$ and $g_2s_{n,\widetilde{n}}\left(\mathcal{B}\right)$ are special Lagrangian submanifolds that project down to constant-phase contours on $i\mathbb{R}_{<0}$. 

Finally, the proofs apply in the region $-16<\phi<0$ as well because of the $\phi\mapsto-\phi$ and $u\mapsto-u$ symmetries of the periods. We only need to keep track of how the fibre classes transform under these symmetries.

\section{Affine Structures and Semi-Flat Mirrors}
\label{sec: Affine Structures and Semi-Flat Mirrors}

\subsection{Affine structures}

After the original proposal of Strominger, Yau and Zaslow \cite{Strominger:1996it}, Hitchin constructed two dual affine structures on the base $\mathcal{B}$ of an SYZ fibration \cite{hitchin1997moduli}. This let him interpret the process of dualising the SYZ fibres as a Legendre transform. We give a lightning review of semi-flat mirror symmetry and apply it to our SYZ construction in the following subsections. What we have is not quite a $T^3$ fibration. Nevertheless, we are able to apply the results of \cite{hitchin1997moduli} to find semi-flat mirrors of open sets in $\mathcal{E}\times_{\mathbb{CP}^1}\widetilde{\mathcal{E}}$.

The semi-flat mirror construction begins with the observation that, if $\mathcal{B}$ is the local moduli space of a special Lagrangian $T^3$, it carries an $L^2$-metric that was first described by McLean \cite{McLean1998Deformations}.

If $U\subset \mathcal{B}$ is an open set and $F:U\times T^3\rightarrow X$ is a smooth map such that $F\left(b,T^3\right)$ is an SYZ fibre at $b$, we decompose the K\"ahler form $\omega$ and holomorphic $3$-form as
\begin{align}
    F^*\omega=&\sum_{i=0}^2db^i\wedge\widehat\theta_i+\ldots\\
    F^*\text{Im}\left(e^{-i\theta(\phi)}\Omega\right)=&\sum_{i=0}^2db^i\wedge\widehat\eta_i+\ldots
\end{align}
where the ellipses denote terms that involve two or three $db^i$ terms. The differential forms $\widehat{\theta}_i|_{T^3}$ and $\widehat{\eta}_j|_{T^3}$ define the period matrices
\begin{equation}
     \lambda_{Ii}=\int_{A_I}\widehat{\theta}_{i}\vert_{T^3}~~~~~~~~~~~~\text{and}~~~~~~~~~~~~ \mu_{j}^J=\int_{B^J} \widehat{\eta}_j\vert_{T^3}
\end{equation}
where $\text{span}_{\mathbb{Z}}\{A_I\}= H_1\left(T^3,\mathbb{Z}\right)$ and $\text{span}_{\mathbb{Z}}\{B^J\}= H_2\left(T^3,\mathbb{Z}\right)$ are defined so that $A_I\cap B^J=\delta_I^J$. This defines a Riemannian metric on $U\subset\mathcal{B}$, given by
\begin{equation}
    g_{\mathcal{B}}=-dx_I dy^I =-\sum_{i,j=0}^2\int_{T^3}\widehat{\theta}_i\wedge\widehat{\eta}_jdb^idb^j
\end{equation}
where
\begin{equation}
    dx_I=\lambda_{Ii}db^i ~~~~~~~~~~~~\text{and}~~~~~~~~~~~~ dy^J=\mu_{j}^Jdb^j
\end{equation}

are closed forms. The period matrices $\lambda_{Ij}(b)$ and $\mu_j^J(b)$ depend on a point $b\in\mathcal{B}$ and a choice of cycles $A_I$ and $B^J$. An important observation is that these choices of bases may undergo monodromy as the point $b$ is varied. In other words, when continued around $\mathcal{B}$, the differential $dx_I$ may transform as
\begin{equation}
    dx_I\mapsto M^J_I dx_J
\end{equation}
for some $M\in GL(3,\mathbb{Z})$. The condition $A_I\cap B^J=\delta_I^J$ then implies that
\begin{equation}
    dy^J \mapsto (M^{-1})_K^Jdy^K.
\end{equation}
Crucially, we see that the metric $g_\mathcal{B}$ is monodromy invariant.

Locally, the differentials $dx_I$ and $dy^J$ may be integrated to find the affine coordinates $x_I$ and $y^J$. The word affine here refers to the fact that these coordinates are defined up to certain $GL(3,\mathbb{Z})$ transformations and the addition of an integration constant. 

Consider the period map
\begin{equation}
    \mathcal{P}: U\rightarrow H^1(T^3,\mathbb{R})\times H^2\left(T^3,\mathbb{R}\right)~
\end{equation}
for $U\subset \mathcal{B}$ a sufficiently small contractible open set. In some cohomology basis, the map $\mathcal{P}$ is given by
\begin{equation}
    \mathcal{P}(b)=\left( x_I(b) \alpha^I, y^J(b)\beta_J\right)
\end{equation}
where $\text{span}_\mathbb{Z}\{\alpha^I\}=H^1(T^3,\mathbb{Z})$ and $\text{span}_\mathbb{Z}\{\beta_J\}=H^2(T^3,\mathbb{Z})$ are such that\footnote{Note that we can always enlarge the domain of $\mathcal{P}$ by passing to the universal cover of $\mathcal{B}$. This accounts for the monodromy of $\alpha^I$ and $\beta_J$.}
\begin{equation}
    \int_{A_I}\alpha^J=\int_{B^J}\beta_I=\delta_I^J.
\end{equation}
The manifold $H^1(T^3,\mathbb{R})\times H^2\left(T^3,\mathbb{R}\right)$ carries the symplectic form
\begin{equation}
    w\left((\theta,\eta),(\theta',\eta')\right) = \int_{T^3}(\theta\wedge\eta'-\theta'\wedge\eta)~,
\end{equation}
and Hitchin showed that $\mathcal{P}(U)$ is Lagrangian with respect to $w$.

We can think of $\mathcal{P}$ as a map from $U\subset \mathcal{B}$ into the cotangent bundle of $H^1(T^3,\mathbb{R})$ or $H^2(T^3,\mathbb{R})$. If we think of $H^2(T^3,\mathbb{R})$ as the cotangent space, then 
\begin{equation}
    y^I = \frac{\partial \Phi}{\partial x_I}~.
\end{equation}
On the other hand, if we view $H^1(T^3,\mathbb{R})$ as the cotangent space, then 
\begin{equation}
    x_I = \frac{\partial \Psi}{\partial y^I}~.
\end{equation}
Either way, the metric $g_\mathcal{B}$ is determined by a scalar potential
\begin{equation}
    g_\mathcal{B} = -\sum_{I,J=0}^2\frac{\partial^2 \Phi}{\partial x_I\partial x_J}dx_Idx_J = -\sum_{I,J=0}^2\frac{\partial^2 \Psi}{\partial y^I\partial y^J}dy^Idy^J~.
\end{equation}
Given one potential, the other may be found by a Legendre transform
\begin{equation}
    \Psi(y) = x_Iy^I-\Phi(x).
\end{equation}

The semi-flat mirror is a special Lagrangian $T^3$ fibration over $U$ with respect to a dual K\"ahler form $\omega^\vee$ and a dual holomorphic $3$-form $\Omega^\vee$.

If $b^i$ are coordinates on $U\subset\mathcal{B}$ and $l^I$ are coordinates on each of the $S^1$ factors of the $T^3$ SYZ fibres, we let $l^\vee_I$ be coordinates on each $S^1$ factor of the dual $T^3$. The semi-flat complex structure is then defined by
\begin{align}
    \begin{split}
        J^\vee\left(\partial_{b^i}\right)&=\sum_{I=0}^2\lambda_{Ii}\frac{\partial}{\partial l^\vee_I}\\
        J^\vee\left( \sum_{I=0}^2\lambda_{Ii}\frac{\partial}{\partial l^\vee_I}\right)&=-\partial_{b^i}
    \end{split}~.
\end{align}

In other words, 
\begin{equation}
    z^\vee_I = x_I+i l^\vee_I
\end{equation}
are dual complex coordinates and 
\begin{equation}
    \Omega^\vee=dz_0^\vee\wedge dz_1^\vee\wedge dz_2^\vee
\end{equation}
is a dual holomorphic $3$-form.

As indicated by the name ``semi-flat", the metric is chosen to be flat along the dual $T^3$ fibres. It is K\"ahler with a K\"ahler form given by
\begin{equation}
\label{eq: dual Kahler form}
    \omega^\vee=-dy^J\wedge dl^\vee_J~.
\end{equation}

The exchange of complex structure with symplectic structure is an essential feature of mirror symmetry, and the semi-flat mirror construction illustrates this well. The K\"ahler form $\omega^\vee$ depends only on the period matrix $\mu_j^J$ that we construct using $\Omega$ and not on the period matrix $\lambda_{Ii}$ that we construct using $\omega$. Similarly, $J^\vee$ depends only on $\lambda_{Ii}$ and not on $\mu_j^J$.

In the following subsections, we will construct semi-flat mirrors of open sets in $\mathcal{E}\times_{\mathbb{CP}^1}\widetilde{\mathcal{E}}$. In the open set where we have an SYZ fibration by special Lagrangian $T^3$s, the computation of $\omega^\vee$ and $J^\vee$ is entirely algorithmic. Outside of this open set, there are two more open sets where the $T^3$s are continued by special Lagrangian $3$-chains. We will show that a slight modification of the usual semi-flat mirror construction also yields semi-flat mirrors of these open sets.

\subsection{Semi-flat mirror from $T^3$ fibres}

For the $T^3$ SYZ fibres, we define the induced $1$-forms $\widehat{\theta}_i$ and $2$-forms $\widehat{\eta}_i$ by
\begin{align}
    F^*\omega=&\sum_{i=0}^2db^i\wedge\widehat\theta_i+\ldots\\
    \label{eq: expansion of pullback of imaginary part of 3-form}
    \frac{F^*\text{Im}\left(e^{-i\theta(\phi)}\Omega\right)}{|(1,0,0,0)\Sigma_4\Pi(\phi)|}=&\sum_{i=0}^2db^i\wedge\widehat\eta_{i}+\ldots
\end{align}
where the ellipses denote terms that involve two or three $db^i$ terms. The phase $\theta(\phi)$ is determined by the period over a generic SYZ fibre i.e.
\begin{equation}
    \theta(\phi)=\arg\int_{T^3}\Omega(\phi)=\arg\,(1,0,0,0)\Sigma_4\Pi(\phi)~.
\end{equation}
The factor of $|(1,0,0,0)\Sigma_4\Pi(\phi)|$ in equation~\eqref{eq: expansion of pullback of imaginary part of 3-form} is an aesthetic choice. It simply scales the induced metric on $U\subset\mathcal{B}$ by a $\phi$-dependent constant. The same constant normalises the dual K\"ahler form $\omega^\vee$.

Let $u(l^0,b^0)$ be the projection of $T^3$ to $\mathbb{CP}^1$. We find

\begin{align}
\label{eq: theta0 on T3}
\widehat{\theta}_0|_{T^3}=&-2g_{u\overline{u}}|\partial_{l^0}u|^2H dl^0\\
    \widehat{\theta}_1|_{T^3}=&2\nu dl^1\\
    \widehat{\theta}_2|_{T^3}=&2\widetilde{\nu} dl^2\\
    \widehat{\eta}_0|_{T^3}=&Hdl^1\wedge dl^2\\
    \widehat{\eta}_1|_{T^3}=&\text{Im}\tau\,dl^0\wedge dl^2\\
\label{eq: eta2 on T3}
    \widehat{\eta}_2|_{T^3}=&-\text{Im}\widetilde{\tau}\,dl^0\wedge dl^1
\end{align}
where 
\begin{equation}
    g_{u\overline{u}}(u,\overline{u})=\frac{\text{Im}\left(\tau(u)\right)\,\text{Im}\left(\widetilde{\tau}\left(\frac{\phi}{u}\right)\right)}{\nu\widetilde\nu}\left|\frac{\varpi_0\left(u\right)\widetilde{\varpi}_0\left(\frac{\phi}{u}\right)}{u}\right|^2~.
\end{equation}
and
\begin{equation}
    H = \text{Im}\left(\frac{\partial_{b^0}u}{\partial_{l^0}u}\right)~.
\end{equation}

The function $H$ does not depend on the coordinates $l^i$ along an SYZ fibre. To see this, suppose that
\begin{equation}
    f(u)=\frac{\left(1,0,0,0\right)\Sigma_4\Pi(\phi)u}{(0,1)\otimes(0,1)\Sigma_{2,2}\varpi(u)\otimes\widetilde{\varpi}\left(\frac{\phi}{u}\right)}=\frac{(2\pi i)F_0(\phi) u}{f_0(u)f_0\left(\frac{\phi}{u}\right)}~.
\end{equation}
The family of constant-phase contours $u(l^0,b^0)$ is defined by the differential equation
\begin{equation}
\label{eq: constant phase condition for standard SYZ fibre in section on Hitchin metric}
    \partial_{l^0} u(l^0,b^0)=f(u(l^0,b^0)),
\end{equation}
so all that remains is the computation of $\partial_{b^0}u(l^0,b^0)$. We first differentiate both sides of equation~\eqref{eq: constant phase condition for standard SYZ fibre in section on Hitchin metric} with respect to $b^0$ and note that the partial derivatives commute. This leaves us with
\begin{equation}
    \partial_{l^0}\partial_{b^0} u(l^0,b^0)=f'\left(u(l^0,b^0)\right)\partial_{b^0} u(l^0,b^0),
\end{equation}
which implies that
\begin{equation}
    \frac{\partial u(l^0,b^0)}{\partial b^0}=\left(\frac{\partial u(0,b^0)}{\partial b^0}\right)\exp\left(\int_0^{l^0} f'\left(u(l',b^0)\right)dl'\right)~.
\end{equation}
We then note that equation~\eqref{eq: constant phase condition for standard SYZ fibre in section on Hitchin metric} implies that
\begin{equation}
    \frac{d}{dl^0}\log f\left(u(l^0,b^0)\right)=f'\left(u(l^0,b^0)\right),
\end{equation}
which we use to compute
\begin{equation}
    \exp\left(\int_0^{l^0} f'\left(u(l',b^0)\right)dl'\right)=\frac{f\left(u(l^0,b^0)\right)}{f\left(u(0,b^0)\right)}~.
\end{equation}
This leaves us with
\begin{equation}
    \left(\frac{\partial u(l^0,b^0)}{\partial l^{0}}\right)^{-1}\left(\frac{\partial u(l^0,b^0)}{\partial b^{0}}\right)=\left(\frac{\partial u(0,b^0)}{\partial b^0} \right)\frac{1}{f\left(u(0,b^0)\right)}~.
\end{equation}
We can further simplify this by noting that $b^0\mapsto u(0,b^0)$ is the constant-phase contour described in section~\ref{subsec: Moduli space of T3 and 3-chains}. This satisfies the differential equation
\begin{equation}
    \frac{\partial u(0,b^0)}{\partial b^0} = \frac{u(0,b^0)\left(0,\frac{n\widetilde{n}+1}{2},\frac{1}{8},0\right)\Sigma_4\Pi(\phi)}{G_\mathcal{B}^T\Sigma_{2,2}\varpi(u(0,b^0))\otimes\widetilde{\varpi}\left(\frac{\phi}{u(0,b^0)}\right)},
\end{equation}
where $n,\widetilde{n}\in\mathbb{Z}$ determine the $s_{n,\widetilde{n}}:\mathcal{B}\rightarrow\mathcal{E}\times_{\mathbb{CP}^1}\widetilde{\mathcal{E}}$ and
\begin{equation}
    G_\mathcal{B}=\begin{pmatrix} 1 \\ 1\end{pmatrix}\otimes\begin{pmatrix} 1 \\ -1\end{pmatrix}-\begin{pmatrix} 0 \\ n\end{pmatrix}\otimes\begin{pmatrix} 0 \\ \widetilde{n}\end{pmatrix}~.
\end{equation}
We finally find that
\begin{equation}
\label{eq: expression for dudb0 over dudl0}
    \frac{\partial_{b^0}u(l^0,b^0)}{\partial_{l^0}u(l^0,b^0)}= \frac{\left(0,\frac{n\widetilde{n}+1}{2},\frac{1}{8},0\right)\Sigma_4\Pi(\phi)}{\left(1,0,0,0\right)\Sigma_4\Pi(\phi)} \frac{G_2^T\Sigma_{2,2}\varpi(u(0,b^0))\otimes\widetilde{\varpi}\left(\frac{\phi}{u(0,b^0)}\right)}{G_\mathcal{B}^T\Sigma_{2,2}\varpi(u(0,b^0))\otimes\widetilde{\varpi}\left(\frac{\phi}{u(0,b^0)}\right)} 
\end{equation}
does not depend on $l^i$ and neither does its imaginary part $H(b^0)$. 

The $1$-cycles $A_1\in H_1(T^3,\mathbb{Z})$ and $A_2\in H_1(T^3,\mathbb{Z})$ are represented by circles in the positive $l^1$ and $l^2$ directions, respectively. A circle in the class $A_0\in H_1(T^3,\mathbb{Z})$ is represented by\footnote{As an aside, we point out an example of the monodromy of $H_1(T^3,\mathbb{Z})$ mentioned in the previous subsection. Moving in a closed circle in the $b^1$ direction along $U\subset\mathcal{B}$ adds four windings to $A_0$ in the positive $l^1$ direction. In other words, $b^1\mapsto b^1+1$ leads to
\begin{equation}
    A_0\mapsto A_0+4A_1.
\end{equation}
Similarly $b^2\mapsto b^2+1$ leads to
\begin{equation}
    A_0\mapsto A_0-4A_2~.
\end{equation}}
\begin{equation}
\label{eq: A0 representative for standard SYZ fibre}    s\mapsto\left(l^0(s),l^1(s),l^2(s)\right)=\left(s,4b^1s,-4b^2s\right)
\end{equation}
where $0\leq s\leq 1$. To see why, recall the monodromy matrices in equation~\eqref{eq: monodromy matrix for fibre of SYZ fibre}. They imply that
\begin{align}
\label{eq: transformation of tau for standard SYZ fibre as l0->l0+1}
    \tau(u(l^0+1,b^0))&=\tau(u(l^0,b^0))+4\\
    \widetilde{\tau}\left(\frac{\phi}{u(l^0+1,b^0)}\right)&=\widetilde{\tau}\left(\frac{\phi}{u(l^0,b^0)}\right)-4~.
\end{align}
The $S^1\times S^1$ fibres are embedded into (the Jacobians of) the elliptic fibres $E_u\times \widetilde{E}_{\frac{\phi}{u}}$ with the maps
\begin{align}
    z(l^i,b^j)&=\left[l^1\begin{pmatrix} 0 \\ 1\end{pmatrix}  + b^1\begin{pmatrix} 1 \\ 1\end{pmatrix} + b^2\begin{pmatrix} 0 \\ n\end{pmatrix} \right]^T\Sigma_2\begin{pmatrix} 1 \\ \tau(u(l^0,b^0))\end{pmatrix}\\
    \widetilde{z}(l^i,b^j)&=\left[l^2\begin{pmatrix} 0 \\ 1\end{pmatrix} + b^1\begin{pmatrix} 0 \\ \widetilde{n}\end{pmatrix} +b^2 \begin{pmatrix} 1 \\ -1\end{pmatrix} \right]^T\Sigma_2\begin{pmatrix} 1 \\ \widetilde{\tau}\left(\frac{\phi}{u(l^0,b^0)}\right)\end{pmatrix}~.
\end{align}
We see that
\begin{align}
    z\left(l^0,l^1,l^2,b^j\right)&=z\left(l^0+1,l^1+4b^1,l^2-4b^2,b^j\right)\\
    \widetilde{z}\left(l^0,l^1,l^2,b^j\right)&=\widetilde{z}\left(l^0+1,l^1+4b^1,l^2-4b^2,b^j\right)~,
\end{align}
so we have to identify
\begin{equation}
    (l^0,l^1,l^2)=\left(0,0,0\right)\sim \left(1,4b^1,-4b^2\right)~.
\end{equation}
It follows that equation~\eqref{eq: A0 representative for standard SYZ fibre} is the parametrisation of a circle in $T^3$.

We can now integrate $\widehat{\theta}_i|_{T^3}$ over $A_I$ and find
 \begin{equation}
 \label{eq: lambda for standard SYZ fibres}
     \lambda = \begin{pmatrix} -2I_0 H & 8\nu b^1 & -8\widetilde{\nu} b^2 \\ 0 & 2\nu & 0 \\ 0 & 0 & 2\widetilde{\nu}
     \end{pmatrix}
 \end{equation}
 where
 \begin{equation}
     I_0=\int_0^1g_{u\overline{u}}|\partial_s u|^2ds~.
 \end{equation}

Integrating over the $2$-cycles $B^0=A_1\times A_2$, $B^1=A_2\times A_0$, and $B^2=A_0\times A_1$ leaves us with
\begin{equation}
    \mu = \begin{pmatrix} H & 0 & 0\\ -4b^1 H & -I_1 & 0\\ 4b^2 H & 0 & -I_2\end{pmatrix}
\end{equation}
where
\begin{equation}
    I_1(b^0) = \int_0^1\text{Im}\,\tau(u(s,b^0)) ds ~~~~~~ \text{and} ~~~~~~ I_2(b^0) = \int_0^1\text{Im}\,\widetilde{\tau}\left(\frac{\phi}{u(s,b^0)}\right) ds~.
\end{equation}

Let $U_{T^3}\subset\mathcal{B}$ be the open set that supports the fibration by special Lagrangian $T^3$s. The components of the induced metric on $U_{T^3}$ are given by $(g_{U_{T^3}})_{ij}=-(\lambda^T\mu)_{ij}$, and we find that
\begin{equation}
\label{eq: components of gT3}
    -\lambda^T\mu=\begin{pmatrix} 2H^2 I_0 & 0 & 0\\ 0 & 2\nu I_1 & 0 \\ 0 & 0 & 2\widetilde{\nu} I_2\end{pmatrix}~.
\end{equation}
The metric is symmetric and positive definite because $I_0(b^0),I_1(b^0),I_2(b^0)>0$. Figure~\ref{fig: standard SYZ fibres for real phi} on page~\pageref{fig: standard SYZ fibres for real phi} strongly suggests that $H(b^0)\neq0$. We can see this more systematically by noting that $\partial_{b^0}u/\partial_{l^0}u$ is independent of $l^0$ and then setting $l^0=0$ at the point where the constant-phase contour crosses the positive imaginary axis. This gives us
\begin{equation}
\label{eq: db0u over dl0u on imaginary axis}
    \frac{\partial_{b^0}u}{\partial_{l^0}u}=iH~
\end{equation}
because, for real positive $\phi$, $\partial_{b^0}u(0,b^0)$ is non-vanishing and points along the imaginary axis (see equation~\eqref{eq: constant phase condition with b^0}), whereas $\partial_{l^0}u(0,b^0)$ is real.

The Riemannian metric $g_{U_{T^3}}$ extends to a semi-flat K\"ahler metric. To see this, we expand 
\begin{equation}
    d\omega^\vee=d\left(-\mu_j^J db^j\wedge dl^\vee_J\right)
\end{equation}
and note that it vanishes because
\begin{equation}
\label{eq: Kahler conditions on I_i}
    I_1'(b^0)=4H(b^0) ~~~~~~~~ \text{and} ~~~~~~~~ I_2'(b^0)=-4H(b^0).
\end{equation}
The derivation of the first differential equation follows from the observation
\begin{equation}
    \partial_{b^0}\tau(u(l^0,b^0))=\partial_{b^0}u(l^0,b^0)\,\tau'(u(l^0,b^0))=\frac{\partial_{b^0}u(l^0,b^0)}{\partial_{l^0}u(l^0,b^0)}\partial_{l^0}\tau(u(l^0,b^0))~,
\end{equation}
the monodromy transformation in equation~\eqref{eq: transformation of tau for standard SYZ fibre as l0->l0+1}, and the fact that equation~\eqref{eq: expression for dudb0 over dudl0} depends only on $b^0$. This leads to
\begin{equation}
\label{eq: derivation of dI1 by db0}
    I'_1(b^0)=\text{Im}\left(\frac{\partial_{b^0}u(l^0,b^0)}{\partial_{l^0}u(l^0,b^0)}\int_0^1\partial_{l^0}\tau(u(l^0,b^0))dl^0 \right)=4H(b^0)~.
\end{equation}
The identity for $I_2'(b^0)$ is derived analogously. 

We also note that $\lambda_{Ii}db^i$ are indeed closed. This follows from the fact that $I_0(b^0)$ and $H(b^0)$ depend only on $b^0$, which we use to find the local coordinates $x_I$. It follows that $z^\vee_I=x_I+ i l^\vee_I$ are local complex coordinates and the complex structure $J^\vee$ is integrable.  

Finally, we show that the Ricci form of $\omega^\vee$ tends to zero as $\phi\rightarrow 0^+$ over families of $T^3$ fibres that project down to constant-phase contours in a fixed compact subset $K$ of the punctured disc $0<|u|<4$. In the complexified affine coordinates $z_I^\vee$, the K\"ahler form is given by
\begin{align}
\begin{split}
    \omega^\vee=&\frac{i}{4I_0}\left(dz^\vee_0-\frac{2\text{Re}\,z_1^\vee}{\nu}dz_1^\vee+\frac{2\text{Re}\,z_2^\vee}{\widetilde{\nu}}dz_2^\vee\right)\wedge\left(d\overline{z}^\vee_0-\frac{2\text{Re}\,z_1^\vee}{\nu}d\overline{z_1}^\vee+\frac{2\text{Re}\,z_2^\vee}{\widetilde{\nu}}d\overline{z}_2^\vee\right)\\
    &+\frac{iI_1}{4\nu}dz_1^\vee\wedge d\overline{z}^\vee_1+\frac{iI_2}{4\widetilde{\nu}}dz_2^\vee\wedge d\overline{z}^\vee_2~.
\end{split}
\end{align}

We see that the Ricci form is given by
\begin{equation}
    \mathcal{R}^\vee=i\sum_{I,J=0}^2R^\vee_{I\overline{J}}dz^\vee_I\wedge d\overline{z}^\vee_{\overline{J}}
\end{equation}
where
\begin{equation}
    R^\vee_{I\overline{J}}=\frac{\partial^2\log\left(\frac{I_1I_2}{I_0}\right)}{\partial z^\vee_I\partial \overline{z}^\vee_{\overline{J}}}=
    \frac{1}{4}\frac{\partial^2\log\left(\frac{I_1I_2}{I_0}\right)}{\partial x_I\partial x_J}~.
\end{equation}

Just like $\omega^\vee$, we diagonalise the Ricci form as
\begin{align*}
\begin{split}
    \mathcal{R}^\vee=&\frac{i}{4}\frac{d^2\log\left(\frac{I_1I_2}{I_0}\right)}{d\mathcal{X}^2}\left(dz^\vee_0-\frac{2\text{Re}\,z_1^\vee}{\nu}dz_1^\vee+\frac{2\text{Re}\,z_2^\vee}{\widetilde{\nu}}dz_2^\vee\right)\wedge\left(d\overline{z}^\vee_0-\frac{2\text{Re}\,z_1^\vee}{\nu}d\overline{z_1}^\vee+\frac{2\text{Re}\,z_2^\vee}{\widetilde{\nu}}d\overline{z}_2^\vee\right)\\
    &-\frac{i}{2\nu}\frac{d\log\left(\frac{I_1I_2}{I_0}\right)}{d\mathcal{X}}dz_1^\vee\wedge d\overline{z}^\vee_1+\frac{i}{2\widetilde{\nu}}\frac{d\log\left(\frac{I_1I_2}{I_0}\right)}{d\mathcal{X}}dz_2^\vee\wedge d\overline{z}^\vee_2~,
\end{split}
\end{align*}
where
\begin{equation}
    \mathcal{X}=x_0-\frac{x_1^2}{\nu}+\frac{x_2^2}{\widetilde{\nu}}~.
\end{equation}
is defined to simplify the derivatives. Note that the expression for $\lambda$ in equation~\eqref{eq: lambda for standard SYZ fibres} and the identity in equation~\eqref{eq: derivation of dI1 by db0} imply that
\begin{equation}
\label{eq: mathcalX derivative}
    d\mathcal{X}=-\frac{I_0}{2}dI_1~.
\end{equation}

The ratio of the $n^{th}$ eigenvalue of $\mathcal{R}^\vee$ and the $n^{th}$ eigenvalue of $\omega^\vee$ does not depend on a choice of coordinates and we show that it vanishes in the large complex structure limit $\phi\rightarrow 0$. To see this, we need the asymptotics of the above logarithmic derivatives. These follow from the elliptic periods in section~\ref{subsec: Elliptic periods}, which imply that
\begin{equation}
    \text{Im}\,\widetilde{\tau}\left(\frac{\phi}{u}\right)=-\frac{2}{\pi}\log\left(\frac{\phi}{16}\right)+h_\phi(u)
\end{equation}
where $h_\phi(u)=\mathcal{O}_K\left(1\right)~.$ 

The constant phase condition and the above expression imply that
\begin{align}
\begin{split}
\label{eq: asymptotics of I0 at small }
    I_0&= \frac{1}{\nu\widetilde{\nu}}\int_0^1\text{Im}\,\tau \,\text{Im}\,\widetilde{\tau}\left|\frac{\varpi_0\widetilde{\varpi}_0}{u}\partial_{l^0}u \right|^2dl^0\\
    &= \frac{(2\pi)^6|F_0(\phi)|^2}{\nu\widetilde{\nu}}\int_0^1\,\text{Im}\,\tau \,\text{Im}\,\widetilde{\tau}\,dl^0\\
    &= \frac{(2\pi)^6|F_0(\phi)|^2}{\nu\widetilde{\nu}}I_1\left[-\frac{2}{\pi}\log\left(\frac{\phi}{16}\right)+\frac{1}{I_1}\int_0^1h_\phi\text{Im}\tau\,dl^0\right].
\end{split}
\end{align}
We also note that
\begin{equation}
    I_2=-\frac{2}{\pi}\log\left(\frac{\phi}{16}\right)+\mathcal{O}_K(1)
\end{equation}
and
\begin{equation}
    \frac{dI_2}{dI_1}=-1.
\end{equation}
We compute the derivative
\begin{equation}
\label{eq: dudI1}
    \frac{du}{dI_1}=\frac{db^0}{dI_1}\frac{\partial u}{\partial b^0}=\frac{1}{4H}\left(iH \frac{\partial u}{\partial l^0}\right)=\frac{i}{4}\frac{(2\pi i)F_0(\phi) u}{f_0(u)f_0\left(\frac{\phi}{u}\right)}~
\end{equation}
which follows from the constant phase condition and equation~\eqref{eq: db0u over dl0u on imaginary axis}.

We note that $\partial_{I_1}u$ is bounded on $K$ and, by a similar argument, so is $\partial_{I_1}^2u$. The elliptic periods imply that $h_\phi$, $\text{Im}\,\tau$ and their first two derivatives are bounded away from $u=0$. We can now use equation~\eqref{eq: dudI1} to differentiate under the integral sign and note that
\begin{equation}
    \frac{d^n}{dI_1^n}\left(\frac{1}{I_1}\int_0^1h_\phi\text{Im}\tau\,dl^0\right)=\mathcal{O}_K\left(1\right)~.
\end{equation}
for $n\in\{0,1,2\}$. It follows that
\begin{align}
    \frac{d\log\left(\frac{I_1I_2}{I_0}\right)}{dI_1}&=\mathcal{O}_K\left(\frac{1}{\log\phi}\right)\\
    \frac{d^2\log\left(\frac{I_1I_2}{I_0}\right)}{dI_1^2}&=\mathcal{O}_K\left(\frac{1}{\log\phi}\right)\\ 
    \frac{1}{I_0}\frac{dI_0}{dI_1}&=\mathcal{O}_K\left(1\right),
\end{align}
which lead to
\begin{equation}
    \frac{d\log\left(\frac{I_1I_2}{I_0}\right)}{d\mathcal{X}}=-\frac{2}{I_0}\frac{d\log\left(\frac{I_1I_2}{I_0}\right)}{dI_1}=\mathcal{O}_K\left(\frac{1}{\log^2\phi}\right)
\end{equation}
and
\begin{equation}
    \frac{d^2\log\left(\frac{I_1I_2}{I_0}\right)}{d\mathcal{X}^2}=\frac{4}{I_0^2}\left(\frac{d^2\log\left(\frac{I_1I_2}{I_0}\right)}{dI_1^2}-\frac{1}{I_0}\frac{dI_0}{dI_1}\frac{d\log\left(\frac{I_1I_2}{I_0}\right)}{dI_1}\right)=\mathcal{O}_K\left(\frac{1}{\log^3\phi}\right)~.
\end{equation}

We see that the ratios of the eigenvalues of $\mathcal{R}^\vee$ and $\omega^\vee$ decay like
\begin{align}
    I_0\frac{d^2\log\left(\frac{I_1I_2}{I_0}\right)}{d\mathcal{X}^2} &=\mathcal{O}_K\left(\frac{1}{\log^2 \phi}\right)\\
    -\frac{2}{I_1}\frac{d\log\left(\frac{I_1I_2}{I_0}\right)}{d\mathcal{X}}&=\mathcal{O}_K\left(\frac{1}{\log^2\phi}\right)\\
     \frac{2}{I_2}\frac{d\log\left(\frac{I_1I_2}{I_0}\right)}{d\mathcal{X}}&=\mathcal{O}_K\left(\frac{1}{\log^3\phi}\right)~.
\end{align}

\subsection{Semi-flat mirrors from special Lagrangian $3$-chains}

Recall that we only have a nice SYZ fibration of an open set in $\mathcal{E}\times_{\mathbb{CP}^1}\widetilde{\mathcal{E}}$. Outside of this open set, there are two open sets where the family of $T^3$s is continued by a family of special Lagrangian $3$-chains. Their projections to four-component networks are plotted in figures~\ref{fig: non-standard SYZ fibres for real phi} and~\ref{fig: non-standard SYZ fibres for complex phi} on pages~\pageref{fig: non-standard SYZ fibres for real phi} and~\pageref{fig: non-standard SYZ fibres for complex phi}, respectively. We propose that, just like the SYZ fibres, these special Lagrangian $3$-chains can be used to define a semi-flat K\"ahler metric. 

For brevity, we compute the semi-flat mirror defined by the four-component networks near $u=0$. We label this open set $U_0\subset\mathcal{B}$. The networks near $u=\infty$ and the open set $U_\infty\subset\mathcal{B}$ can be treated analogously. We also set $n=\widetilde{n}=0$ in $s_{n,\widetilde{n}}:\mathcal{B}\rightarrow\mathcal{E}\times_{\mathbb{CP}^1}\widetilde{\mathcal{E}}$.

Suppose that $a\in \left\{1,2,3,4\right\}$ labels the four special Lagrangian chains $L^{(a)}\rightarrow \mathcal{E}\times_{\mathbb{CP}^1}\widetilde{\mathcal{E}}$ near $u=0$ that project down to the networks labelled by the fibre classes $G_a$. The deformations of $L^{(a)}$ are parametrised by $U_0\subset\mathcal{B}$, which we use to compute $g_{U_0}^{(a)}$. Unlike in the previous subsection, some of the $g_{U_0}^{(a)}$ are positive semidefinite symmetric tensors and not metrics. To find a Riemannian metric, we consider the sum
\begin{equation}
    g_{U_0}=\sum_{a=1}^4 g_{U_0}^{(a)}~.
\end{equation}

We parametrise $L^{(a)}$ by $\left(l^0,l^1,l^2\right)$ and write $G_a=\gamma_a\otimes\widetilde{\gamma}_a$. The $S^1\times S^1$ fibres are given by
\begin{align}
    z^{(a)}(l,b)&=\left[l^1\gamma_a  + b^1\begin{pmatrix} 1 \\ 1\end{pmatrix}  \right]^T\Sigma_2\begin{pmatrix} 1 \\ \tau(u^{(a)}(l^0,b^0))\end{pmatrix}\\
    \widetilde{z}^{(a)}(l,b)&=\left[l^2\widetilde{\gamma}_a  +b^2 \begin{pmatrix} 1 \\ -1\end{pmatrix} \right]^T\Sigma_2\begin{pmatrix} 1 \\ \widetilde{\tau}\left(\frac{\phi}{u^{(a)}(l^0,b^0)}\right)\end{pmatrix}~.
\end{align}
and $u^{(a)}(l^0,b^0)$ is the trajectory on $\mathbb{CP}^1$ that $L^{(a)}$ projects down to. We compute the analogues of  equations~\eqref{eq: theta0 on T3} to~\eqref{eq: eta2 on T3} and find
\begin{align}
\widehat{\theta}_0^{(a)}|_{L^{(a)}}=&-2g_{u\overline{u}}|\partial_{l^0}u^{(a)}|^2H^{(a)} dl^0\\
    \widehat{\theta}_1^{(a)}|_{L^{(a)}}=&-2\nu\,\gamma_a^T\Sigma_2\begin{pmatrix} 1 \\ 1 \end{pmatrix} dl^1\\
    \widehat{\theta}_2^{(a)}|_{L^{(a)}}=&-2\widetilde{\nu}\,\widetilde{\gamma}_a^T\Sigma_2\begin{pmatrix} 1 \\ -1 \end{pmatrix} dl^2\\
    \widehat{\eta}_0^{(a)}|_{L^{(a)}}=&H^{(a)}dl^1\wedge dl^2\\
    \widehat{\eta}_1^{(a)}|_{L^{(a)}}=& -\frac{\gamma_a^T\Sigma_2\begin{pmatrix} 1 \\1\end{pmatrix}}{\left|\gamma_a^T\Sigma_2\begin{pmatrix} 1 \\ \tau\end{pmatrix}\right|^2}\,\text{Im}\tau\,dl^0\wedge dl^2\\
    \widehat{\eta}_2^{(a)}|_{L^{(a)}}=&\frac{\widetilde{\gamma}_a^T\Sigma_2\begin{pmatrix}1 \\-1\end{pmatrix}}{\left|\widetilde{\gamma}_a^T\Sigma_2\begin{pmatrix} 1 \\ \widetilde{\tau}\end{pmatrix}\right|^2}\,\text{Im}\widetilde{\tau}\,dl^0\wedge dl^1
\end{align}
where, as before,
\begin{equation}
    H^{(a)}(b^0)=\text{Im}\left(\frac{\partial_{b^0}u^{(a)}(l^0,b^0)}{\partial_{l^0}u^{(a)}(l^0,b^0)}\right)
\end{equation}
is independent of $l^0$.

We want to compute the period matrices $\lambda^{(a)}_{Ii}$, so we must specify $1$-chains. As before, the $1$-cycles $A_1^{(a)}$ and $A_2^{(a)}$ are parametrised by $l^1$ and $l^2$, respectively. We represent $A_0^{(a)}$ by the contours
\begin{equation}
    A_0^{(a)}: s\mapsto\left(l^0(s),l^1(s),l^2(s)\right) = \left(T_a(b^0)s,4b^1s\delta_{a4},0\right)~, ~~~~~~~ 0\leq s\leq1
\end{equation}
 where $T_a(b^0)$ is the amount of ``time" it takes to reach the end of the constant-phase contour labelled by $G_a$. They satisfy 
 \begin{equation}
 \label{eq: sum of T_a}
    \sum_{a=1}^4T_a(b^0)=1~.
 \end{equation}
 These contours intersect at a point of the second elliptic factor $\widetilde{E}_{\frac{\phi}{u}}$ above the left and right junctions. We use them to compute the period matrices
\begin{equation}
    \lambda^{(1)} = \lambda^{(3)} = \begin{pmatrix} 0 & 0 & 0 \\ 0 & 2\nu & 0 \\ 0 & 0 & -4\widetilde{\nu}\end{pmatrix}~,
\end{equation}
\begin{equation}
    \lambda^{(2)} = \begin{pmatrix} -2H^{(2)}I_0^{(2)} & 0 & 0 \\ 0 & 2\nu & 0 \\ 0 & 0 & 2\widetilde{\nu}\end{pmatrix}, ~~~~~~ \text{and} ~~~~~~ \lambda^{(4)} = \begin{pmatrix} -2H^{(4)}I_0^{(4)} & 8\nu b^1 & 0 \\ 0 & 2\nu & 0 \\ 0 & 0 & -2\widetilde{\nu}\end{pmatrix}~,
\end{equation}
where $H^{(1)}(b^0)=H^{(3)}(b^0)=0$ and 
\begin{equation}
    I_0^{(a)}=\int_0^{T_a(b^0)} g_{u\overline{u}}|\partial_{l^0}u^{(a)}|^2 dl^0~.
\end{equation} 

We define the $2$-chains $B^{(a),0}=A_1^{(a)}\times A_2^{(a)}$, $B^{(a),1}=A_2^{(a)}\times A_0^{(a)}$, and $B^{(a),2}=A_0^{(a)}\times A_1^{(a)}$ and compute
\begin{equation}
    \mu^{(a)}=\begin{pmatrix} 0 & 0 & 0 \\ 0 & -I_1^{(a)} & 0 \\ 0 & 0 & 2I_2^{(a)}\end{pmatrix}
\end{equation}
if $a=1,3$ and
\begin{equation}
    \mu^{(2)} = \begin{pmatrix} H^{(2)} & 0 & 0 \\ 0 & -I_1^{
    (2)} & 0 \\ 0 & 0 & -I_2^{(2)}\end{pmatrix}, ~~~~~~ \text{and} ~~~~~~ \mu^{(4)} = \begin{pmatrix} H^{(4)} & 0 & 0 \\ -4b^1 H^{(4)} & -I_1^{(4)} & 0 \\ 0 & 0 & I_2^{(4)}\end{pmatrix}~.
\end{equation}
The integrals $I_1^{(a)}$ and $I_2^{(a)}$ are given by
\begin{align}
    I_1^{(a)}(b^0) &= \int_0^{T_a(b^0)}\text{Im}\,\tau\left(u^{(a)}(l^0,b^0)\right)\,dl^0 \\
    I_2^{(a)}(b^0) &= \int_0^{T_a(b^0)} \text{Im}\,\widetilde{\tau}\left(\frac{\phi}{u^{(a)}(l^0,b^0)}\right)\,\left|\widetilde{\gamma}_a^T\Sigma_2\begin{pmatrix} 1 \\ \widetilde{\tau}\left(\frac{\phi}{u^{(a)}(l^0,b^0)}\right)\end{pmatrix}\right|^{-2}\,dl^0~.
\end{align}

This leads to
\begin{equation}
\label{eq: components of gU0}
    -\sum_{a=1}^4\left(\lambda^{(a)}\right)^T\mu^{(a)}=\begin{pmatrix} 2H^2\left(I_0^{(2)}+I_0^{(4)}\right) & 0 & 0 \\ 
    0 & 2\nu\sum_{a=1}^4 I_1^{(a)} & 0 \\
    0 & 0 & 2\widetilde{\nu}\sum_{a=1}^4 c_aI_2^{(a)}\end{pmatrix}
\end{equation}
where $c_1=c_3=4$, $c_2=c_4=1$, and $H=H^{(2)}=H^{(4)}$. This defines the components of the metric
\begin{equation}
    (g_{U_0})_{ij}=-\sum_{a=1}^4\left((\lambda^{(a)})^T\mu^{(a)}\right)_{ij}
\end{equation}
on the open set $U_0\subset\mathcal{B}$.

We are able to find a special Lagrangian $T^3$ fibration over $U_0$ with respect to some $\omega^\vee$ and $\Omega^\vee$. However, the computation is no longer a straightforward application of the formulae in \cite{hitchin1997moduli} because we start with a family of four special Lagrangians with boundary. We propose the following trick.

Consider the upper and lower arcs of the networks near $u=0$ in figures~\ref{fig: non-standard SYZ fibres for real phi} and~\ref{fig: non-standard SYZ fibres for complex phi} on pages~\pageref{fig: non-standard SYZ fibres for real phi} and~\pageref{fig: non-standard SYZ fibres for complex phi}, respectively. The chains $A_0^{(2)}$, $A_1^{(2)}$, and $A_2^{(2)}$ are represented by an arc and two circles. If the arc was a closed loop, we could try and proceed as in the previous subsection. This leads us to observe that concatenating $A_0^{(2)}$ and $A_0^{(4)}$ forms a closed loop, so we define
\begin{align}
    A_0^{(+)}&=A_0^{(2)} + A_0^{(4)}\\
    A_{1}^{(+)}&=A_1^{(2)}\\
    A_{2}^{(+)}&=A_2^{(2)}~.
\end{align}
We complete the lower arc in the same way. The $A_0$ circle does not change, while the $A_1$ and $A_2$ circles do. We define
\begin{align}
    A_0^{(-)}&=A_0^{(2)} + A_0^{(4)}\\
    A_{1}^{(-)}&=A_1^{(4)}\\
    A_{2}^{(-)}&=A_2^{(4)}~.
\end{align}
These integration cycles define the period matrices
\begin{equation}
\label{eq: lambda plus minus matrix}
    \lambda^{(\pm)} = \begin{pmatrix} -2H\left( I_0^{(2)} + I_0^{(4)}\right) & 8\nu b^1 & 0\\ 0 & 2\nu & 0 \\ 0 & 0 & \pm2\widetilde{\nu}\end{pmatrix} ~.
\end{equation}
At this point, we cannot help but write
\begin{equation}
    g_{U_0} = -\lambda^{(\pm)}_{Ii}\mu^{(\pm),I}_jdb^idb^j~.
\end{equation}

We define $\mu^{(\pm)}$ by inverting $\left(\lambda^{(\pm)}\right)^T$ and find
\begin{equation}
    \label{eq: mu plus minus matrix}
    \mu^{(\pm)} = \begin{pmatrix} 
    H & 0 & 0 \\ 
    -4b^1 H & -\sum_{a=1}^4 I_1^{(a)} & 0\\
    0 & 0 & \mp \left(4I_2^{(1)}+I_2^{(2)}+4I_2^{(3)}+I_2^{(4)}\right)\end{pmatrix}~.
\end{equation}

The equations
\begin{equation}
    dx^{(\pm)}_I=\lambda^{(\pm)}_{Ii}db^i ~~~~~~~~~ \text{and} ~~~~~~~~~ dy^{(\pm),J} = \mu^{(\pm),J}_jdb^j
\end{equation}
define a special Lagrangian $T^3$ fibration over $U_0$ with respect to a choice of $\omega^\vee$ and $\Omega^\vee$. We confirm the existence of the semi-flat K\"ahler geometry by checking that $d\left(\lambda^{(\pm)}_{Ii}db^i\right)=0$ and $d\left(\mu^{(\pm),J}_jdb^j\right)=0$. The former follows from the observation that $H(b^0)$ and $I_I^{(a)}(b^0)$ depend only on $b^0$, while the latter is implied by
\begin{equation}
\label{eq: identity for I1a}
    \sum_{a=1}^4\frac{dI^{(a)}_1}{db^0}=4H
\end{equation}
and
\begin{equation}
\label{eq: identity for I2a}
    4\frac{dI^{(1)}_2}{db^0}+\frac{dI^{(2)}_2}{db^0}+4\frac{dI^{(3)}_2}{db^0}+\frac{dI^{(4)}_2}{db^0}=0~.
\end{equation}
The limits of the integrals $I_I^{(a)}$ now depend on $b^0$, but the derivation of equation~\eqref{eq: identity for I1a} is not too different from that of equation~\eqref{eq: Kahler conditions on I_i}. We find that
\begin{equation}
    \frac{dI_1^{(a)}(b^0)}{db^0}=T_a'(b^0)\,\text{Im}\,\tau\left(u^{(a)}(T_a(b^0),b^0)\right)+\text{Im}\int_0^{T_a(b^0)}\partial_{b^0}\tau\left(u^{(a)}(l^0,b^0)\right)dl^0~.
\end{equation}
After summing over $a$, the first term vanishes. For the purposes of this particular calculation, we can change the orientation of $u^{(1)}$ by first changing the sign of $G_1$. All of the points $u^{(a)}(T_a(b^0),b^0)$ are then at one of the two junctions. Moreover, analytic continuation relates the left and right junctions by $\tau\mapsto \tau\pm2$. Equation~\eqref{eq: sum of T_a} then implies that the sum of the first terms vanishes. After taking the sum and accounting for the analytic continuation of $\tau$ (see section~\ref{subsec: Moving T3 fibres across singular elliptic fibres}), the second term reduces to the integral in equation~\eqref{eq: Kahler conditions on I_i}. 

We derive equation~\eqref{eq: identity for I2a} by considering each integral separately. We start by using M\"obius transforms to write each integral as
\begin{align}
  &I_2^{(1)}=\frac{1}{4}\int_0^{T_1}\text{Im}\left(-\frac{1}{\widetilde{\tau}}\right)dl^0\\
  &I_2^{(2)}=\int_0^{T_2}\text{Im}\,\widetilde{\tau}\,dl^0\\
  &I_2^{(3)}=\frac{1}{4}\int_0^{T_3}\text{Im}\left(-\frac{1}{\widetilde{\tau}+2}\right)dl^0\\
  &I_2^{(4)}=\int_0^{T_4}\text{Im}\left(\frac{\widetilde{\tau}+1}{2\widetilde{\tau}+3}\right)dl^0~.
\end{align}
We can then use the constant-phase condition and the $u\mapsto-u$ symmetry of the Picard-Fuchs equation to find
\begin{equation}
\label{eq: derivatives of I2a}
    \frac{dI_2^{(1)}}{db^0}=\frac{dI_2^{(3)}}{db^0}=\frac{H}{2} ~~~~~~~~ \text{and} ~~~~~~~~ \frac{dI_2^{(2)}}{db^0}=\frac{dI_2^{(4)}}{db^0}=-2H
\end{equation}
which lead to equation~\eqref{eq: identity for I2a}. For example,
\begin{equation*}
    I_2^{(1)}(b^0)=\frac{1}{4}\text{Im}\int_0^{T_1(b^0)}-\frac{dl^0}{\widetilde{\tau}\left(\frac{\phi}{u^{(1)}(l^0,b^0)}\right)}=-\frac{1}{2}\text{Im}\int_{u^{(1)}(0,b^0)}^{\frac{\phi}{4}}\frac{\varpi_0(u)\widetilde{\varpi}_0\left(\frac{\phi}{u}\right)}{(1,0,0,0)\Sigma_4\Pi(\phi)}\frac{du}{u}~.
\end{equation*}
We find the second integral by changing variables, using the constant-phase condition, and cancelling the common terms with $\widetilde{\tau}$. We then note that the second integrand is nothing but $\left(\partial_{l^0}u^{(2)}(0,b^0)\right)^{-1}$ when evaluated at the lower limit. Moreover, we have $\partial_{b^0}u^{(1)}(0,b^0)=\partial_{b^0}u^{(2)}(0,b^0)$ (see section~\ref{subsec: Moduli space of T3 and 3-chains}). It follows that
\begin{equation}
    \frac{dI_2^{(1)}}{db^0}=\frac{1}{2}\text{Im}\,\left(\frac{\partial_{b^0}u^{(2)}}{\partial_{l^0}u^{(2)}}\right)=\frac{H}{2}~.
\end{equation}
Similar computations yield the remaining equations~\eqref{eq: derivatives of I2a}.

The dual K\"ahler form and holomorphic $3$-form are given by
\begin{equation}
\label{eq: omega dual and Omega dual in the plus minus coordinates}
    \omega^\vee = - dy^{(\pm),J}\wedge dl_J^{\vee,(\pm)} ~~~~~~ \text{and} ~~~~~~ \Omega^\vee = \pm dz^{\vee,(\pm)}_0\wedge dz^{\vee,(\pm)}_1\wedge dz^{\vee,(\pm)}_2
\end{equation}
where $z^{\vee,(\pm)}_I$ are two possible dual complex coordinates
\begin{equation}
    z^{\vee,(\pm)}_I=x^{(\pm)}_I+il^{\vee,(\pm)}_I~.
\end{equation}
The two choices of $\pm$ are related by the holomorphic change of coordinates
\begin{equation}
    z^{\vee,(+)}_I = (1-2\delta_{I2})z^{\vee,(-)}_I~.
\end{equation}
This follows from the expressions for $\lambda^{(\pm)}$ and $\mu^{(\pm)}$ in equations~\eqref{eq: lambda plus minus matrix} and~\eqref{eq: mu plus minus matrix}, respectively. The $\pm$ choice only changes the sign of $\lambda^{(\pm)}_{22}$ and $\mu^{(\pm),2}_2$. We also identify $l^{\vee,+}_2=-l^{\vee,-}_2$ to ensure that the change of coordinates is holomorphic. 

We stress that, unlike the computation of the semi-flat metric from special Lagrangian $T^3$s, the semi-flat metric computed here depends on choices of integration contours.

Finally, we note that, if $b^0_*$ determines the transition between the open sets $U_{T^3}\subset\mathcal{B}$ and $U_0\subset\mathcal{B}$, then
\begin{equation}
    \lim_{b^0\to b^0_*} g_{U_0}=\lim_{b^0\to b^0_*}g_{U_{T^3}}.
\end{equation}
This is clear from equations~\eqref{eq: components of gT3} and~\eqref{eq: components of gU0} after we note that the legs of the networks near $u=0$ vanish at $b^0_*$ and the remaining sums of integrals are equal on both sides. For example,
\begin{equation}
    I^{(1)}_J(b^0_*)=I^{(3)}_J(b^0_*)=0~
\end{equation}
for $J\in\{0,1,2\}$. 

Unfortunately, the first derivatives do not match. The source of the problem can be traced back to the fact that the affine structures do not agree. On $U_{T^3}$, $x_0$ contains $-4\widetilde{\nu}(b^2)^2$ and, on $U_0$, it does not. It follows that the coordinates $z_0^\vee$ on the two open sets differ by $\frac{x_2^{2}}{\widetilde{\nu}}$, which is not an affine change of coordinates.

We can explicitly check that the derivatives of the metrics do not match. Recall that
\begin{align}
    \left(g_{U_{0}}\right)_{22}&=2\widetilde{\nu}\left(4I_2^{(1)}+I_2^{(2)}+4I_2^{(3)}+I_2^{(4)}\right)\\
    \left(g_{U_{T^3}}\right)_{22}&=2\widetilde{\nu}I_2~.
\end{align}
Equations~\eqref{eq: Kahler conditions on I_i} and~\eqref{eq: derivatives of I2a} then imply that
\begin{align}
    \lim_{b^0\to b^0_*} \left(\partial_{b^0}g_{U_0}\right)_{22}&=0\\
    \lim_{b^0\to b^0_*}\left(\partial_{b^0}g_{U_{T^3}}\right)_{22}&=-8\widetilde{\nu}H(b_*^0)~.
\end{align}
The metrics on $U_0\subset\mathcal{B}$ and $U_{T^3}\subset{\mathcal{B}}$ do not glue smoothly because $H(b_*^0)\neq 0$. This is because the $G_2$ contour deforms smoothly across $b_*^0$ (see figure~\ref{fig: complete SYZ Fibration} on page~\pageref{fig: complete SYZ Fibration}) and we have already argued that $H(b^0)\neq0$.

\section{Conclusion and Discussion}

The deformations of SYZ fibres and the special Lagrangian $3$-chains that continue them past singular elliptic fibres can both be parametrised by a single special Lagrangian submanifold $\mathcal{B}$. We have seen that this leads to the existence of affine structures on open subsets of $\mathcal{B}$. The main unresolved problem of this paper is understanding if and how these open sets can be smoothly glued together. Progress on this problem is likely to come from a better understanding of disc instantons. This is an important step that has been neglected in this paper. Some instructive examples of how disc instantons can correct the mirror complex structure of a surface can be found in Auroux's paper \cite{Auroux2007}. Gross and Siebert have constructed an algebro-geometric analogue in arbitrary dimension in \cite{GrossSiebert2011}.

The special Lagrangian submanifolds and chains in this paper were found for real $\phi$ such that $0<|\phi|<16$ where $\phi=0$ is a large complex structure point. However, numerical experiments strongly suggest that they persist for $\phi$ in some open set around $\phi=0$. The boundaries of this open set are presumably walls of marginal stability where the special Lagrangian submanifolds can split or fuse into other special Lagrangians. A closely related example was presented in \cite{Elmi:2023hof}, but there is much that remains to be understood. 

Finally, as the reader may have noticed, it is striking how much of this paper is really just about manipulating period integrals of a one parameter family of Calabi-Yau threefolds $X_\phi$. We relied heavily on the fact that periods of $X_\phi$ can be expressed as nested integrals involving periods of lower dimensional Calabi-Yau manifolds. We used the precise geometries only to fix normalising factors and bases of periods with symplectic monodromy. Given the results of this paper, one cannot help but wonder how much of the geometry of a Calabi-Yau manifold can be recovered from little more than a Picard-Fuchs equation.

\textbf{Acknowledgements:} The author would like to thank Mark Gross, Mauricio Romo, Naichung Conan Leung, Shing-Tung Yau, and Eric Zaslow  for helpful comments and questions. He is supported by grants from the Shuimu Tsinghua Scholar Program and China Postdoctoral Science Foundation. He is also grateful to Vasily Golyshev and the Institut des Hautes Études Scientifiques for their hospitality and support during his research visit in January 2025, where a part of this work was completed.

\textbf{AI Statement:}
The SYZ fibration and special Lagrangian chains described in this paper were found by the author before recent dramatic advances in the capabilities of large language models. They were presented publicly for the first time during the ``String Theory and Holography'' workshop at Tsinghua University on 28-29 August 2025. AI tools were used in the later stages of this project for proof reading and checking the author's computations.

\bibliographystyle{utcaps}
\bibliography{bibliography}

\end{document}